\documentclass[11pt,reqno]{amsart}
\usepackage{amssymb}
\usepackage{verbatim}
\usepackage{graphicx}

\usepackage{xcolor}
\usepackage{xypic}

\input xy
\xyoption{all}

\usepackage{hyperref}

\newtheorem{theorem}{Theorem}[section]
\newtheorem{lemma}[theorem]{Lemma}
\newtheorem{proposition}[theorem]{Proposition}
\newtheorem{corollary}[theorem]{Corollary}

\theoremstyle{definition}
\newtheorem{definition}[theorem]{Definition}
\newtheorem{remark}[theorem]{Remark}

\numberwithin{equation}{section}

\newcommand{\mycite}[1]{%
  \cite{#1}%
  \expandafter\gdef\csname used@#1\endcsname{1}%
}
\newcommand{\checkbibitem}[1]{%
  \@ifundefined{used@#1}{%
    \PackageWarning{bib}{Reference `#1' unused}%
  }{}%
  \bibitem{#1}%
}

\newcommand{\Oo}{\mathcal{O}}
\newcommand{\Rrtx}{\mathcal{R}_{\tilde{x}}}
\newcommand{\DD}{\mathbb{D}}\newcommand{\Par}{\mathcal{M}_{Par}}
 \newcommand{\ParH}{\mathcal{M}_{ParH}}

 \newcommand{\ParHirr}{\mathcal{M}_{ParH}^{\mathbb{D}}}
\newcommand{\FParHirr}{\mathcal{M}_{FParH}^{\mathbb{D}}}
 \newcommand{\FParH}{\mathcal{M}_{FParH}}
 
 \newcommand{\FPar}{\mathcal{M}_{FPar}}
 
  \newcommand{\DiagFParH}{\mathcal{M}_{FParH}^{\Delta}}

\newcommand{\GL}{\mathrm{GL}}

\newcommand{\Aut}{\mathrm{Aut}}
\newcommand{\Enddiag}{\mathrm{End}^{\Delta}}
\newcommand{\End}{\mathrm{End}}

\newcommand{\Endn}{\mathrm{End}^{n}}
\newcommand{\Endp}{\mathrm{End}^{p}}
\newcommand{\Enddiagd}{\mathrm{End}^{\nabla,n}}
\newcommand{\DDelta}{\mathcal{D}_\bullet^{\Delta}}

\newcommand{\Jac}{\mathrm{Jac}}
\newcommand{\fq}{\mathfrak{q}}
\newcommand{\ft}{\mathfrak{t}}
\newcommand{\fn}{\mathfrak{n}}

\newcommand{\fgl}{\mathfrak{gl}}
\newcommand{\fp}{\mathfrak{p}}
\newcommand{\fqp}{\mathfrak{q}^{p}_{\mathbb{D}}}

\newcommand{\Ll}{\mathcal{L}}

\newcommand{\CC}{\mathbb{C}}
\newcommand{\ZZ}{\mathbb{Z}}

\begin{document}

\baselineskip=15pt

\title[Framed parabolic Higgs bundles]{Generalised integrable systems \\from framed parabolic Higgs bundles}

\author[I. Biswas]{Indranil Biswas}

\address{Department of Mathematics, Shiv Nadar University, NH91, Tehsil
Dadri, Greater Noida, Uttar Pradesh 201314, India}

\email{indranil.biswas@snu.edu.in, indranil29@gmail.com}

\author[M. Logares]{Marina Logares}

\address{Departamento de Álgebra, Geometría y Topología\\
 Instituto de Matemática Interdisciplinar (IMI)\\
Facultad de Ciencias Matemáticas\\
Universidad Complutense de Madrid\\
Plaza de las Ciencias, 3\\
28040 Madrid\\
Spain}

\email{mlogares@ucm.es}

\author[A. Pe\'on-Nieto]{Ana Pe\'on-Nieto}

\address{Ana Pe\'on-Nieto,
	Facultad de Matem\'aticas, Universidade de Santiago de Compostela, R\'ua de Lope Gomez de Marzoa s/n, 15705, Santiago de Compostela, Spain,\newline\newline \textit{and}
	\newline\newline\indent School of Mathematics,  University of Birmingham, Watson Building, Edgebaston, Birmingham B15 2TT, UK}
\email{ana.peon@usc.es,
	a.peon-nieto@bham.ac.uk}

\author[S. Szab\'o]{Szil\'ard Szab\'o}
\address{Institute of Mathematics, Faculty of Science, E\"otv\"os Lor\'and University, P\'azm\'any P\'eter s\'et\'any 1/C, Budapest, Hungary, H-1117; Alfr\'ed R\'enyi Institute of Mathematics,
Re\'altanoda utca 13-15., Budapest 1053, Hungary}
\email{szilard.szabo@ttk.elte.hu, szabo.szilard@renyi.hu}

\thanks{I.B. is partially supported by a J. C. Bose Fellowship (JBR/2023/000003). M. L. was supported by the Spanish research grant number PID2021-124440NB,  Santander-UCM PR44/21-29924 and by the National Science Foundation under grant No. DMS-1928930, while M.L. was in residence at the Simons Laufer Mathematical Sciences Institute (previously known as MSRI) Berkeley, California, during Fall 2022 Semester. A.P-N. acknowledges support from the following funding schemes:  Proyectos de Generación del Conocimiento 2023  project  ref.  PID2023-147785NA-I0, funded by  MICIU/AEI
/10.13039/501100011033 and the 
FSE+; Proyectos de Colaboración Internacional 2024, project ref. PCI2024-155049-2, funded by 
MICIU/AEI
/10.13039/501100011033 y
Cofunded by the European Union; Proyectos de Consolidación Investigadora 2022, project ref. CNS2022-136042, funded by MICIU/AEI
/10.13039/501100011033 and the European Union
NextGenerationEU/PRTR; H2020-MSCA-IF-2019, Agreement n.897722 (GoH). 
Sz. Sz. was supported by the grants K146401 and  KKP144148 of the National Research, Development and Innovation Office.}



\begin{abstract}
We study the moduli spaces of irregular parabolic Higgs bundles and framed irregular parabolic Higgs 
bundles, considering flags over reduced divisors. We study the Poisson (respectively symplectic) geometry of the  moduli space of irregular parabolic Higgs bundles
(respectively, framed irregular parabolic Higgs bundles). These structures and the corresponding irregular Hitchin fibrations are investigated. From the latter, we obtain a generalised algebraically completely integrable system given by  diagonally framed irregular parabolic Higgs bundles. Its fibers realise Serre--Rosenlicht generalised Jacobians with nontrivial additive part. We generalise our results to the setup of non-reduced flags suitable for the non-abelian Hodge correspondence, and compare both approaches.
\end{abstract}

\maketitle

\tableofcontents

\section{Introduction} 

The moduli space of Higgs bundles over curves \cite{Hi0}, where a Higgs bundle consists of a pair 
$(E,\theta)$ of a holomorphic vector bundle $E$ and a Higgs field $\theta \in 
H^0(X,\operatorname{End}(E)\otimes K_X)$, and its variations such as parabolic Higgs bundles and Hitchin 
pairs, have now been studied for over three decades. Their rich geometric structure and connections with physics
have been exploited in diverse contexts within mathematical physics. For instance, they appear in
the physics literature as Coulomb branches for 4d $\mathcal{N}=2$ SCFTs \cite{SW,KW}, and, via the Hitchin 
fibration, give rise to algebraically completely integrable systems. In particular, certain loci in these 
moduli spaces can be identified with spaces of solutions to integrable hierarchies such as the KP equation 
\cite{TV}.

Among the various generalisations of Higgs bundles, the study of meromorphic Higgs bundles (i.e., those 
having Higgs fields with poles of any order) was initiated in \cite{Bot}, \cite{Ma}. These works show that 
the corresponding moduli spaces carry a natural holomorphic Poisson structure, whose symplectic leaves are 
obtained by fixing the (scheme-theoretic) intersection of the spectral curves with the polar divisor, equivalently the coadjoint orbit of the Higgs field in a certain algebraic group.

Another important direction concerns Higgs bundles endowed with additional structure at the poles. In 
particular, Higgs fields compatible with a parabolic structure on the underlying vector bundle, allowing 
irregular singularities (i.e., higher order poles), were studied in \cite{BBoalch}. The study of the corresponding moduli
problem for irregular connections was initiated in \cite{Boalch1}.

Recently, moduli spaces of irregular parabolic Higgs bundles have also attracted considerable interest; see 
for instance \cite{KS} for the relationship with the wall-crossing phenomenon for Donaldson--Thomas 
invariants, \cite{Sz_BNR} for a refinement of the spectral correspondence, 
and \cite{ISS1}, \cite{ISS2}, \cite{ISS3} for the real $4$-dimensional examples related to the Painlev\'e 
systems.
The Hitchin map has been studied in the parabolic case in \cite{SWW}, \cite{LL}.

On the other hand, moduli spaces of framed objects sometimes have a natural geometric significance.
In particular, they often carry a holomorphic symplectic structure. Perhaps, 
one of the first instances of this observation was the moduli space of framed instantons on $\mathbb{R}^4$, 
which carries a hyperK\"ahler metric \cite{Mac}.

Simpson in \cite{Si1} uses framings to rigidify moduli problems of Higgs bundles, an idea which is still 
frequently used. In the context of parabolic vector bundles, framings were introduced by Hurtubise, Jeffrey and 
Sjamaar in \cite{HuJS} as master spaces. Logares--Martens \cite{LM} also considered framings for parabolic 
Higgs bundles, and proved the corresponding moduli space to be a torsor over the moduli space of parabolic 
Higgs bundles.

This paper grew out of an effort to understand the right notion of a framing for irregular parabolic Higgs 
bundles, namely one for which the moduli space of framed irregular parabolic Higgs bundles admits a 
holomorphic symplectic (rather than just Poisson) structure. 

It also constitutes a natural continuation of the programme initiated in \cite{BLP,BLP2} by considering parabolic
bundles together with an irregular Higgs field and a framing.

The moduli space of parabolic Higgs bundles with effective (including non-reduced) divisors was constructed 
in \cite{Y} by Yokogawa, and it has been further investigated --- in the context of string theory --- in 
\cite{CDDP}.

In Section \ref{sec2}, we define framings of irregular parabolic Higgs bundles.
In Section \ref{sec3}, we study the deformation theory of the moduli space of irregular parabolic Higgs bundles, and define a natural Poisson structure on it.
In Section \ref{sec4}, we study the symplectic leaves of the moduli space of parabolic irregular Higgs bundles.
For this purpose, we define an algebraic group $G$ that acts simply transitively on framings of an irregular parabolic Higgs bundle.
Symplectic leaves are then obtained by fixing an adjoint orbit of $G$.
In Section \ref{sec5} we prove that the moduli space of framed parabolic irregular Higgs bundles carries a natural holomorphic symplectic structure (Theorem \ref{thm:symplectic_structure}). In Section \ref{sec6} we study the Hitchin map for both moduli spaces of irregular parabolic Higgs bundles, $\mathcal{M}_{ParH}$, and framed irregular parabolic Higgs bundles, $\mathcal{M}_{FParH}$. We also study the Hamiltonian systems provided by these maps. The methodology is adapted from that of \cite{BLP, Bot, BNR, Hi, LM, Ma, Nitin, Y}; the results in this section are analogous to these previous results so we aim to provide a more detailed insight for this general case. 
In Section \ref{sec7}, we find a subspace of the moduli space which is a generalised integrable system in the sense of \cite{KS}.

\section{Framed parabolic Higgs bundles}\label{sec2}

Let $X$ be a compact connected Riemann surface of genus $g$, which we also view as a smooth projective curve over
$\CC$. We work with algebraic families. For bundles on $X$ we use the algebraic and holomorphic descriptions interchangeably by GAGA. Fix a nonempty finite subset
\begin{equation}\label{e1}
D\,:=\, \{x_1,\, \cdots,\, x_\ell\}\, \subset\, X\, .
\end{equation}

Let $E$ be a holomorphic vector bundle of rank $r$ on $X$. The fibre of $E$ over any point $x\, \in\, X$
will be denoted by $E_x$. A \textit{quasi-parabolic structure}, over $D$, on
$E$ is a filtration by complex subspaces
\begin{equation}\label{e2}
E_x\,=\, E_{x,0}\,\supset\, E_{x,1}\,\supset\,\cdots\,\supset\,
E_{x,r_x}\,\supset\, E_{x,r_x+1}\,=\, \{0\}
\end{equation}
for each $x\,\in\, D$. A \emph{parabolic structure} on $E$ is
a quasi-parabolic structure as above together with rational numbers
\begin{equation}\label{eq:par_weights}
0\,\le\,\alpha_{x,0}\,<\, \alpha_{x,1}\,<\, \cdots\,<\,
\alpha_{x,r_x}\,<\, 1 \, ,
\end{equation}
which are called \textit{parabolic weights}. The weight $\alpha_{x,j}$ in \eqref{eq:par_weights}
is attached to the graded piece $E_{x,j}/E_{x,j+1}$ in \eqref{e2}.
The collection $\{ \alpha_{x,j} \}_{j=0}^{r_x}$ will be denoted by $\alpha_x$, and the collection $\{ \alpha_x
\}_{x\in D}$ will be denoted by $\alpha$.
A \textit{parabolic vector bundle} over $X$ of rank $r$ is a
holomorphic vector bundle of rank $r$ on $X$ equipped with a
quasi-parabolic structure over $D$ together
with parabolic weights \cite{MS,MY}.

For a parabolic vector bundle $E_\star\,:=\,
(E,\,\{E_{x,j}\},\, \alpha )$ as above, its \textit{parabolic degree} is
defined to be
$$
\text{par-deg}(E_\star)\, :=\, \deg(E)+ \sum_{x\in D}\sum_{j=0}^{r_x}
m_{j}(x)\cdot \alpha_{x,j} \, ,
$$
where $m_{j}(x)\,:=\, \dim(E_{x,j}/E_{x,j+1})$, which is known as the \emph{multiplicity of the weight} $\alpha_{x,j}$.
The \emph{parabolic slope} is defined to be
$$
\text{par-}\mu(E_\star)\,:=\,\text{par-deg}(E_\star)/{\rm rank}(E).
$$
By a subbundle we mean a locally free subsheaf with locally free quotient. Any holomorphic subbundle $F$ of $E$
has a parabolic structure induced by the
parabolic structure on $E$. We take the intersections $F_x\cap E_{x,j}$, retaining the weights of the nonzero
graded pieces. The resulting parabolic vector
bundle will be denoted by $F_\star$. A parabolic vector bundle is called
\textit{stable} (respectively, \textit{semistable}) if
$$
\text{par-}\mu(F_\star)\,<\,\text{par-}\mu(E_\star)\ \ {\rm (respectively, }\ \text{par-}\mu(F_\star)
\,\leq\,\text{par-}\mu(E_\star)
{\rm )}
$$
for all holomorphic subbundles $0\, \not=\, F\,\subsetneq\, E$.

\begin{definition}\label{defp}
Let us denote by $P_x\,\subset\, \mathrm{GL}(E_x)$ the parabolic subgroup stabilising the filtration \eqref{e2},
by $U_x\, \subset\,P_x$ its unipotent radical, and by $\mathfrak{p}_x\supset \mathfrak{n}_x$ their respective Lie
algebras.
We encode the parabolic structure at each marked point $x\,\in\, D$ by the pair $(\alpha_x,\,P_x)$.
We call the conjugacy class $[P_x]$ of $P_x$ together with the weights $\alpha_x$ the \emph{parabolic type} at
$x$. Equivalently, the parabolic type $(\alpha_x,\,[P_x])$ is the data of the dimensions of the graded pieces
of \eqref{e2} and the parabolic weights.
\end{definition}

For each $x\,\in\, D$ in \eqref{e1}, fix a positive integer $n_x$.
Define the divisors
\begin{equation}\label{d0}
\mathbb{D}=\sum_{x\in D} n_x\cdot x,\qquad{\mathbb D}_0\, :=\,
{\mathbb D}- D\,=\, \sum_{x\in D} n_x\cdot x-\sum_{x\in D} x\,=\,
\sum_{x\in D} (n_{x}-1)\cdot x\, .
\end{equation}
We write $n=\deg\DD=\sum_{x\in D} n_x$ and regard $D$ also as the reduced divisor underlying $\DD$.
The holomorphic line bundle $K_X\otimes {\mathcal O}_X({\mathbb D})$, where $K_X$
is the canonical bundle of $X$, will be denoted by
$K_X({\mathbb D})$. The restriction of any holomorphic vector bundle $V$ on $X$
to $\mathbb D$
(respectively, ${\mathbb D}_0$) will be denoted by $V\vert_{\mathbb D}$ (respectively, $V\vert_{{\mathbb D}_0}$).

Let $E_\star$ be a parabolic vector bundle.
Let
\begin{equation}\label{e3}
\text{End}^p(E)\, \subset\, \text{End}(E)
\end{equation}
be the subsheaf of parabolic endomorphisms of $E$, i.e., the subsheaf defined by the condition
$$
s(x)(E_{x,j})\ \subset\ E_{x,j}
$$
for all $x\, \in\, D$ in the domain of $s$,  a section of $\text{End}(E)$,  and all
$0\, \leq\, j\, \leq\, r_{x}$. Similarly, define
\begin{equation}\label{e4}
\text{End}^n(E)\, \subset\, \text{End}^p(E)\, \subset\, \text{End}(E)
\end{equation}
to be the subsheaf of strongly parabolic endomorphisms, namely, endomorphisms defined by the condition
$$
s(x)(E_{x,j})\, \subset\, E_{x,j+1}
$$
for all $x\, \in\, D$ in the domain of $s$ and all $0\, \leq\, j\, \leq\, r_{x}$.

An \textit{irregular Higgs field} on $E_\star$ is a holomorphic section
\begin{equation}\label{eth}
\theta\, \in\, H^0(X,\, \text{End}^p(E)\otimes K_X({\mathbb D})).
\end{equation}
Thus, in a local coordinate $z$ centred at $x$, writing
$\theta=(A_0+A_1z+\cdots)\,dz/z^{n_x}$, we require $A_0$ to preserve \eqref{e2}.
The order of the pole is allowed to be smaller than $n_x$.
An \textit{irregular parabolic Higgs bundle} is a parabolic vector bundle equipped with an irregular Higgs field.
An irregular parabolic Higgs bundle $(E_{\star},\, \theta)$ is
called
\textit{stable} (respectively, \textit{semistable}) if
$$
\text{par-}\mu(F_\star)\,<\,\text{par-}\mu(E_\star)\ \ {\rm (respectively, }\ \text{par-}\mu(F_\star)
\,\leq\,\text{par-}\mu(E_\star)
{\rm )}
$$
for all holomorphic subbundles $0\, \not=\, F\,\subsetneq\, E$ satisfying the condition that
$$
\theta(F)\, \subset\, F\otimes K_X({\mathbb D})\, .
$$

We denote by
$$
\mathcal{M}_{ParH}(r,d, \alpha, [P])
$$
the \emph{moduli space of stable irregular parabolic Higgs bundles} of rank $r$, degree $d$ and
parabolic type $(\alpha_x, \, [P_x])$ at every $x\,\in\, D$. We write $\mathcal{M}_{ParH}$ when the rank, degree and parabolic
type are fixed. We use the stable locus of the quasi-projective coarse moduli space constructed in \cite{Y}, with
the filtration along $D$ and twisting line bundle $K_X({\mathbb D})$. Its smoothness also follows from the deformation
calculation in Section \ref{sec3}. Statements about dimensions of moduli spaces are understood at their points, whenever they are nonempty.

Let $\mathcal{O}_{\mathbb{D}}\,:= \,\mathcal{O}_{X}/ \mathcal{O}_{X}(-\mathbb{D})$ and
$\mathcal{O}_{\mathbb{D}_0}\,:= \,\mathcal{O}_{X}/ \mathcal{O}_{X}(-\mathbb{D}_0)$ be the
structure sheaves of the divisors $\mathbb{D}$ and $\mathbb{D}_0$ respectively. The natural inclusion
map $\mathcal{O}_{X}(-\mathbb{D})\, \hookrightarrow\, \mathcal{O}_{X}(-\mathbb{D}_0)$ (see 
\eqref{d0}) produces a projection
$$
\mathcal{O}_{\mathbb{D}}\ \longrightarrow\ \mathcal{O}_{\mathbb{D}_0}\ \longrightarrow\ 0.
$$
This projection fits in the short exact sequence
\begin{equation}\label{sh1}
0 \, \longrightarrow\, \bigoplus_{x\in D} (K^{\otimes(n_x-1)}_X)_{x}  \, \longrightarrow\, 
\mathcal{O}_{\mathbb{D}}\, \longrightarrow\, \mathcal{O}_{\mathbb{D}_0} \, \longrightarrow\, 0
\end{equation}
(see \eqref{d0} for $n_x$). Note that
\begin{equation}\label{eq:I_D0}
   \mathcal{I}_{\mathbb{D}_0}\,:=\, \bigoplus_{x\in D} (K^{\otimes(n_x-1)}_X)_{x} 
\end{equation}
is the ideal of $\mathbb{D}_0$ as a subscheme of $\mathbb{D}$.

A \emph{framing} of a holomorphic vector bundle $E$ on $X$ of rank $r$ over $\mathbb{D}$ is an isomorphism
$$
\phi\ :\ {\mathcal O}^{\oplus r}_{\mathbb D}\ \longrightarrow\ E\vert_{\mathbb D}
$$
of ${\mathcal O}_{\mathbb D}$-modules. A framed vector bundle is a holomorphic vector bundle
equipped with a framing. We denote by $\phi_x\,:\,\CC^r\,\longrightarrow\, E_x$ the value of $\phi$ at $x\,\in\, D$.

For every $x\,\in\, D$ fix a reference flag $F^{\rm ref}_{x,\bullet}$ of $\CC^r$ whose graded pieces have the same
dimensions as those of \eqref{e2}. We take the reference flags to be spanned by consecutive vectors of the standard basis.
A \emph{compatible framing} of $E_\star$ is a framing $\phi$ of $E$
over $\mathbb D$ compatible with the flags, meaning that
\begin{equation}\label{eq:compatible_framing}
\phi_x(F^{\rm ref}_{x,j})\,=\, E_{x,j}
\end{equation}
for all $x\,\in\, D$ and all $0\,\le\, j\,\le\, r_x$.

From \eqref{sh1} we conclude that a framing $\phi$ of $E$ produces the following commutative diagram
\begin{equation}\label{sh2}
\begin{matrix}
0 & \longrightarrow & \bigoplus_{x\in D}((K^{\otimes(n_x-1)}_X)_{x})^{\oplus r} & \longrightarrow &
\mathcal{O}^{\oplus r}_{\mathbb{D}} & \longrightarrow & \mathcal{O}^{\oplus r}_{\mathbb{D}_0} & \longrightarrow \,& 0\\
&& \,\,\,\,\Big\downarrow\phi_0 && \,\, \Big\downarrow\phi && \,\,\,\,\Big\downarrow\phi_1\\
0 & \longrightarrow & \bigoplus_{x\in D}(E\otimes K^{\otimes(n_x-1)}_X)_{x} & \longrightarrow &
E\vert_{\mathbb D} & \longrightarrow & E\vert_{\mathbb{D}_0} & \longrightarrow & 0
\end{matrix}
\end{equation}
where $\phi_0$ and $\phi_1$ are induced by $\phi$; both of them are isomorphisms because $\phi$ is so.
Note that $\phi_0\,=\,\bigoplus_{x\in D}\phi_x\otimes {\rm Id}_{(K^{\otimes(n_x-1)}_X)_{x}}$, so it only depends on
the value of $\phi$ on $D$. Indeed, in a local coordinate $z$ at $x$,
$\phi(z^{n_x-1}v)=z^{n_x-1}\phi_x(v)\pmod {z^{n_x}}$ for $v\in\CC^r$.
Thus compatibility with the flags can be checked on $\phi_0$ or, if $n_x>1$, on $\phi_1(x)=\phi_x$.

Let $\phi$ and $\psi$ be two framings with $\phi_1\,=\,\psi_1$. Then $\phi-\psi$ takes values in the kernel of the
projection $E\vert_{\mathbb D}\,\longrightarrow\, E\vert_{\mathbb{D}_0}$, and it vanishes on the sections of
$\mathcal{O}^{\oplus r}_{\mathbb{D}}$ that vanish on $D$. Hence there is a unique homomorphism
$\eta\,=\,\bigoplus_{x\in D}\eta_x$ making the following diagram commute
\begin{equation}\label{sh3}
\xymatrix{
\mathcal{O}^{\oplus r}_{\mathbb{D}} \ar[r]^{\phi-\psi} \ar[d] & E\vert_{\mathbb D} \\
\mathcal{O}^{\oplus r}_{D} \ar[r]^-{\eta} & \bigoplus_{x\in D}(E\otimes K^{\otimes(n_x-1)}_X)_{x} \ar@{^(->}[u]
}
\end{equation}
where the left vertical arrow is the restriction to $D$, and
$\eta_x\,:\,\CC^r\,\longrightarrow\, E_x\otimes (K^{\otimes(n_x-1)}_X)_{x}$. In a local coordinate $z$ at $x$, the map
$\eta_x$ is the difference of the coefficients of $z^{n_x-1}$ of $\phi$ and $\psi$, multiplied by $(dz)^{\otimes(n_x-1)}$.

Two compatible framings $\phi$ and $\psi$ of the parabolic vector bundle $E_\star$ will be called {\it equivalent}
if the following  two conditions hold:
\begin{enumerate}
\item[(F1)]\label{it:cond_fr1} The two homomorphisms $\phi_1,\, \psi_1\, :\, \mathcal{O}^{\oplus r}_{\mathbb{D}_0}\, \longrightarrow\,
E\vert_{\mathbb{D}_0}$ coincide (see \eqref{sh2}; $\psi_1$ is the homomorphism induced by $\psi$).

\item[(F2)]\label{it:cond_fr2} For every $x\, \in\, D$, there is a homomorphism $N_x\,:\, E_{x}\,\longrightarrow\,
E_{x}\otimes (K^{\otimes(n_x-1)}_X)_{x}$ such that
\begin{itemize}
\item $N_x(E_{x,j})\, \subset\, E_{x,j+1}\otimes (K^{\otimes(n_x-1)}_X)_{x}$ for all $0\, \leq\, j\, \leq\, r_x$ (see
\eqref{e2}), and

\item $\eta_x\,=\, N_x\circ \psi_x$ (see \eqref{sh3}).
\end{itemize}
\end{enumerate}

\begin{remark}\label{remp}
Choose a local coordinate $z$ at $x$ and write $N_x\,=\, N\otimes (dz)^{\otimes(n_x-1)}$. Then the endomorphism
${\rm Id}_{E_x}+ N$ lies in $U_x$; see Definition \ref{defp}. Under (F1), condition (F2) at $x$ is equivalent to
$$
\phi\,=\,({\rm Id}+z^{n_x-1}N)\circ\psi\pmod {z^{n_x}}\, .
$$
When $n_x\,=\,1$, condition (F1) is empty at $x$, and
(F2) says that $\phi_x\,=\,({\rm Id}_{E_x}+N_x)\circ\psi_x$.
\end{remark}

\begin{definition}
\label{def:framing}
A \textit{parabolic framing} $\phi$ of a parabolic vector bundle
$E_\star$ is an equivalence class of compatible framings of $E_\star$ over $\mathbb D$. From now on, we write
$\widehat\phi$ for a representative when it is necessary to distinguish it from the class $\phi$. We shall also describe a framing by the corresponding trivialisation, in which case we use the inverse isomorphism.

A \textit{framed} parabolic vector bundle, $(E_\star,\, \phi)$, is a parabolic vector bundle equipped with
a parabolic framing.

A \textit{framed irregular parabolic Higgs bundle} $(E_\star,\, \theta,\, \phi)$ is an irregular parabolic
Higgs bundle $(E_\star,\, \theta)$ equipped with a parabolic framing $\phi$ of $E_\star$.
We occasionally omit the adjective irregular when the divisor $\DD$ is understood. An isomorphism of framed
objects is an isomorphism of the underlying parabolic bundles, intertwining the Higgs fields when present, which
carries one parabolic framing to the other.
\end{definition}

We say that a framed parabolic vector bundle is \emph{stable (respectively, semistable)} if its underlying
parabolic vector bundle is stable (respectively, semistable). Similarly,
a framed irregular parabolic Higgs bundle is \emph{stable (respectively, semistable)} if its underlying
irregular parabolic Higgs bundle is stable (respectively, semistable).

We will denote by
$$\mathcal{M}_{FParH}(r,d,\alpha, [P])$$
the moduli space of stable framed irregular parabolic Higgs bundles with rank $r$, degree $d$ and parabolic
type $(\alpha, \,[P])$. The abbreviated notation $\mathcal{M}_{FParH}$ will be used whenever the rank, degree and
parabolic type are fixed.

\begin{remark}\label{notGIT}
As we shall see in Section \ref{subsec:moduliconstruction}, we construct the framed moduli space over
the stable locus of the unframed moduli space, without imposing a separate GIT stability condition on the framing.
\end{remark}

\subsection{The framed moduli spaces}\label{subsec:moduliconstruction}

We fix the rank, the degree and the parabolic type. Let $R_x=\mathcal O_{X,x}/\mathfrak m_x^{n_x}$, where
$\mathfrak m_x$ is the maximal ideal at $x$. Denote by $P_x^{\rm ref}$ the stabiliser of $F^{\rm
ref}_{x,\bullet}$, by $U_x^{\rm ref}$ its unipotent radical and by $\fp_x^{\rm ref}$ and $\fn_x^{\rm ref}$ their
respective Lie algebras. A compatible framing identifies these groups and Lie algebras with those in
Definition \ref{defp} by evaluation at $x$. We omit the superscript $\mathrm{ref}$ when working in the reference
basis. We write $\mathfrak l_x$ for the block diagonal Levi subalgebra in this basis.

Consider the subgroups of $\GL_r(R_x)$
$$
\begin{aligned}
H_x&\,=\,\{h\in\GL_r(R_x)\,\mid\, h(x)\in P_x^{\rm ref}\},\\
K_x&\,=\,{\rm Id}+\fn_x^{\rm ref}\otimes_{\CC}
             (\mathfrak m_x^{n_x-1}/\mathfrak m_x^{n_x}).
\end{aligned}
$$
For $n_x=1$ we have $H_x=P_x^{\rm ref}$ and $K_x=U_x^{\rm ref}$. If $n_x>1$, the ideal $\mathfrak
m_x^{n_x-1}/\mathfrak m_x^{n_x}$ has square zero. In this case $K_x$ is a vector group and conjugation by $h\in
H_x$ acts on its matrix coefficient through $h(x)$. In both cases $K_x$ is normal in $H_x$. Set
\begin{equation}\label{eq:unipotent}
 H=\prod_{x\in D}H_x,\qquad U=\prod_{x\in D}K_x,\qquad
 G_x=H_x/K_x,\qquad G=H/U,\qquad \overline G=G/\CC^\times,
\end{equation}
where $\CC^\times$ denotes the image in $G$ of the constant scalars embedded diagonally at all points of $D$.
This subgroup of $H$ meets $U$ trivially.

Let $(\mathcal E_\star,\theta)$ be a family of irregular parabolic Higgs bundles on $X\times T$, with flags of
subbundles along $D\times T$. Denote by $\mathcal F(\mathcal E_\star)$ the sheaf on $T$ of isomorphisms
\begin{equation}\label{a1}
\widehat\phi\ :\ \mathcal O_{\DD\times T}^{\oplus r}\ \longrightarrow\
\mathcal E\vert_{\DD\times T}
\end{equation}
carrying the reference flags onto the given flags on $D\times T$. It is a right $H$-torsor under precomposition.
Indeed, locally on $T$ we may choose bases adapted to the flags on $D\times T$ and lift them to $\DD\times T$. By
Nakayama's lemma the lifts are again bases. Two such choices differ by a unique section of $H\times T$.

By (F1) and (F2), two compatible framings $\widehat\phi$ and $\widehat\psi$ are equivalent precisely when
$\widehat\psi^{-1}\circ\widehat\phi$ takes values in $U$. Thus a parabolic framing of a family is a section of
the quotient sheaf $\mathcal F(\mathcal E_\star)/U$, a right $G$-torsor. This description commutes with base
change. In particular, the parabolic framings of a fixed $E_\star$ form a $G$-torsor.

Conversely, a representative $\widehat\phi$ determines the flags by \eqref{eq:compatible_framing}. Since $K_x$ preserves the reference flag at $x$, these flags depend only on its class. The same holds for a family, in particular over the dual numbers. Thus deforming the framing already deforms the flags.

Let $M_{FParH}$ be the contravariant functor from locally Noetherian $\CC$-schemes to sets which assigns to $T$
the set of isomorphism classes of families $(\mathcal E_\star,\theta,\phi)$ over $T$ whose underlying irregular
parabolic Higgs bundles are stable on every geometric fibre. Morphisms of schemes act by pullback.

\begin{proposition}\label{prop:mod_FParH}
The functor $M_{FParH}$ is represented by a quasi-projective scheme $\FParH$. The forgetful morphism
$$
\zeta_H\ :\ \FParH\ \longrightarrow\ \ParH,\qquad
(E_\star,\theta,\phi)\ \longmapsto\ (E_\star,\theta)
$$
is a principal $\overline G$-bundle in the \'etale topology.
\end{proposition}

\begin{proof}
We first check which part of the construction descends to the coarse moduli space.

\begin{lemma}\label{lem:descent_frames}
For local universal families $(\mathcal E_{i,\star},\theta_i)$ over an \'etale cover $U_i\to\ParH$, the torsors
$$
 B_i\,=\,\bigl(\mathcal F(\mathcal E_{i,\star})/U\bigr)/\CC^\times
$$
descend canonically to a principal $\overline G$-bundle over $\ParH$.
\end{lemma}
\begin{proof}
In the construction of \cite[proof of Theorem 2.8]{Y}, simplicity makes the action of the projective
linear group on the stable parameter scheme free. Hence the quotient is a principal bundle in the
\'etale topology by \cite[Lemma 1.24]{Si1}. Thus local universal families exist and, on choosing bases
of sections of a sufficiently large twist, any two families inducing the same map to $\ParH$ are
locally isomorphic, uniquely up to a scalar.

Let $U_{ij}=U_i\times_{\ParH}U_j$ and let $p_2:X\times U_{ij}\longrightarrow U_{ij}$ be the projection.
We use the same notation for the pullbacks of the two families to $X\times U_{ij}$. The sheaf of
isomorphisms from the $i$-th family to the $j$-th is a $\CC^\times$-torsor on $U_{ij}$. Let $L_{ij}$
be the line bundle whose local generators are these isomorphisms. Evaluation identifies
$\mathcal E_i\otimes p_2^*L_{ij}$ with $\mathcal E_j$. We denote its inverse by
$$
\Phi_{ij}\,:\, \mathcal E_j\,\longrightarrow\,\mathcal E_i\otimes p_2^*L_{ij}.
$$
It preserves the parabolic filtrations and intertwines $\theta_j$ and $\theta_i\otimes{\rm Id}_{p_2^*L_{ij}}$.

Choose a generator $\ell$ of $L_{ij}$ over an open subset $V$ of $U_{ij}$ and denote by $\ell^{-1}$
the dual generator. The isomorphism $\Psi_{ij}=({\rm Id}_{\mathcal E_i}\otimes p_2^*\ell^{-1})\circ\Phi_{ij}$
over $X\times V$ takes a compatible framing $\widehat\phi$ of $\mathcal E_j$ to the framing
$$
\widehat\phi^{(\ell)}\,=\,\Psi_{ij}\vert_{\DD\times V}\circ\widehat\phi
$$
of $\mathcal E_i$. If $\ell'=c\ell$ for some $c\in H^0(V,\mathcal O_V^\times)$, then
$$
\widehat\phi^{(\ell')}\,=\,(p_2^*c^{-1})\,\widehat\phi^{(\ell)}.
$$
Since the same scalar acts at all the marked points, these two framings have the same image in $B_i$.
Hence we have a well-defined $\overline G$-equivariant isomorphism
\begin{equation}\label{eq:induced_frame}
 t_{ij}\,:\, B_j\vert_{U_{ij}}\,\longrightarrow\, B_i\vert_{U_{ij}},\qquad
 [\widehat\phi]\,\longmapsto\,[\widehat\phi^{(\ell)}].
\end{equation}
On a triple overlap the local isomorphisms satisfy $\Psi_{ij}\circ\Psi_{jk}=c_{ijk}\Psi_{ik}$ for
some local unit $c_{ijk}$, by simplicity. Hence $t_{ij}\circ t_{jk}=t_{ik}$. Since $\overline G$ is
affine, effective descent gives a principal
$\overline G$-bundle $B\to\ParH$.
\end{proof}

Since $B\to\ParH$ is affine of finite type, $B$ is quasi-projective.

It remains to check the representing property. Let $(\mathcal E_\star,\theta,\phi)$ be a family of triples
on $X\times T$. Forgetting $\phi$ gives a morphism $f:T\to\ParH$. Over $T_i=T\times_{\ParH}U_i$ we may
locally identify $(\mathcal E_\star,\theta)$ with the pullback of $(\mathcal E_{i,\star},\theta_i)$. Under
such an identification $\phi$ gives a section of the pullback of $\mathcal F(\mathcal E_{i,\star})/U$.
Changing the identification multiplies this section by a unit, so its image in the pullback of $B_i$ is
independent of the choice. By \eqref{eq:induced_frame} these images agree on overlaps and hence give a
morphism $T\to B$ over $\ParH$.

Conversely, given a morphism $T\to B$, let $f$ be its composite with $B\to\ParH$. Over $T_i$ the
corresponding section of the pullback of $B_i$ lifts locally to a parabolic framing $\phi_i$, since
$\mathcal F(\mathcal E_{i,\star})/U\to B_i$ is a $\CC^\times$-torsor. On an overlap, choose locally an
isomorphism $\Psi_{ij}$ from the $j$-th underlying family to the $i$-th. As the two sections correspond
under \eqref{eq:induced_frame}, there is a local unit $a_{ij}$ such that
$$
\Psi_{ij}\phi_j\,=\,a_{ij}\phi_i.
$$
Thus $F_{ij}=a_{ij}^{-1}\Psi_{ij}$ carries $\phi_j$ to $\phi_i$. This isomorphism of triples is unique,
since the only scalar preserving a parabolic framing is the identity. It therefore glues over the whole
overlap. On a triple overlap both $F_{ij}\circ F_{jk}$ and $F_{ik}$ carry $\phi_k$ to $\phi_i$, so they
coincide. The bundles, flags, Higgs fields and parabolic framings thus descend to a family of triples
on $X\times T$.

The two constructions are inverse to each other locally, and the uniqueness of the isomorphisms of
framed families shows that they are inverse globally. They commute with base change. Hence $B$
represents $M_{FParH}$ and the projection $B\to\ParH$ is the forgetful morphism $\zeta_H$.
\end{proof}

\begin{remark}
The same construction, omitting the Higgs field, gives the moduli space $\FPar$ of stable framed parabolic vector
bundles and a principal $\overline G$-bundle $\zeta:\FPar\to\Par$ over the moduli space of stable parabolic
vector bundles \cite{MY}. In both cases passage from $G$ to $\overline G$ accounts for the automorphisms of the
underlying stable object.
\end{remark}

\section{Deformation theory and Poisson structure of  irregular parabolic Higgs bundles}\label{sec3}

In this section we study the infinitesimal deformations of framed parabolic
vector bundles and of irregular parabolic Higgs bundles.

\begin{lemma}\label{lm:defs_fpb}
The infinitesimal deformations of any framed parabolic
vector bundle $(E_\star,\, \phi)$ over $X$ are parametrized by
$H^1(X,\, {\rm End}^n(E)\otimes {\mathcal O}_X(-{\mathbb D}_0))$, where ${\rm End}^n(E)$ is defined
in \eqref{e4}, and ${\mathbb D}_0$ is the divisor in \eqref{d0}.
\end{lemma}

\begin{proof}
A compatible framing of $E_\star$ determines the parabolic structure by~\eqref{eq:compatible_framing}.
It follows that every infinitesimal deformation of a framed holomorphic bundle gives rise to a unique infinitesimal deformation of the underlying compatible parabolic structure too.
Therefore, our task is equivalent to finding the vector space of  infinitesimal deformations of the framed vector bundle $(E ,\, \phi)$, up to the equivalence relation defined by (F1), (F2).

Now, the infinitesimal deformations of $(E,\, \psi)$, where $\psi$ is a framing of the holomorphic vector bundle
$E$ over ${\mathbb D}$, are parametrized by $H^1(X,\, {\rm End}(E)\otimes {\mathcal O}_X(-{\mathbb D}))$ \cite[Lemma 2.5]{BLP}.
Next we observe that the vector
bundle ${\rm End}^n(E)\otimes {\mathcal O}_X(-{\mathbb D}_0)$ fits in the short exact sequence
\begin{equation}\label{eq:End_n_from_End}
0\, \longrightarrow\, {\rm End}(E)\otimes {\mathcal O}_X(-{\mathbb D}) \, \longrightarrow\, {\rm End}^n(E)
\otimes {\mathcal O}_X(-{\mathbb D}_0)\, \, \longrightarrow\, 
\bigoplus_{x\in D} \mathfrak{n}_x\otimes (K_X)^{\otimes (n_x-1)}_x \, \longrightarrow\,  0\, ,
\end{equation}
where $\mathfrak{n}_x$ is the space of all nilpotent endomorphisms of $E_x$ with respect to the quasi-parabolic structure
$\{E_{x,j}\}$ of $E_x$ in \eqref{e2}. The sheaf $\mathfrak{n}_x\otimes (K_X)^{\otimes (n_x-1)}_x$ is supported
on the reduced point $x$. This short exact sequence produces the following long exact sequence of cohomologies
\begin{equation}\label{z1}
\bigoplus_{x\in D} \mathfrak{n}_x\otimes (K_X)^{\otimes (n_x-1)}_x\, \stackrel{\nu}{\longrightarrow}\, H^1(X,\, {\rm End}(E)\otimes
{\mathcal O}_X(-{\mathbb D})) \, \longrightarrow\, H^1(X,\,{\rm End}^n(E)
\otimes {\mathcal O}_X(-{\mathbb D}_0))\, \longrightarrow\, 0\, .
\end{equation}
The homomorphism $\nu$ in \eqref{z1} corresponds to the equivalence relation of framings in the definition
of parabolic framings. Consequently, the infinitesimal deformations of the framed
parabolic vector bundle $(E_\star,\, \phi)$ are parametrized by
the quotient $H^1(X,\, {\rm End}^n(E)\otimes {\mathcal O}_X(-{\mathbb D}_0))$ in \eqref{z1}.
\end{proof}

Fix the rank $r$, and the parabolic type at each $x\, \in\, D$
as in \eqref{eq:par_weights}. Consider the moduli space of stable irregular parabolic Higgs bundles
\begin{equation}\label{eq:mod_Higgs}
    \mathcal{M}_{ParH}.
\end{equation} 
Its points parametrize pairs $(E_\star,\,\theta)$, where $E_\star\,=\, (E,\,\{E_{x,j}\},\, \{\alpha_{x,j}\})$ is
a parabolic vector bundle, and $\theta\,\in\, H^{0}(X,\, \text{End}^{p}(E)\otimes K_{X}(\mathbb{D}))$
(see \eqref{eth}) is an irregular parabolic Higgs field on $E_\star$, such that $(E_\star,\, \theta)$ is stable.

Given $(E_{\star},\, \theta) \, \in\, {\mathcal M}_{ParH}$, consider the trace homomorphism
\begin{equation}\label{eq:Killing}
    \mathrm{tr}\ :\ \text{End}(E)\otimes \text{End}(E)\ \longrightarrow\
{\mathcal O}_X
\end{equation}
defined by $A\otimes B \, \longmapsto\, \text{trace}(AB)$. 
By a mild abuse of notation, we will call this pairing the Killing form. 
Note that its restriction to $\text{End}^p(E)\otimes\text{End}^n(E)\, \subset\,
\text{End}(E)\otimes \text{End}(E)$ (see \eqref{e3} and \eqref{e4})
factors through ${\mathcal O}_X(-D)\, \subset\, {\mathcal O}_X$.
So it produces a homomorphism
\begin{equation}\label{eq:sigma}
\sigma\, :\, \text{End}^p(E)\otimes\text{End}^n(E)\, \longrightarrow\,
{\mathcal O}_X(-D)\, \subset\, {\mathcal O}_X\, .
\end{equation}
It is straightforward to check that this pairing $\sigma$ is fiberwise nondegenerate, so $\sigma$
in \eqref{eq:sigma} produces isomorphisms
\begin{equation}\label{ed}
\text{End}^n(E)^{\vee} \,=\,\text{End}^p(E)\otimes{\mathcal O}_X(D)\ \ \text{ and }\ \
\text{End}^p(E)^{\vee}\,=\, \text{End}^n(E)\otimes {\mathcal O}_X(D)\, .
\end{equation}

Consider the $2$-term complex ${\mathcal C}_{\bullet}$ of coherent sheaves on $X$
\begin{equation}\label{eq:defs_M_H}
{\mathcal C}_{\bullet} \,\,:\,\,
{\mathcal C}_{0}\,\,=\,\, \text{End}^p(E)\,\, \xrightarrow{\,\,\,\text{ad}(\theta)\,\,\,} 
\,\, {\mathcal C}_{1}\,\,=\,\, \text{End}^p(E)\otimes K_X({\mathbb D}).
\end{equation}
The homomorphism $\mbox{ad}({\theta})$ in \eqref{eq:defs_M_H} is the Lie
bracket operation using the section $\theta$. Also, define the $2$-term complex of coherent sheaves
${\mathcal C}'_{\bullet}$ on $X$
\begin{equation}\label{eq:cot_M_H}
{\mathcal C}'_{\bullet} \,:\ \
{\mathcal C}'_{0}\,\,=\,\, \text{End}^n(E)\otimes {\mathcal O}_X(-{\mathbb D}_0) \,\,
\xrightarrow{\,\,\,\mbox{ad}({\theta})\,\,\,}\,\,
{\mathcal C}'_{1}\,\,=\,\, \text{End}^n(E)\otimes K_X(D),
\end{equation}
where $K_X(D)\,=\, K_X\otimes {\mathcal O}_X(D)$.

\begin{proposition}\label{prop1}
For any $(E_\star,\, \theta)\in\, {\mathcal M}_{ParH}$,
the tangent space $T_{(E_\star, \theta)}{\mathcal M}_{ParH}$ is given by the hypercohomology
$$
T_{(E_\star, \theta)}{\mathcal M}_{ParH}\,=\, {\mathbb H}^1({\mathcal C}_{\bullet})\, ,
$$
where ${\mathcal C}_{\bullet}$ is constructed in \eqref{eq:defs_M_H}. The cotangent space is
given by the hypercohomology
$$
T^*_{(E_\star, \theta)}{\mathcal M}_{ParH}\,=\, {\mathbb H}^1({\mathcal C}'_{\bullet})\, ,
$$
where ${\mathcal C}'_{\bullet}$ is constructed in \eqref{eq:cot_M_H}.
\end{proposition}

\begin{proof}
This is rather standard in deformation theory; we follow \cite{BR} and \cite{Thaddeus}. 
For each $i\,\in\, \{1,\, \cdots ,\, \ell\}$ pick an open coordinate disc $U_i$ centered about $x_i$ such that for each
$i_1 \,\neq\, i_2$ the closures of $U_{i_1}$ and $U_{i_2}$ 
are disjoint. Complete these subsets into a good open covering 
 $$
  U_1,\, \cdots,\, U_\ell ,\, U_{\ell+1},\,\cdots,\, U_n 
 $$
 of $X$ such that $U_j\cap D\,=\,\emptyset$ for $j\,>\,\ell$, and denote this covering by $\mathcal{U}$.
In particular, $U_{i_1}\cap U_{i_2}\cap D\,=\,\emptyset$ for all $i_1\,\neq\, i_2$, so all the sheaves
$\text{End}(E)$, $\text{End}^p(E)$ and $\text{End}^n(E)\otimes\mathcal{O}_X(-\mathbb{D}_0)$ coincide on every
double intersection of open subsets of $\mathcal{U}$.
 As customary, we let $\check{C}^j_{\mathcal{U}}({\mathcal C}_{m})$ stand for the group of \v{C}ech cochains of ${\mathcal C}_{m}$ associated to this covering, and let $\delta$ be 
 the \v{C}ech coboundary operator. Then, the vector bundle $E$ is given by a \v{C}ech $1$-cocycle 
 $$
  \{ \varphi_{i_1 i_2} \}_{i_1, i_2} \,\in \,\check{C}^1_{\mathcal{U}}({\mathcal C}_{0}). 
 $$
 Consider the ring $R \,=\, \mathbb{C}[\varepsilon ] / (\varepsilon^2)$. A first-order deformation of
$\{(E,\,\{E_{x,j}\},\, \{\alpha_{x,j}\}),\, \theta\}$ 
 is an object 
 $$
\{(E(\varepsilon) ,\,\{E_{x,j} (\varepsilon)\},\, \{\alpha_{x,j}\}),\, \theta (\varepsilon) \}
 $$
 in the category of irregular parabolic Higgs bundles lying over $\mbox{Spec}(R)$. For any pair of distinct indices
$i_1,\, i_2 \,\in\, \{ 1,\, \cdots ,\, n\}$, let 
  \begin{equation}\label{eq:1-cocycle}
 \{  \varphi_{i_1 i_2} + \varepsilon \dot{\varphi}_{i_1 i_2}  \}_{i_1, i_2}
\,\in\, \check{C}^1_{\mathcal{U}}({\mathcal C}_{0})
 \end{equation}
 be the \v{C}ech $1$-cochain defining the vector bundle $E(\varepsilon)$. Let 
 $$
 \{ \theta|_{U_i} + \varepsilon \dot{\theta}_i  \}_{i} \,\in\, \check{C}^0_{\mathcal{U}}({\mathcal C}_{1})
 $$
 be the \v{C}ech $0$-cochain defining $\theta (\varepsilon)$. 
 Then, the condition that $\theta$ is globally defined actually
translates into the following compatibility conditions between these cochains: 
 $$
  \mbox{ad}( \theta) ( \dot{\varphi}_{i_1 i_2} ) + ( \dot{\theta}_{i_1} -  \dot{\theta}_{i_2} ) \,=\, 0
 $$
for any $i_1,\, i_2 \,\in\, \{ 1,\, \cdots , \,n \}$. In other words, the data 
 \begin{equation}\label{eq:1_cocycle}
    ( \{  \dot{\varphi}_{i_1 i_2}  \}_{i_1, i_2},\, \{ \dot{\theta}_i  \}_{i} )
 \end{equation}
 form a $1$-cocycle for the hypercohomology ${\mathbb H}^1({\mathcal C}_{\bullet})$. 
 To any global parabolic automorphism $a$ of $E(\varepsilon )$ over $R$ such that $a (0)
\,= \,\mbox{Id}_E$, there corresponds a $0$-cochain 
 $$
 \{ \dot{\varphi}_i  \}_{i}\,\in\, \check{C}^0_{\mathcal{U}}({\mathcal C}_{0}), 
 $$
and the infinitesimal action of $a$ on \eqref{eq:1_cocycle} is by the differential of the double
complex associated to the complex ${\mathcal C}_{\bullet}$ and the 
\v{C}ech resolutions of its sheaves. 
This proves the assertion for the tangent space $T_{(E_\star, \theta)}{\mathcal M}_{ParH}$.
 
In order to find $T^*_{(E_\star, \theta)}{\mathcal M}_{ParH}$, we need to take the
Serre dual ${\mathcal C}_{\bullet}^{\vee}$ of the complex ${\mathcal C}_{\bullet}$. 
Using \eqref{ed} we find that 
$$
( \text{End}^p(E) \otimes \mathcal{O}_X (-{\mathbb D}_0) )^{\vee}
\,\cong\, \text{End}^n(E)\otimes K_X( D + {\mathbb D}_0 )\,\cong\, \text{End}^n(E)\otimes K_X({\mathbb D}).
$$
This and \eqref{ed} together imply that the dual of ${\mathcal C}_{\bullet}$ tensored with $K_{X}$ is indeed
${\mathcal C}'_{\bullet}$. Serre duality for hypercohomologies gives us that
\[
T^{*}_{(E_\star,\theta)}\mathcal{M}_{ParH}\,=\,\mathbb{H}^{1}(\mathcal{C}'_{\bullet}).
\]
This completes the proof.
\end{proof}

We have a homomorphism of complexes
\begin{equation}\label{e7}
\begin{matrix}
{\mathcal C}'_{\bullet} & : &
\text{End}^n(E)\otimes {\mathcal O}_X(-{\mathbb D}_0) & \stackrel{\mbox{ad}({\theta})}{\longrightarrow} &
\text{End}^n(E)\otimes K_X(D)\\
 \Big\downarrow\beta && \Big\downarrow && \Big\downarrow\\
{\mathcal C}_{\bullet} & : &
\text{End}^p(E) & \stackrel{\mbox{ad}({\theta})}{\longrightarrow} & \text{End}^p(E)\otimes K_X({\mathbb D})
\end{matrix}
\end{equation}
given by the natural inclusion maps $$\text{End}^n(E)\otimes {\mathcal O}_X(-{\mathbb D}_0)\, \hookrightarrow\,
\text{End}^p(E)$$ and $\text{End}^n(E)\otimes K_X(D)\, \hookrightarrow\,\text{End}^p(E)\otimes K_X({\mathbb D})$.

\begin{theorem}\label{thm:Poisson_structure}
The homomorphism of hypercohomologies
$$
\beta_*\, :\, {\mathbb H}^1({\mathcal C}'_{\bullet})\,\longrightarrow\, {\mathbb H}^1({\mathcal C}_{\bullet})
$$
induced by $\beta$ in \eqref{e7} produces a Poisson structure on ${\mathcal M}_{ParH}$.
\end{theorem}

Theorem \ref{thm:Poisson_structure} will be proved after proving Theorem \ref{thm:symplectic_structure}.

\bigskip

The deformation theory developed above allows one to compute the dimension of the moduli space.

\begin{lemma}\label{lem:dimHH0CHH2C}
For any $(E_\star,\, \theta) \in\, {\mathcal M}_{ParH}$,  the complex ${\mathcal C}_{\bullet}$
satisfies the conditions $\mathbb{H}^{0}(\mathcal C_{\bullet})
\,=\, \mathbb{C}$ and $\mathbb{H}^{2}(\mathcal C_{\bullet})\,=\,0$.
\end{lemma}

\begin{proof}
The proof follows the usual arguments in Higgs bundle theory; we include it here for the
convenience of the reader.

Notice that the double complex associated to $\mathcal C_{\bullet}$ gives the following long exact sequence (see \cite{BR})
\begin{equation}\label{eq:sech}
\xymatrix{
0\ar[r] & \mathbb{H}^{0}(\mathcal C_{\bullet})\ar[r] & H^{0}(X,\text{End}^p(E))\ar[r] & H^{0}(X,\text{End}^p(E) \otimes K_{X}(\mathbb{D})) \ar@{->} `r[d] `/8pt[ll] `^d[lll] `^r/10pt[l] [dll]  \\
 & \mathbb{H}^{1}(\mathcal{C}_{\bullet})\ar[r] & H^{1}(X,\text{End}^p(E))\ar[r]  &H^{1}(X,\text{End}^p(E) \otimes K_{X}(\mathbb{D}))  \ar@{->} `r[d] `/8pt[ll] `^d[lll] `^r/10pt[l] [dll] \\
 & \mathbb{H}^{2}(\mathcal{C}_{\bullet})\ar[r] & 0.&
}
\end{equation}
Therefore proving $\mathbb{H}^{2}(\mathcal{C}_{\bullet})=0$ is equivalent to proving that the morphism 
$$
H^{1}(X, \text{End}^p(E))\longrightarrow H^{1}(X,\text{End}^p(E)\otimes K_{X}(\mathbb{D}))
$$
 is surjective, and by dualising the morphism (recall the dualities in (\ref{ed})), we find that it is  equivalent to the injectivity of the following morphism
\begin{equation}\label{eq:mapa}
a\ :\ H^{0}(X,\, \text{End}^{n}(E)\otimes \mathcal{O}_{X}(-\mathbb{D}_{0}))\ \longrightarrow
\ H^{0}(X,\, \text{End}^{n}(E)\otimes K_{X}(D)).
\end{equation}

Now, suppose that $a$ in \eqref{eq:mapa} is not injective. Then there exists a non-zero strongly parabolic morphism
$$
\nu\ :\ E\ \longrightarrow\ E\otimes \mathcal{O}_{X}(-\mathbb{D}_{0})
$$ 
in ${\rm ker}(a)$; in other words, $\nu$ satisfies the condition
\begin{equation}\label{eq:kera}
\theta \otimes 1_{K(-\mathbb{D}_{0})}\circ \nu\ =\ \nu \otimes 1_{K(D)}\circ \theta.
\end{equation}
Denote $N\,:=\,\text{ker\,}{\nu}$ and $I\,:=\,\text{Im\,}{\nu}$. Let $\widetilde{I}$ be
the saturation of the sheaf $I$ in $E$. Notice that $N$ and $\widetilde{I}$ are parabolic subbundles of $E$
that are $\theta$-invariant because of \eqref{eq:kera}. The stability condition of $(E_\star,\, \theta)$
implies the injectivity of $a$, and hence we have $\mathbb{H}^{2}(\mathcal{C}_{\bullet})\,=\,0$.

The other property $\mathbb{H}^{0}(\mathcal{C}_{\bullet})\, =\, \mathbb{C}$ follows from
combination of the long exact sequence in \eqref{eq:sech} and the fact
that stable parabolic vector bundles are simple.
\end{proof}

\begin{proposition}\label{prop:dimHHC}
The dimension of the moduli space of irregular parabolic Higgs bundles is $1 + r^2(2g-2+n)$,
where $n\,= \mbox{length}(\mathbb{D}) \, = \,\sum_{i=1}^{\ell}n_{x_{i}}$.
\end{proposition}

\begin{proof}
In view of Proposition \ref{prop1}, we need to compute the dimension of $\mathbb{H}^{1}(\mathcal{C}_{\bullet})$.
Note that
\begin{eqnarray*}
\dim \mathbb{H}^{1}(\mathcal{C}_{\bullet})\ =\ 
\dim \mathbb{H}^{0}(\mathcal{C}_{\bullet}) + \dim \mathbb{H}^{2}(\mathcal{C}_{\bullet})-
\chi(\mathcal{C}_{\bullet}),
\end{eqnarray*}
where $\chi(\mathcal{C}_{\bullet})\,=\, \chi(\text{End}^{p}(E))-
\chi(\text{End}^{p}(E)\otimes K_{X}(\mathbb{D}))$ is the Euler characteristic of the complex
$\mathcal{C}_\bullet$. Thus $\chi(\mathcal{C}_{\bullet})\,=\,-\text{rk}(\text{End}^{p})(2g-2+n)$.
Now Lemma \ref{lem:dimHH0CHH2C} gives $\dim \mathbb{H}^{1}(\mathcal{C}_{\bullet})$.
\end{proof}

\begin{remark}
The dimension of the moduli space of irregular parabolic Higgs bundles does not depend on
the parabolic type.
\end{remark}

\section{Symplectic leaves of the moduli space of parabolic Higgs bundles}\label{sec4}

Let us start by fixing some notation. 
Consider the cokernel of the natural inclusion morphism of sheaves of Lie-algebras 
\[
    \mathfrak{g}\ =\ \mathrm{Coker} \left(
    \mathrm{End}^n(E) \otimes \mathcal{O}_X(-\mathbb{D}_0) 
    \longrightarrow \mathrm{End}^p (E) \right).
\]
Evidently, $\mathrm{End}^n(E) \otimes \mathcal{O}_X(-\mathbb{D}_0)$
is a subsheaf of ideals of the sheaf of Lie algebras
$\mathrm{End}^p (E)$.
Consequently, the quotient sheaf
${\mathfrak g}$ has the structure of a sheaf of Lie algebras supported in dimension $0$, i.e. a Lie algebra. The stalk of $\mathfrak g$ at $x$ will be denoted by ${\mathfrak g}_x$, so that we have a natural decomposition
$${\mathfrak g}\,=\, \bigoplus_{x\in D}\mathfrak{g}_x\, .$$

We now define an algebraic group $G (E) = \prod_{x\in D} G_x (E)$ whose Lie algebra is $\mathfrak g$.
Here, the group $G_x(E)$ is the set of equivalence classes of $(n_x-1)$-jets at $x\,\in\, D$ of automorphisms of $E$ satisfying:
\begin{itemize}
 \item the evaluation of its elements at the \emph{reduced} divisor must belong to the parabolic subgroup $P_x \,\subset\, \operatorname{Aut}(E_x)$ introduced in Definition \ref{defp},
\item and two elements of $G_x$ are identified if their $(n_x-2)$-jets agree and their $(n_x-1)$-jets only differ by some element in $U_x$, the unipotent radical of $P_x$.
\end{itemize}
Let us recall the group $G$ from~\eqref{eq:unipotent}.
Then, a compatible framing $\phi$ identifies $G$ with $G (E)$.
In what follows, we tacitly use this identification, and drop $E$ from the notation.
We record the following trivial facts.
\begin{proposition}\label{prop:torsor}
  $G$ is a Lie group with Lie algebra $\mathfrak g$, acting simply transitively on the set of framings of $E_{\star}$.
\end{proposition}

We will consider the adjoint action $\operatorname{Ad}$ of $G$ on $\mathfrak{g}$. 
For every $x\,\in\, D$ fix an adjoint orbit 
$\mathbf{O}_x\, \subset\, \mathfrak{g}_x$, and let
\[
\mathbf{O}\ =\ \bigoplus_{x\in D}\mathbf{O}_x\ \subset\ \mathfrak{g}.
\]
Then, $\mathbf{O}$ is an adjoint orbit in $\mathfrak{g}$; conversely, every adjoint 
orbit in $\mathfrak{g}$ is of the above form. 

\begin{remark}\label{rem:cokernel}
In the logarithmic case $n_x \,=\, 1$, we have $\mathbb{D}_{0} \,=\, 0$ and the algebra 
$\mathfrak{g}_x$ can be identified with the Levi factor of the quasi-parabolic 
structure. When $n_x \,>\, 1$, fix a local holomorphic co-ordinate function $z$ centered at $x$; 
with respect to a given trivialization of $E$ on an open subset containing $x$, 
representatives of $\mathfrak{g}_x$ are of the form 
\[
    X = X_0 + X_1 z + \cdots + X_{n_x-1} z^{n_x-1}
\]
with 
\[
 X_0 \,\in\, \mathfrak{p},\ \ X_1,\, \cdots ,\, X_{n_x-2} \,\in\, \mathfrak{gl}_r , \ \ 
 X_{n_x-1} \,\in\, \mathfrak{gl}_r/\mathfrak{n}. 
\]
The Lie-bracket of $\mathfrak{g}_x$ is the extension of the usual bracket 
on the loop algebra of $\mathfrak{gl}_r$, followed by applying the canonical quotient
\begin{equation}\label{eq:quotient_by_nilpotent}
  \mathfrak{gl}_r \longrightarrow \mathfrak{gl}_r / \mathfrak{n}
\end{equation}
to the coefficient of $z^{n_x-1}$. 
\end{remark}

\begin{remark}\label{diag-X}
Using the notation of Remark \ref{rem:cokernel}, if we assume that 
$X_0,\, X_1,\, \cdots ,\, X_{n_x-2}$ are diagonal, then an orbit $\mathbf{O}_x$ determines their sets of simultaneous eigenvalues.
Let us fix the simultaneous eigenvalues of $X_0,\, X_1, \,\cdots ,\, X_{n_x-2}$ 
and denote by $\mathfrak{h}_x$ the Lie algebra of the common centralizer of the matrices $X_i$ for $0 \,\leq\, i \,\leq\, n_x-2$ in $\mathfrak{gl}_r$:
\[
\mathfrak{h}_x\ =\ \{Y \,\in\, \mathfrak{gl}_r\,\,\big\vert\,\,  
    \operatorname{ad}_Y (X_i) \,=\, 0 \, \mbox{ for all }\, \, 0 \,\leq\, i \,\leq\, n_x-2 \}.
\]
By adjoint action, one may then successively achieve  $X_{n_x-1}\in \mathfrak{h}_x$, as follows from a small modification of the argument of \cite[Proposition 4.3]{BV}.
Indeed, recall that for semi-simple $A\in \mathfrak{gl}_r$ we have
\[
 \mathfrak{gl}_r = \mathrm{Im}(\text{ad}(A )) \oplus \ker(\text{ad}(A )).
\]
It then directly follows from \emph{loc. cit.} that  there exist $T_1, \ldots , T_{n_x} \in \mathfrak{gl}_r$ such that setting
\[
 x = \prod_{m = 1}^{n_x} (1 + z^m T_m )
\]
the coefficients of all negative powers of $z$ in $x \cdot X$ belong to the centralizer of $X_0$.
Next, we can choose elements $U_1, \ldots , U_{n_x-1} \in \mathfrak{gl}_r$ commuting with $X_0$ and such that setting
\[
  y = \prod_{m = 1}^{n_x-1} (1 + z^m U_m )
\]
the coefficients of all negative powers of $z$ in $y \cdot x \cdot X$ belong to the common centralizer of $X_0$ and $X_1$.
We then proceed by induction.
(Notice that the argument of \cite{BV} is written for irregular connections rather than for irregular Higgs bundles, but this makes no difference for the coefficients of negative degree.)

The above argument shows in particular that the residue $X_{n_x-1}$ can be conjugated into $\mathfrak{h}_x$ too.
Once this is achieved, the remaining gauge action on it is the adjoint action of $\mathfrak{h}_x$.
We infer that fixing the orbit $\mathbf{O}$ amounts to fixing
(in addition to the simultaneous eigenvalues of $X_0,\, X_1,\, \cdots ,\, X_{n_x-2}$) the adjoint orbit of $X_{n_x-1}$ within $\mathfrak{h}_x$.
If we assume in addition that
$X_{n_x-1}\,\in\, \mathfrak{p}_x$ (as it is necessary when one looks for a Hermitian--Einstein metric compatible with the parabolic structure),
then we see that our setup generalizes the one studied by Biquard and
Boalch \cite{BBoalch}. 
\end{remark}

\begin{remark}
The above description of symplectic leaves is compatible with the reduced-divisor case considered in \cite{LM}. Indeed, if $n_x=1$ for all $x\in D$, then $\mathbb{D}_0=0$ and $\mathfrak{g}_x$ identifies with the Levi algebra of the quasi-parabolic structure at $x$. Hence fixing an adjoint orbit $\mathbf{O}_x\subset \mathfrak{g}_x$ is, via the trace pairing, the same as fixing a coadjoint orbit of the Levi group, which is precisely the orbit datum governing the symplectic leaves in \cite[Section 3.2.4]{LM}. In particular, when the eigenvalues are distinct one obtains the generic leaf, whereas repeated eigenvalues may give rise to several leaves, according to the corresponding orbit decomposition.
\end{remark}

For $p \,\in\, \mathbf{O}$ define 
\begin{equation}\label{def:zetaO}
    \mathfrak{z}_{\mathbf{O}}\ =\ \mathrm{ker} (\mbox{ad}(p)), 
\end{equation}
the Lie algebra of the centralizer $Z_{\mathbf{O}}$ of $p\in\mathbf{O}$ in $G$. 
Every adjoint orbit $\mathbf{O}$ and point $p\in\mathbf{O}$ gives rise to a 
short exact sequence
\begin{equation}
    \label{eq:ses_zo_lo}
0 \,\longrightarrow \,\mathfrak{z}_{\mathbf{O}}\,\longrightarrow \,
\mathfrak{g}\,\longrightarrow\, \mathfrak{g}_{\mathbf{O}}\, \longrightarrow\, 0.
\end{equation}
The morphism $\mbox{ad}(p)$ then induces an isomorphism between 
$\mathfrak{g}_{\mathbf{O}}$ and the tangent space $T_p \mathbf{O}$ of 
$\mathbf{O}$ at $p$. Indeed, we have the identification 
\[
\mathfrak{g}_{\mathbf{O}}=\bigoplus_x \mathfrak{g}_{\mathbf{O}_x}\ =\
\bigoplus_x \mathfrak{g}_x/\mathfrak{z}_{\mathbf{O}_x}\ =\
\mathrm{Coim}(\mbox{ad}(p)),
 \]
where $\mathrm{Coim}$ stands for co-image, and by the isomorphism theorems 
$\mbox{ad}(p)$ induces an isomorphism 
\begin{equation}\label{eq:ad(p)}
       \mbox{ad}(p)\,\, \colon\,\,  \mathfrak{g}_{\mathbf{O}}\, =\, 
 \mathrm{Coim}(\mbox{ad}(p)) \,\stackrel{\sim}{\longrightarrow}\, 
    \mathrm{Im}(\mbox{ad}(p)) \,=\, T_p \mathbf{O}. 
\end{equation}
Now, consider the short exact sequence  of complexes
\begin{equation}\label{eq:compare_sp_p}
\xymatrix{
	0\ar[r]&\mathrm{End}^n(E)\otimes \mathcal{O}_X(-\mathbb{D}_0) 
	\ar[r]\ar[d]_{\operatorname{ad}(\theta )}&
	\mathrm{End}^p(E)\ar[r]\ar[d]_{\operatorname{ad}(\theta )}&\mathfrak{g}\ar[r]\ar[d]_{\operatorname{ad}(\theta )_{\mathfrak{g}}}&0\\	
	0\ar[r]&\mathrm{End}^n(E)\otimes K(D)\ar[r]&\mathrm{End}^p(E)\otimes K(\mathbb{D})\ar[r]&\mathfrak{g}\otimes K(\mathbb{D})\ar[r]&0,
}
\end{equation}
where $\operatorname{ad}(\theta )_{\mathfrak{g}}$ is the morphism induced by 
Assume now that $(E_\star,\, \theta)$ is stable, in particular it is simple. 
Taking hypercohomology of the columns, we get a long exact sequence:

\begin{equation}\label{eq:LES_hyper}
0\longrightarrow \mathbb{C}\longrightarrow\mathfrak{z}_\mathbf{O}
\longrightarrow T_{(E_\star,\theta)}^*\mathcal{M}_{ParH}\stackrel{\beta_*}{\longrightarrow} T_{(E_\star,\theta)}\mathcal{M}_{ParH}\longrightarrow
\mathrm{Coker}(\operatorname{ad}(\theta )_{\mathfrak{g}}) \otimes K(\mathbb{D}) 
\longrightarrow \mathbb{C}\longrightarrow 0, 
\end{equation}
where $\beta_*$ is the map introduced in Theorem \ref{thm:Poisson_structure}. 
Notice that the dimension of 
$\mathrm{Coker}(\operatorname{ad}(\theta )_{\mathfrak{g}})$ 
agrees with the one of $\mathfrak{z}_\mathbf{O}$. 
So the rank of $\beta_*$ is determined by the dimension of the kernel of 
$\mbox{ad}(\theta )_{\mathfrak{g}}$. So fixing the orbit $\mathbf{O}$, 
the rank of $\beta_*$ is constant. 
We denote by $\mathcal{M}_{\mathbf{O}-ParH}$ the subset parametrizing the pairs 
$(E_\star,\,\theta)$ satisfying $\theta_{\mathbb{D}} \,\in\, \mathbf{O}$. 

For the study of the deformation theory, we need to introduce some sheaves. 
Consider the canonical projection map 
\[
{\pi}_{\mathfrak{z}_{\mathbf{O}}}\ :\ \mathrm{End}^p(E)\ \longrightarrow \
\mathrm{Coker}(\mbox{ad}(\theta )_{\mathfrak{g}}) \otimes K_X({\mathbb D})^{-1},
\]
and define
\begin{equation}
\label{eq:def_End_o}
\mathrm{End}_{\mathfrak{z}_{\mathbf{O}}}(E)\ :=\ 
\mathrm{Ker}(\pi_{\mathfrak{z}_{\mathbf{O}}}).
\end{equation}
By the commutativity of \eqref{eq:compare_sp_p}, the image in $\mathfrak{g}\otimes K_X({\mathbb D})$ of
$\mbox{ad}({\theta})(s)$, for a local section $s$ of $\text{End}^p(E)$, is $\mbox{ad}(\theta)_{\mathfrak{g}}(\overline{s})$,
which vanishes in $\mathrm{Coker}(\mbox{ad}(\theta )_{\mathfrak{g}})$. Hence the image of the sheaf morphism $\mbox{ad}({\theta})$
on $\text{End}^p(E)$ is contained in $\mathrm{End}_{\mathfrak{z}_{\mathbf{O}}}(E)\otimes K_X({\mathbb D})$. (It is always a
proper subsheaf: its rank is at most $r^2-r$, since the centraliser of $\theta$ at a general point of $X$ has dimension at least $r$, while
$\mathrm{End}_{\mathfrak{z}_{\mathbf{O}}}(E)\otimes K_X({\mathbb D})$ has rank $r^2$.)

\begin{lemma}\label{lm:defs_Symplectic_leaves}
The deformation complex of $\mathcal{M}_{\mathbf{O}-ParH}$ at $(E_\star,\theta)$ is given by
\begin{equation}
    \label{eq:defs_M_O-H}
  {\mathcal C}_{\bullet}^{\mathbf{O}} \ :\  {\rm End}^p(E) \ \xrightarrow{\,\,\,\mbox{ad}({\theta})\,\,\,}
\ {\rm End}_{\mathfrak{z}_\mathbf{O}}(E)\otimes K_X(\mathbb{D} ).
\end{equation}
The submanifold $\mathcal{M}_{\mathbf{O}-ParH}$ is a symplectic leaf of 
$\mathcal{M}_{ParH}$. 
\end{lemma}

\begin{proof}
The first statement can be shown along the lines of the proof of Proposition \ref{prop1}, using the identification \eqref{eq:ad(p)} for 
the class $p$ of ${\theta}\otimes \mathcal{O}_{\mathbb{D}}$ in $\mathfrak{g}$. 
 
 It follows from the sequence \eqref{eq:LES_hyper} that we have 
  \[
     \mathrm{Im} ( \beta_* )\ =\ 
     \mbox{Ker} \left( T_{(E_\star,\theta)}\mathcal{M}_{ParH}\ \longrightarrow\
     \mathrm{Coker}(\mbox{ad}(\theta )_{\mathfrak{g}})  \right).
  \]
 Now, the linear map 
 \[
 T_{(E_\star,\theta)}\mathcal{M}_{ParH}\ \longrightarrow\
\mathrm{Coker}(\mbox{ad}(\theta )_{\mathfrak{g}})
 \]
 is induced by the composed sheaf morphism 
 \[
    {\pi}_{\mathfrak{z}_{\mathbf{O}}} \otimes \mbox{Id}_{K_X({\mathbb D})}\ \colon\
    \mathrm{End}^p(E)\otimes K(\mathbb{D})\ \longrightarrow\ 
    \mathrm{Coker}(\mbox{ad}(\theta )_{\mathfrak{g}})
 \]
 applied to the sheaf $\mathcal{C}_1$. This shows that
 \begin{align}
\begin{split}
    T_{(E_\star,\theta)} \mathcal{M}_{\mathbf{O}-ParH} & =
    {\mathbb H}^1 ({\mathcal C}_{\bullet}^{\mathbf{O}} )\\
    & =
    \mbox{Ker} (T_{(E_\star,\theta)}\mathcal{M}_{ParH}
 \longrightarrow \
\mathrm{Coker}(\mbox{ad}(\theta )_{\mathfrak{g}})  )
\\ 
& =  \mathrm{Im} ( \beta_* ). \label{tb}
\end{split}
 \end{align}
 In other words, the image of 
 \[
 \beta\ \colon\ T_{(E_\star,\theta)}^* \mathcal{M}_{ParH}\ \longrightarrow \
 T_{(E_\star,\theta)} \mathcal{M}_{ParH}
 \] 
 agrees with $T_{(E_\star,\theta)} \mathcal{M}_{\mathbf{O}-ParH}$. 
 This means that $\mathcal{M}_{\mathbf{O}-ParH}$ is indeed a symplectic leaf. 
\end{proof}
 
\section{Symplectic form on moduli of framed parabolic Higgs bundles}\label{sec5}

 Fix the rank $r$, degree $d$, and the parabolic type
over $D$. For these given invariants $(r,\,d,\,P,\,\alpha)$, consider the moduli space $\mathcal{M}_{FParH}$ of stable framed irregular parabolic Higgs bundles and the moduli space $\mathcal{M}_{ParH}$ of stable parabolic Higgs bundles. Recall that there is a natural forgetful map
\begin{equation}\label{eq:forgetful}
\zeta_{H}\, :\, {\mathcal M}_{FParH}\longrightarrow\,{\mathcal M}_{ParH}
\end{equation}
that simply forgets the framing.

Take any
$$
(E_\star, \theta, \phi) \in\, \mathcal{M}_{FParH}\, ,
$$
where $\phi$ is a framing of the parabolic vector bundle $E_\star$, and $\theta$ is an
irregular Higgs field as in \eqref{eth}.
Define the $2$-term complex ${\mathcal D}_{\bullet}$ of coherent sheaves on $X$
\begin{equation}\label{e8}
{\mathcal D}_{\bullet} \,\, :\ \
{\mathcal D}_{0}\,\,=\,\, \text{End}^n(E)\otimes {\mathcal O}_X(-{\mathbb D}_0) \,
\,\xrightarrow{\,\,\,\mbox{ad}({\theta})\,\,\,}\,\,
{\mathcal D}_{1}\,\,=\,\, \text{End}^p(E)\otimes K_X({\mathbb D}).
\end{equation}

The following proposition is a straightforward combination of Proposition \ref{prop1} and
Lemma \ref{lm:defs_fpb}.

\begin{proposition}\label{prop2}
For any point $(E_\star, \theta, \phi)$ in $\mathcal{M}_{FParH}$,
$$
T_{(E_\star, \theta, \phi)}\mathcal{M}_{FParH}\,=\, {\mathbb H}^1({\mathcal D}_{\bullet})
\,=\, T^*_{(E_\star, \theta, \phi)}\mathcal{M}_{FParH}\, .
$$
\end{proposition}

\begin{proof}
From \eqref{ed} it follows immediately that the complex ${\mathcal D}_{\bullet}$ is self-dual for the 
Serre duality functor, so the isomorphism $T_{(E_\star, \theta, \phi)}\mathcal{M}_{FParH}\, \cong\,
T^*_{(E_\star, \theta, \phi)}\mathcal{M}_{FParH}$ in the proposition is given by Serre duality.

The proof of the statement that $T_{(E_\star, \theta, \phi)}\mathcal{M}_{FParH}\,=\, {\mathbb H}^1({\mathcal D}_{\bullet})$
is quite similar to that of Proposition \ref{prop1}, up to the following modification. 
It was shown in the proof of Lemma \ref{lm:defs_fpb} that the sheaf of endomorphisms of the framed 
parabolic vector bundle $(E_\star,\, \phi)$ is 
${\rm End}^n(E)\otimes {\mathcal O}_X(-{\mathbb D}_0)$. 
Therefore, in order to get a deformation of a framed parabolic Higgs bundle, the $1$-cocycle 
$\{ \dot{\varphi}_{i_1 i_2} \}_{i_1, i_2}$ appearing in \eqref{eq:1-cocycle} must belong 
to $\check{C}^1_{\mathcal{U}}({\mathcal D}_{0})$. 
The $0$-cocycle $\{ \dot{\theta}_i  \}_{i}$ takes values in 
${\mathcal D}_{1} \,=\, {\mathcal C}_{1}$. 
Consequently, the deformation complex of the framed parabolic Higgs bundle is 
${\mathcal D}_{\bullet}$. 
\end{proof}

The isomorphism $T_{(E_\star, \theta, \phi)}\mathcal{M}_{FParH}\, \stackrel{\sim}{\longrightarrow}\, T^*_{(E_\star,
\theta, \phi)}\mathcal{M}_{FParH}$ in Proposition \ref{prop2} produces a nondegenerate bilinear pairing
\begin{equation}\label{bp}
T_{(E_\star, \theta, \phi)}\mathcal{M}_{FParH}\times T_{(E_\star, \theta, \phi)}\mathcal{M}_{FParH}\,\longrightarrow\, \mathbb C\, .
\end{equation}
We shall describe this pairing explicitly.

To obtain an explicit description of the pairing in \eqref{bp}, consider the tensor product of complexes $\widehat{\mathcal D}_{\bullet}\, :=\,
{\mathcal D}_{\bullet}\otimes {\mathcal D}_{\bullet}$:
$$
\widehat{\mathcal D}_{\bullet}\, :\, \widehat{\mathcal D}_0
\,=\, (\text{End}^n(E)\otimes {\mathcal O}_X(-{\mathbb D}_0))\otimes
(\text{End}^n(E)\otimes {\mathcal O}_X(-{\mathbb D}_0))\,
\xrightarrow{\,\,{\rm ad}({\theta})\otimes{\rm Id}+ {\rm Id}\otimes {\rm ad}({\theta})\,\,}\,
\widehat{\mathcal D}_1
$$
$$
=\, (\text{End}^p(E)\otimes K_X({\mathbb D}))\otimes (\text{End}^n(E)\otimes {\mathcal O}_X(-{\mathbb D}_0)))\oplus
(\text{End}^n(E)\otimes {\mathcal O}_X(-{\mathbb D}_0))\otimes (\text{End}^p(E)\otimes K_X({\mathbb D}))
$$
$$
\xrightarrow{\,\,{\rm Id}\otimes{\rm ad}({\theta})-{\rm ad}({\theta})\otimes {\rm Id}\,\,}\,
\widehat{\mathcal D}_2\,=\,
(\text{End}^p(E)\otimes K_X({\mathbb D}))\otimes (\text{End}^p(E)\otimes K_X({\mathbb D}))\, ;
$$
the above term $\widehat{\mathcal D}_k$ is at the $k$-th position of the complex. Let
$$
\varpi\, :\, (\text{End}^p(E)\otimes K_X({\mathbb D}))\otimes (\text{End}^n(E)\otimes {\mathcal O}_X(-{\mathbb D}_0)))
$$
$$
\oplus
(\text{End}^n(E)\otimes {\mathcal O}_X(-{\mathbb D}_0))\otimes (\text{End}^p(E)\otimes K_X({\mathbb D}))
\,\longrightarrow\, K_X,
$$
$$
((u\otimes a)\otimes (v\otimes b)) +((v'\otimes b')\otimes (u'\otimes a'))\, \longmapsto\,
{\sigma}(v\otimes u)\otimes (a\otimes b) -{\sigma}(u'\otimes v')\otimes (a'\otimes b')
$$
be the homomorphism, where ${\sigma}$ is the homomorphism constructed in \eqref{eq:sigma}. We evidently have
$$
\varpi\circ ({\rm ad}({\theta})\otimes{\rm Id}+ {\rm Id}\otimes {\rm ad}({\theta}))\,=\, 0\, .
$$
Consequently, the above homomorphism $\varpi$ produces a homomorphism of complexes
\begin{equation}\label{e9}
\Pi\, :\, \widehat{\mathcal D}_{\bullet}\, \longrightarrow\,K_X[-1]\, ,
\end{equation}
where $K_X[-1]$ is the complex $0\, \longrightarrow\, K_X$, with $K_X$ being at the
$1$-st position. In other words, $\Pi$ in \eqref{e9} fits in the following homomorphism of complexes:
$$
\begin{matrix}
\widehat{\mathcal D}_{\bullet} & : & 
\widehat{\mathcal D}_0 & \longrightarrow & \widehat{\mathcal D}_1 & \longrightarrow &
\widehat{\mathcal D}_2\\
 \Big\downarrow\Pi && \Big\downarrow &&  \Big\downarrow\gamma && \Big\downarrow\\
K_X[-1] & : & 
0 & \longrightarrow & K_X & \longrightarrow & 0
\end{matrix}
$$
Now we have the homomorphisms of hypercohomologies
\begin{equation}\label{e10}
{\mathbb H}^1({\mathcal D}_{\bullet})\otimes {\mathbb H}^1({\mathcal D}_{\bullet})\,
\longrightarrow\,{\mathbb H}^2({\mathcal D}_{\bullet}\otimes {\mathcal D}_{\bullet})\,=\,
{\mathbb H}^2(\widehat{\mathcal D}_{\bullet})\, \stackrel{\Pi_*}{\longrightarrow}\,
{\mathbb H}^2(K_X[-1])
\end{equation}
$$
=\, H^1(X,\, K_X)\,=\, H^1(X,\, {\mathcal O}_X)^*\,=\, {\mathbb C}\, ,
$$
where $\Pi_*$ is the homomorphism of hypercohomologies induced by the homomorphism $\Pi$
in \eqref{e9}.

Using the isomorphism $T_{(E_\star, \theta, \phi)}\mathcal{M}_{FParH}\,\stackrel{\sim}{\longrightarrow}\,
{\mathbb H}^1({\mathcal D}_{\bullet})$ in Proposition \ref{prop2}, the linear map in \eqref{e10}
produces a pairing
\begin{equation}\label{eth2}
(T_{(E_\star, \theta, \phi)}\mathcal{M}_{FParH})\times (T_{(E_\star, \theta,\phi)}\mathcal{M}_{FParH})
\,\longrightarrow\, \mathbb C\, .
\end{equation}
A straightforward computation shows that the bilinear form on
$T_{(E_\star, \theta, \phi)}\mathcal{M}_{FParH}$ in \eqref{bp} coincides with the pairing in \eqref{eth2}.

\begin{theorem}\label{thm:symplectic_structure}
The holomorphic homomorphism
$$
\Phi\, :\, T\mathcal{M}_{FParH}\times T\mathcal{M}_{FParH}\, \longrightarrow\, {\mathcal O}_{\mathcal{M}_{FParH}}
$$
given by \eqref{bp} produces a holomorphic symplectic structure on $\mathcal{M}_{FParH}$.
\end{theorem}

\begin{proof}
The above pairing $\Phi$ is skew-symmetric because the pairing in \eqref{eth2} is skew-symmetric. The pairing $\Phi$ is
pointwise nondegenerate because the pairing in \eqref{bp} is nondegenerate. Therefore, it suffices to prove that the
holomorphic $2$-form $\Phi$ is closed.

Let ${\mathcal M}_{FPar}$ denote the moduli space of stable framed parabolic vector
bundles of rank $r$ and degree $d$ whose parabolic type coincides with the parabolic type of the parabolic vector 
bundles in the moduli space ${\mathcal M}_{ParH}$.

Take any
$$
(E_\star,\, \phi) \in\, {\mathcal M}_{FPar}\, ,
$$
where $\phi$ is a framing of the parabolic vector bundle $E_\star$. From Lemma \ref{lm:defs_fpb} it follows immediately
that
$$
T_{(E_\star,\, \phi)}{\mathcal M}_{FPar}\,=\, H^1(X,\, {\rm End}^n(E)\otimes {\mathcal O}_X(-{\mathbb D}_0))\, ,$$
where ${\rm End}^n(E)$ is defined in \eqref{e4}. Consequently, we have
$$
T^*_{(E_\star,\, \phi)}{\mathcal M}_{FPar}\,=\, H^0(X,\, \text{End}^p(E)\otimes K_X({\mathbb D}))
$$
(see \eqref{ed}). This implies that there is a natural inclusion map from the total space of $T^* {\mathcal M}_{FPar}$
$$
T^* {\mathcal M}_{FPar}\, \hookrightarrow\, \mathcal{M}_{FParH}\, .
$$
It is straightforward to check that the image of $T^* {\mathcal M}_{FPar}$ in $\mathcal{M}_{FParH}$ is a nonempty
open subset. So to prove that the holomorphic $2$-form $\Phi$ on $\mathcal{M}_{FParH}$ is closed, it suffices
to show that the restriction of $\Phi$ to the image of $T^* {\mathcal M}_{FPar}$ in $\mathcal{M}_{FParH}$ is closed.

The restriction of $\Phi$ to the image of $T^* {\mathcal M}_{FPar}$ in $\mathcal{M}_{FParH}$ actually
coincides with the natural Liouville symplectic form on $T^* {\mathcal M}_{FPar}$; this follows by
comparing the above description of $\Phi$ with the construction of the Liouville symplectic form. Since
the Liouville form is closed, the restriction of $\Phi$ to the image of $T^* {\mathcal M}_{FPar}$ in
$\mathcal{M}_{FParH}$ is closed. This implies that $\Phi$ on $\mathcal{M}_{FParH}$ is closed.
\end{proof}

Now, we are in a position to prove Theorem \ref{thm:Poisson_structure}. 

\begin{proof}[Proof of Theorem \ref{thm:Poisson_structure}]
Consider the forgetful morphism $\zeta_H\, :\, \mathcal{M}_{FParH}\longrightarrow\,{\mathcal M}_{ParH}$ in 
\eqref{eq:forgetful}. Let
$$
d\zeta_H\, :\, T\mathcal{M}_{FParH}\,\longrightarrow\, \zeta_H^*T{\mathcal M}_{ParH}
$$
be the differential of $\zeta_H$. Let
$$
d\zeta_H^*\, :\, \zeta_H^*T^*{\mathcal M}_{ParH}\,\longrightarrow\,  T^*\mathcal{M}_{FParH}
$$
be the dual homomorphism.

Take any
$$
(E_\star, \theta,\, \phi) \in\, \mathcal{M}_{FParH}\,
$$
and its image $\zeta_H (E_\star, \theta,\, \phi) = (E_\star, \theta)$.
Consider the homomorphism $\beta_*$ in Theorem \ref{thm:Poisson_structure}. Let
$$
\beta'\, :\, T^*_{(E_\star, \theta)}{\mathcal M}_{ParH}\,=\, {\mathbb H}^1({\mathcal C}'_{\bullet})\,\longrightarrow\,
{\mathbb H}^1({\mathcal C}_{\bullet})\,=\, T_{(E_\star, \theta)}{\mathcal M}_{ParH}
$$
be the corresponding homomorphism; see Proposition \ref{prop1} for the above isomorphisms. Similarly, let
$$
\Phi'\, :\, T^*_{(E_\star, \theta,\, \phi)}\mathcal{M}_{FParH}\,=\, {\mathbb H}^1({\mathcal D}_{\bullet})\,\longrightarrow\,
{\mathbb H}^1({\mathcal D}_{\bullet})\,=\, T_{(E_\star, \theta,\, \phi)}\mathcal{M}_{FParH}
$$
be the homomorphism given by $\Phi$ in Theorem \ref{thm:symplectic_structure}; see Proposition
\ref{prop2} for the above isomorphisms.
We will show that the following diagram is commutative:
\begin{equation}\label{dc1}
\xymatrix{T^*_{(E_\star, \theta)}{\mathcal M}_{ParH}\ar@{^(->}[d]_{d\zeta_H^*(E_\star, \theta)}
\ar[r]^{\beta'}& T_{(E_\star, \theta)}{\mathcal M}_{ParH}  \\
T^*_{(E_\star, \theta,\, \phi)}\mathcal{M}_{FParH}
\ar[r]_{\Phi'}& T_{(E_\star, \theta,\, \phi)}\mathcal{M}_{FParH}  \ar@{->>}[u]_{d\zeta_H (E_\star, \theta,\, \phi)}
}
\end{equation}
(all the homomorphisms are defined above).

We note that since $\Phi$ defines a symplectic structure (see Theorem \ref{thm:symplectic_structure}),
Theorem \ref{thm:Poisson_structure} follows immediately from the commutativity of the diagram in
\eqref{dc1}.

The diagram in \eqref{dc1} coincides with the diagram
\begin{equation}\label{structures}
\xymatrix{\mathbb{H}^1(\mathcal{C}'_\bullet)\ar@{^(->}[d]_{d\zeta_H^*}
\ar[r]^{\beta_*}&\mathbb{H}^1(\mathcal{C}_\bullet)\\
\mathbb{H}^1(\mathcal{D}_\bullet)\ar[r]_{\Phi}&\mathbb{H}^1(\mathcal{D}_\bullet)\ar@{->>}[u]_{d\zeta_H}
}
\end{equation}
where $\beta_*$ and $\Phi$ are the homomorphisms in Theorem \ref{thm:Poisson_structure} and
Theorem \ref{thm:symplectic_structure} respectively.

The homomorphism $d\zeta_H (z)$ coincides with the homomorphism of hypercohomologies induced by the morphism of complexes
	\begin{equation}\label{eq:D_C}
		\xymatrix{
		{\mathcal D}_{\bullet}\ar[d]^\lambda & : &
		\text{End}^n(E)\otimes {\mathcal O}_X(-{\mathbb D}_0)\ar[d]_{\omega}\ar[r]^{\mbox{ad}({\theta})} &
		\text{End}^p(E)\otimes K_X({\mathbb D})\ar[d]^{\rm Id}\\
		{\mathcal C}_{\bullet} & : &
	\text{End}^p(E)\ar[r]_{\mbox{ad}({\theta})}&
	\text{End}^p(E)\otimes K_X({\mathbb D})
}
\end{equation}
where $\omega$ is the morphism induced from the
natural embeddings $\text{End}^n(E)\,\hookrightarrow\, \text{End}^p(E)$ and $\mathcal{O}{(-\mathbb{D}_0)}
\,\hookrightarrow\, \mathcal{O}$. 
Consequently, the dual homomorphism $d\zeta_H^*(z)$ coincides with the homomorphism of hypercohomologies
induced by the morphism of complexes
\begin{equation}\label{eq:D_C2}
\xymatrix{
{\mathcal C}'_{\bullet}\ar[d]^{\lambda^*} & : &
                \text{End}^n(E)\otimes {\mathcal O}_X(-{\mathbb D}_0)\ar[d]_{\rm Id}\ar[r]^{\mbox{ad}({\theta})} &
                \text{End}^n(E)\otimes K_X(D)\ar[d]^{\omega'}\\
                {\mathcal D}_{\bullet} & : &
  \text{End}^n(E)\otimes {\mathcal O}_X(-{\mathbb D}_0)\ar[r]_{\mbox{ad}({\theta})}&
        \text{End}^p(E)\otimes K_X({\mathbb D})
}
\end{equation}
where $\omega'$ is the morphism induced from the natural embeddings
$\text{End}^n(E)\,\hookrightarrow\, \text{End}^p(E)$ and $K_X(D) \,\hookrightarrow\, K_X({\mathbb D})$.

Now, the commutativity of the diagram in \eqref{structures} follows immediately from the
constructions of the homomorphisms $\beta_*$ and $\Phi$ combined with \eqref{eq:D_C} and \eqref{eq:D_C2}.
As noted before, Theorem \ref{thm:Poisson_structure} follows from the commutativity of the diagram in
\eqref{structures}.
\end{proof}

As a corollary of the above proof, we deduce the following:

\begin{proposition}\label{prop:Poisson_map}
The forgetful map $\zeta_H$ from \eqref{eq:forgetful} is a morphism of Poisson manifolds.
\end{proposition}

\begin{proof}
This proposition is equivalent to the commutativity of the diagram in \eqref{dc1}.
\end{proof}

\begin{remark}
The commutative diagram in (\ref{structures}) generalizes the commutative diagram in \cite[section 3.2.3]{LM}. Similarly the symplectic structure $\Phi$  from Theorem \ref{thm:symplectic_structure} coincides with the bracket provided in \cite[Theorem 3.10]{LM} when 
$\mathbb{D}$ is reduced.
\end{remark}

\begin{remark}\label{rk:motivate_O_fr}
Note that there are two ways to obtain a nondegenerate form from the Poisson structure in 
$\mathcal{M}_{ParH}$, the most evident being the restriction to the strongly nilpotent symplectic leaf, 
which reduces the normal space to $\mathcal{M}_{Par}^s\subset \mathcal{M}_{ParH}$ to its cotangent space 
(cf. \eqref{ed}). Now, in an orthogonal way, we can choose to substitute $\mathrm{End}^{p}(E)$ in 
\eqref{eq:defs_M_H} by $\mathrm{End}^{n}(E)(-\mathbb{D}_0)=(\mathrm{End}^{p}(E)\otimes K_X(\mathbb{D}))^\vee\otimes K_X$. 
As we have seen in Section \ref{sec5}, the complex thus obtained controls deformations of 
framed irregular parabolic Higgs bundles.
\end{remark}

Again, the deformation theory studied above provides a computation of the dimension of the moduli space.

\begin{lemma}\label{lem:HH0HH2D}
For any $(E_\star, \theta, \phi)\in \mathcal{M}_{FParH}$, the complex $\mathcal{D}_{\bullet}$ is such that $\mathbb{H}^{0}(\mathcal{D}_{\bullet})=0$ and $\mathbb{H}^{2}(\mathcal{D}_{\bullet})=0$.
\end{lemma}

\begin{proof}
Recall that the cohomology long exact sequence associated to the complex $\mathcal{D}_{\bullet}$ is
\begin{equation}\label{eq:sechD}
\xymatrix{
0\ar[r] & \mathbb{H}^{0}(\mathcal D_{\bullet})\ar[r] & H^{0}(X,\text{End}^n(E)\otimes \mathcal{O}_{X}(-\mathbb{D}_{0}))\ar[r] & H^{0}(X,\text{End}^p(E) \otimes K_{X}(\mathbb{D})) \ar@{->} `r[d] `/8pt[ll] `^d[lll] `^r/10pt[l] [dll]  \\
 & \mathbb{H}^{1}(\mathcal{D}_{\bullet})\ar[r] & H^{1}(X,\text{End}^n(E)\otimes \mathcal{O}_{X}(-\mathbb{D}_{0}))\ar[r]  &H^{1}(X,\text{End}^p(E) \otimes K_{X}(\mathbb{D}))  \ar@{->} `r[d] `/8pt[ll] `^d[lll] `^r/10pt[l] [dll] \\
 & \mathbb{H}^{2}(\mathcal{D}_{\bullet})\ar[r] & 0.&
}
\end{equation}
By \eqref{eq:sechD}, $\mathbb{H}^{0}(\mathcal{D}_{\bullet})$ is the space of global sections $s$ of
$\text{End}^n(E)\otimes \mathcal{O}_{X}(-\mathbb{D}_{0})$ satisfying $\mathrm{ad}(\theta)(s)\,=\,0$.
Equivalently, the morphism of complexes $\lambda\,:\,\mathcal{D}_{\bullet}\,\longrightarrow\,\mathcal{C}_{\bullet}$
in \eqref{eq:D_C}, which is an inclusion in degree $0$ and the identity in degree $1$, induces an inclusion
$\mathbb{H}^{0}(\mathcal{D}_{\bullet})\,\hookrightarrow\,\mathbb{H}^{0}(\mathcal{C}_{\bullet})$.
Since $(E_\star,\,\theta)$ is stable, it is simple, so $\mathbb{H}^{0}(\mathcal{C}_{\bullet})\,=\,\mathbb{C}\cdot{\rm Id}_E$
(Lemma \ref{lem:dimHH0CHH2C}), and hence $s\,=\,c\,{\rm Id}_E$ for some $c\,\in\,\mathbb{C}$. On the other hand,
$s$ is strongly parabolic, so $s(x)$ is nilpotent for every $x\,\in\, D$ (if $n_x\,\geq\, 2$, then $s$ even vanishes
at $x$). Therefore $c\,=\,0$, and $\mathbb{H}^{0}(\mathcal{D}_{\bullet})\,=\,0$.

Finally, the complex $\mathcal{D}_{\bullet}$ is self-dual for the Serre duality functor (see the proof of
Proposition \ref{prop2}), so Serre duality for hypercohomology gives
$\mathbb{H}^{2}(\mathcal{D}_{\bullet})\,\cong\,\mathbb{H}^{0}(\mathcal{D}_{\bullet})^\vee\,=\,0$.
(This is the same argument as in the proof of Theorem \ref{thm:A_summary}(\ref{it:A_sum_iii}).)
\end{proof}

\begin{proposition}\label{prop:HH0HH2D}
The dimension of the moduli space of framed irregular parabolic Higgs bundles is equal to
\begin{align*}
    & r^{2}(2g-2+n) + r^2(n-\ell) + \deg(\textrm{End}^{p}(E)) -\deg(\textrm{End}^{n}(E))  \\
    & = r^{2}(2g-2+n) + r^2(n-\ell) + \sum_{x\in D}\sum_{j=0}^{r_x}   m_{j}(x)^2.
\end{align*}
 In the case of full flags at every $x\in D$ the dimension is
$$
r^{2}(2g-2+n) +r^{2}(n-\ell) + r\ell = r^{2}(2g-2+2n) - (r^2-r)\ell.
$$
\end{proposition}
\begin{proof}
From the sequence (\ref{eq:sechD}) and Lemma \ref{lem:HH0HH2D} we know that
$$
\dim \mathbb{H}^{1}(\mathcal{D}_{\bullet})=-\chi(\mathcal{D}_{\bullet})= \deg(\text{End}^{p}(E))-\deg(\text{End}^{n}(E))+r^{2}(2g-2+n)+r^{2}(n-\ell)
$$
as required.
\end{proof}

\section{The Hitchin system}\label{sec6}

Once we have studied the symplectic and Poisson geometry of the moduli spaces, it is natural to examine their structure as algebraically completely integrable systems. This structure is encoded by the Hitchin map, introduced by Hitchin in \cite{Hi}, which assigns to each Higgs bundle the coefficients of the characteristic polynomial of the Higgs field, thereby turning the moduli space into an algebraically completely integrable system.

An \emph{algebraically completely integrable system} on a Poisson manifold $F$ consists of a family  $h: F\longrightarrow B$ of abelian varieties which is a fibration by holomorphic Lagrangian subvarieties of the symplectic leaves of $F$ with respect to the given holomorphic Poisson structure \cite{Ma}.

A \emph{holomorphic Lagrangian subvariety} of a symplectic manifold $(M, \omega)$ of dimension $2k$ is a subvariety $L$ of dimension $k$ such that the restriction of the holomorphic symplectic form $\omega$ to $L$ is identically zero. 

In \cite{KS} this notion was extended to that of a \emph{polarised complex integrable system}, by replacing abelian varieties by semi-abelian varieties.

Let $\mathcal{M}_{ParH}$ be the moduli space of irregular parabolic Higgs bundles with fixed rank,  degree, $\mathbb{D}$, and parabolic type $([P], \alpha)$ for all $x\in D$.

We define the Hitchin map for the moduli of irregular parabolic Higgs bundles as 
\begin{equation}\label{eq:Hitchin_map}
h_{ParH}\,:\,\mathcal{M}_{ParH}\,\longrightarrow\, \mathcal{H}\,:=\, \bigoplus_{i=1}^{r}H^{0}(X,
\,(K_X(\mathbb{D}))^{\otimes i})
\end{equation}
given by
\begin{equation}\label{eq:HM}
h_{ParH}(E_\star,\,\theta)(x)\,=\, \left(\mathrm{tr}(\theta),\dots, \mathrm{tr}(\wedge^i\theta),\dots, \det(\theta)\right).
\end{equation}

Note that the Hitchin map only depends on the Higgs field, so this map can also be defined on the moduli space of framed parabolic Higgs bundles, yielding a  commutative diagram
\begin{equation}
    \label{diagram:Hitchin_map}
    \xymatrix{
\mathcal{M}_{FParH}\ar[dr]_{h_{FParH}}\ar[r]^{\zeta_{H}}&\mathcal{M}_{ParH}\ar[d]^{h_{ParH}}\\
&	\mathcal{H},}
\end{equation}
where ${\zeta_{H}}$ is the forgetful morphism in (\ref{eq:forgetful}) taking $(E_\star, \theta, \phi)$ to $(E_\star, \theta)$.

The dimension of $\mathcal{H}$ is computed by means of Riemann-Roch theorem. 
Recalling that $n:=\sum_{i=1}^{\ell}n_{x_i}$ denotes the degree of $\mathbb{D}$, we obtain
\begin{equation}\label{dimH} 
\dim \mathcal{H}\,=\,r^{2}(g-1)+\frac{r(r+1)}{2}n,
\end{equation}
where $g$ is the genus of the Riemann surface $X$.

\begin{lemma}
The Hitchin map $h_{ParH}:\mathcal{M}_{ParH}\longrightarrow \mathcal{H}$ is proper.
\end{lemma}
\begin{proof}
It follows from Yokogawa's \cite[Corollary 5.2]{Y}.
\end{proof}

\bigskip

Let us now recall the basic setup of \cite{BNR}. Let
$$
p: S = \text{Spec}(\text{Sym}^{\bullet}(K_{X}^{-1}\otimes \mathcal{O}_{X}(\mathbb{D})^{-1}))\longrightarrow X,
$$
be the projection from $S$, the total space of the line bundle $K_{X}(\mathbb{D})$ onto $X$. Let $k\in H^{0}(U, K_{X}(\mathbb{D}))$ be a local section for some open $U\subset X$. 
The characteristic polynomial of $\theta$ can be written as
$$
k^{r}+b_{1}k^{r-1}+\cdots +b_{r-1}k+b_{r}
$$
where $b_{i}=\mathrm{tr}(\wedge^i\theta) \in H^0 (X, (K(\mathbb{D}))^{\otimes i})$.

\medskip

Given $b=(b_1, \ldots, b_{r}) \in \mathcal{H}$, where 
$b_{i}\in H^0\big(X, K_X(\mathbb{D})^{\otimes i}\big)$ for all $i$, 
we define the \emph{spectral curve} $X_b$ in $S:=\operatorname{Tot}(K_X(\mathbb{D}))$ 
as the zero locus of the section of $p^{\ast}(K_X(\mathbb{D})^{\otimes r})$
\[
\psi=\lambda^{r}+\tilde{b}_1\lambda^{r-1}+\cdots+\tilde{b}_{r-1}\lambda+\tilde{b}_{r},
\]
where $\lambda \in H^0(S,p^*K_X(\mathbb{D}))$ is the tautological section, 
and $\tilde{b}_i=p^{\ast}(b_{i})$ for all $i$.

The restriction of the projection $p$ to the spectral curve $X_b$ 
\begin{equation}\label{eq:rho}
\rho: X_b=\text{Spec}(\text{Sym}^{\bullet}(K_{X}^{-1} \otimes \mathcal{O}_{X}(\mathbb{D})^{-1}/\mathcal{I}_{b}))\longrightarrow X
\end{equation}
is a ramified covering of degree $r$ of the base Riemann surface $X$. Here $\mathcal{I}_{b}$ denotes the ideal sheaf generated by the image of the homomorphism
$$
K_{X}^{-r}\otimes \mathcal{O}_{X}(\mathbb{D}^{-r} )\longrightarrow \text{Sym}^{\bullet}(K_{X}^{-1} \otimes\mathcal{O}_{X}(\mathbb{D})^{-1}),\qquad \alpha\mapsto \alpha\sum_{i=0}^{r} b_{i}, 
$$
where $b_0=1$.

\begin{lemma}
The genus of $X_b$ is
\begin{equation}\label{eq:dimgXb}
g(X_b)= r^2(g-1) + \frac{r(r-1)}{2}n +1.
\end{equation}
\end{lemma}
\begin{proof}
It is computed using the adjunction formula on the total space of $K_X(\mathbb{D})$.
\end{proof}

In particular, the genus of $X_b$ only depends on the degree of $\mathbb{D}$, and coincides with the formula found in the logarithmic case in \cite{LM}.

\begin{lemma}
A sufficient condition ensuring that the generic spectral curve is smooth is that
$(K(D))^{\otimes r}$ is very ample. For instance, this is the case provided 
\[
r(2g-2+\deg D)\ge 2g+1.
\] 
\end{lemma}
\begin{proof}
The argument follows as in \cite[Lemma 3.1]{GL}. By \cite[Remark 3.5]{BNR} the set of $b\in \mathcal{H}$ such that $X_b$ is smooth is non-empty if and only if $K_{X}^{r}(\mathbb{D}^{r})$ admits a section without multiple zeros. Following \cite[IV Corollary 3.2]{H} it is the case whenever $\deg(K_{X}^{r}(\mathbb{D}^{r}))\ge 2g+1$. This is equivalent to the stated condition.  
\end{proof}

\begin{remark}
This condition is sufficient but not necessary. Indeed, in the untwisted Hitchin system, for $g=2$ and $r=2$, generic quadratic differentials have simple zero divisor, and the corresponding spectral double covers are smooth.
\end{remark}

The following proposition provides a correspondence between the fibres of the Hitchin map and line bundles on the spectral curve. Using this, it follows that the Hitchin map produces a family of abelian varieties. 

\begin{proposition}\label{prop:fibers-abelian}
Let $\mathcal{H}^{sm}\subset \mathcal{H}$ be the subset such that $X_b$ is smooth, and let $\mathcal{H}^{ur}\subset \mathcal{H}^{sm}$ be the open subset such that, moreover, $\rho\,:\,X_b\,\longrightarrow\, X$ is unramified over $D$. Take $b\in \mathcal{H}^{ur}$. Then $h_{ParH}^{-1}(b)$ consists of disjoint copies of $Pic^{w}(X_{b})$, where $w=d+r(r-1)(g-1)+n\frac{r(r-1)}{2}$, one for every partition of the eigenvalues along the multiplicities of the quasi-parabolic structure. \end{proposition}

\begin{proof} It goes analogously as does Proposition 2.2 in \cite{LM} and uses the results in \cite{BNR}; we reproduce it here to show that introducing a nonreduced divisor $\mathbb{D}$ does not change the proof.

Let $b\in \mathcal H^{ur}$, so that the spectral curve $X_b$ is smooth and unramified over $D$.
For a line bundle $L_b$ on $X_b$, set
\[
E:=\rho_*L_b, 
\]
where $\rho$ is the projection $X_b\to X$, see \eqref{eq:rho}. 
Multiplication by the tautological section on the total space of $K_X(\mathbb{D})$ induces a Higgs field
\[
\theta:E\longrightarrow E\otimes K_X(\mathbb{D}).
\]

The degree of $L_b$ is determined by Riemann--Roch and the fact that $\rho$ is finite.
Since $\rho$ is finite, we have $R^i\rho_*L_b=0$ for $i>0$, hence
\[
\chi(X_b,L_b)=\chi(X,\rho_*L_b).
\]
Thus
\[
\chi(X_b,L_b)=\chi(X,E).
\]
By Riemann--Roch
\[
\deg(L_b)+1-g(X_b)=d+r(1-g).
\]
Using (\ref{eq:dimgXb}), we obtain
\begin{equation}\label{eq:degLb}
\deg(L_b)=d+r(r-1)(g-1)+n\frac{r(r-1)}{2}.
\end{equation}

It remains to describe the parabolic structure. At each marked point $x\in D$, the points of
$\rho^{-1}(x)\subset K_X(\mathbb{D})_x$ are the eigenvalues of $\theta(x)\,\in\,{\rm End}(E_x)\otimes K_X(\mathbb{D})_x$, that is, of the leading coefficient of $\theta$ at $x$ (which is the residue only when $n_x\,=\,1$). Since $X_b$ is unramified over $x$, these $r$ eigenvalues are pairwise distinct, so $E_x$ decomposes as the direct sum of the corresponding eigenlines. Choosing a
partition of these eigenvalues according to the multiplicities $m_i(x)$ of the parabolic weights produces a quasi-parabolic structure on $E_x$ compatible with $\theta$, exactly as in \cite[Proposition 2.2]{LM}: the subspace $E_{x,j}$ is the sum of the eigenlines in the corresponding blocks. Conversely, every $\theta(x)$-invariant subspace of $E_x$ is a sum of eigenlines, so this quasi-parabolic structure is uniquely determined by the chosen partition.

Conversely, any parabolic Higgs bundle in $h_{ParH}^{-1}(b)$ determines a line bundle on $X_b$ by the Beauville--Narasimhan--Ramanan correspondence \cite{BNR}, together with a partition of the eigenvalues at each marked point according to the multiplicities of the quasi-parabolic structure.

The resulting parabolic Higgs bundle is stable: any $\theta$-invariant proper subbundle of $E$ would correspond to a proper subsheaf of $L_b$ on the smooth curve $X_b$, and hence to a line bundle of smaller degree. This rules out the existence of any potentially destabilising subbundles. Therefore, each such partition gives a copy of $\text{Pic}^w(X_b)$, and the Hitchin fibre is the disjoint union of these copies. Moreover $w = d+r(r-1)(g-1)+n\frac{r(r-1)}{2}$, as computed in (\ref{eq:degLb}).
\end{proof}

\begin{remark}
The Hitchin fibre does not, in general, lie in a single symplectic leaf of $\mathcal{M}_{ParH}$. Indeed, the Hitchin map fixes only the characteristic polynomial of the Higgs field, whereas the symplectic leaves of the Poisson structure are obtained by fixing the adjoint orbit of the induced jet of the Higgs field along the polar divisor.

More precisely, let $b\in\mathcal{H}^{ur}$. By Proposition \ref{prop:fibers-abelian}, $h_{ParH}^{-1}(b)$ decomposes into connected components indexed by the partitions of the eigenvalues along the quasi-parabolic multiplicities. Each component lies in a single symplectic leaf (see Proposition \ref{prop:Oclosed} and Proposition \ref{prop:L}): the jets of the eigenvalues of $\theta$ at $x\in D$ are determined by $b$, and the partition determines in which block of the Levi factor each eigenvalue lies. Distinct partitions give distinct orbit data, hence distinct leaves, since the eigenvalues of the leading coefficient in each Levi block are invariant under the adjoint action of $G$. Thus $h_{ParH}^{-1}(b)$ meets as many symplectic leaves as it has connected components. Outside $\mathcal{H}^{ur}$, the leading coefficient of $\theta$ has repeated eigenvalues at some $x\in D$, the components of the fibre are no longer indexed by partitions of the eigenvalues, and the relation between components and symplectic leaves is more delicate.
\end{remark}

From now on we will often need to make a regularity assumption.
\begin{definition}
 We say that the orbit $\mathbf{O}$ is \emph{regular semisimple} if for all $x\in D$ it admits a representative
\[
  X\ =\ X_0+X_1z+\cdots+X_{n_x-1}z^{n_x-1}\ \in\ \mathfrak{g}_x
\]
such that $X_0$ is diagonal with pairwise distinct eigenvalues.
\end{definition}

\begin{proposition}\label{prop:Oclosed}
 Assume that $\mathbf{O}$ is regular semisimple. Then, there exists an automorphism of $E$ over $\mathbb{D}$ such that $X_0,\,\cdots,\,X_{n_x-1}$ are all diagonal. Moreover, $\mathbf{O}$ is closed.
\end{proposition}
\begin{proof}
 We use the notation introduced in Remark \ref{diag-X}.
 The common centraliser $\mathfrak{h}_x$ of $X_0,\,\cdots,\,X_{n_x-2}$ agrees with the centraliser of $X_0$, which is precisely the diagonal Cartan algebra $\mathfrak t$.
 The simultaneous eigenvalues of $X_0,\,\cdots,\,X_{n_x-1}$ are fixed and pairwise distinct, as is their distribution among the blocks of the Levi factor of $\mathfrak p_x$; these data determine a unique orbit.
\end{proof}

\begin{theorem}\label{thm:Lagrangian_ParH}
Over the locus of smooth spectral curves whose induced orbit data at the marked points are regular semisimple the restriction of the Hitchin map
\[
h_{ParH}\ :\ \mathcal{M}_{ParH}\ \longrightarrow\ \mathcal{H}
\]
to each compatible symplectic leaf defines a Lagrangian fibration. 
\end{theorem}

\begin{proof}
This is a consequence of Lemma \ref{lem:zO}, Corollary \ref{cor:dimOParH} and Proposition \ref{prop:L} below.
\end{proof}

To prove that the Hitchin map is an algebraic completely integrable system, it needs to be shown that, for every symplectic leaf $\mathcal{M}_{\mathbf{O}-ParH}$, the intersection $h^{-1}(b)\cap \mathcal{M}_{\mathbf{O}-ParH}$ is a Lagrangian subvariety of $\mathcal{M}_{\mathbf{O}-ParH}$.

\begin{lemma}\label{lem:zO}
Let $\mathbf{O}\,=\,\bigoplus_{x\in D} \mathbf{O}_x\,\subset\, \mathfrak{g}\,=\,\bigoplus_{x\in D} \mathfrak{g}_x$ be a regular semisimple adjoint orbit. Then
\[
\mathfrak{z}_{\mathbf{O}_x}\ \cong\ \mathfrak t[z]/(z^{n_x}),
\]
where $\mathfrak t\,\subset\, \mathfrak{gl}_r$ is the diagonal Cartan subalgebra. In particular, we have
\[
\dim \mathfrak{z}_{\mathbf{O}_x}\ =\ rn_x.
\]
Consequently,
\[
\dim \mathfrak{z}_{\mathbf{O}}\ =\ rn.
\]
\end{lemma}

\begin{proof}
Fix $x\,\in\, D$. By Remark \ref{rem:cokernel}, an element of $\mathfrak{g}_x$ may be represented as
\[
Y\ =\ Y_0+Y_1z+\cdots+Y_{n_x-1}z^{n_x-1},
\]
with the loop algebra Lie bracket, with the coefficient of
$z^{n_x-1}$ projected to the quotient described there. By definition,
\[
\mathfrak{z}_{\mathbf{O}}\ =\ \bigoplus_{x\in D} \ker(\text{ad}(p_x)).
\]
Thus $Y\,\in\, \mathfrak{z}_{\mathbf{O}}$ if and only if
\[
[Y,\, X]\ =\ 0.
\]

We will show that $Y_i\,\in\, \mathfrak t$ for every $0\,\le\, i\,\le\, n_x-1$.

Comparing coefficients of powers of $z$ in the identity $[Y,\,X]\,=\,0$, the coefficient
of $z^0$ gives
\[
[Y_0,\,X_0]\ =\ 0.
\]
Since the centraliser of $X_0$ is $\mathfrak t$, it follows that $Y_0\,\in\, \mathfrak t$.

Assume inductively that $Y_0,\,\cdots,\,Y_{k-1}\,\in\,\mathfrak t$ for some
$1\,\le\, k\,\le\, n_x-1$. Then the coefficient of $z^k$ in $[Y,\,X]\,=\,0$ is
\[
[Y_k,\,X_0]+\sum_{i=0}^{k-1}[Y_i,\,X_{k-i}]\ =\ 0.
\]
Now each $Y_i$ with $i\,<\,k$ lies in $\mathfrak t$, and each $X_{k-i}$ is diagonal, hence
\[
[Y_i,X_{k-i}]\ =\ 0
\qquad\text{for all }\,i\,<\,k.
\]
Therefore,
\[
[Y_k,\, X_0]\ =\ 0,
\]
so again we have $Y_k\,\in\,\mathfrak t$ because the centraliser of $X_0$ is $\mathfrak t$. By induction, all coefficients $Y_i$ lie in $\mathfrak t$.

Conversely, any element
\[
Y\ =\ Y_0+\cdots+Y_{n_x-1}z^{n_x-1}
\qquad\text{with }\ Y_i\,\in\,\mathfrak t
\]
commutes with $p_x$, because all the coefficients of $X$ are diagonal. Hence
\[
\mathfrak{z}_{\mathbf{O}_{x}}\cong \mathfrak t[z]/(z^{n_x}),
\]
and so
\[
\dim \mathfrak{z}_{\mathbf{O}_{x}}\ =\ n_x\dim\mathfrak t\ =\ rn_x.
\]
Summing over $x\in D$ gives
\[
\dim \mathfrak{z}_{\mathbf{O}}\ =\ \sum_{x\in D}\dim \mathfrak{z}_{\mathbf{O}_{x}}\ =\ rn.
\]
This completes the proof.
\end{proof}

\begin{corollary}\label{cor:dimOParH}
For regular semisimple prescribed orbit data $\mathbf{O}$,
\[
\dim \mathcal{M}_{\mathbf{O}-ParH}\ =\ 
r^2(2g-2+n)-rn+2.
\]
\end{corollary}

\begin{proof}
By Lemma \ref{lm:defs_Symplectic_leaves}, the tangent space to $\mathcal{M}_{\mathbf{O}-ParH}$ is
the image of $\beta_*$ (see \eqref{tb}). Using the exact sequence \eqref{eq:LES_hyper}, one gets that
\begin{equation}\label{u1}
\dim \mathcal{M}_{\mathbf{O}-ParH}\ =\
\dim \mathcal{M}_{ParH}-\dim \mathfrak{z}_{\mathbf{O}}+1.
\end{equation}
By Proposition \ref{prop:dimHHC},
\[
\dim \mathcal{M}_{ParH}\ =\ 1+r^2(2g-2+n).
\]
Substituting this and the equality $\dim \mathfrak{z}_{\mathbf{O}}\,=\,rn$ (from Lemma \ref{lem:zO})
in \eqref{u1} it follows that
\[
\dim \mathcal{M}_{\mathbf{O}-ParH}\ =\ 1+r^2(2g-2+n)-rn+1\ =\ r^2(2g-2+n)-rn+2.
\]
This completes the proof.
\end{proof}

\begin{remark}
The dimension of the symplectic leaf $\mathcal{M}_{\mathbf{O}-ParH}$ depends on the chosen adjoint orbit
$\mathbf{O}\subset \mathfrak{g}$, through the dimension of its centraliser
\[
\mathfrak{z}_{\mathbf{O}}=\ker(\text{ad}(p)),
\qquad p\in \mathbf{O}.
\]
Thus more special orbits, which have larger centraliser, give rise to smaller symplectic
leaves.
\end{remark}

\bigskip

\begin{proposition}\label{prop:L}
Let $b\in \mathcal{H}^{ur}$, so that the corresponding orbit datum $\mathbf{O}$ is regular semisimple. Let $\mathbf{S}\subset h_{ParH}^{-1}(b)$ be the connected component
corresponding to a fixed partition of the eigenvalues along the multiplicities of the
quasi-parabolic structure. Then $\mathbf{S}$ is a Lagrangian subvariety of the symplectic leaf $\mathcal{M}_{\mathbf{O}-ParH}$.
\end{proposition}

\begin{proof}
By Proposition \ref{prop:fibers-abelian}, we have
\[
\mathbf{S}\cong \text{Pic}^w(X_b),
\]
so $\mathbf{S}$ is smooth and connected; it is a torsor under $\mathrm{Jac}(X_b)$.
By closedness of regular semisimple orbits (Proposition \ref{prop:Oclosed}), $\mathbf{S}$ is contained in the symplectic leaf $\mathcal{M}_{\mathbf{O}-ParH}$ determined by the chosen partition. Moreover, by \eqref{eq:dimgXb} and Corollary \ref{cor:dimOParH},
$$
\dim \mathbf{S}\,=\,g(X_b)\,=\,\frac{1}{2}\dim \mathcal{M}_{\mathbf{O}-ParH}.
$$
It therefore suffices to prove that $\mathbf{S}$ is isotropic, i.e., that the symplectic form
$\omega_{\mathbf{O}}$ of the leaf $\mathcal{M}_{\mathbf{O}-ParH}$ vanishes on $T\mathbf{S}$. Recall that
$\omega_{\mathbf{O}}$ is characterised by
\[
\omega_{\mathbf{O}}(\beta_*(a),\,v)\ =\ \langle a,\,v\rangle\qquad\text{for }\
a\,\in\,\mathbb{H}^1(\mathcal{C}'_\bullet)\,=\,T^*\mathcal{M}_{ParH}\ \text{ and }\ v\,\in\, T\mathcal{M}_{\mathbf{O}-ParH},
\]
where $\langle\ ,\ \rangle$ is the Serre duality pairing
$\mathbb{H}^1(\mathcal{C}'_\bullet)\otimes\mathbb{H}^1(\mathcal{C}_\bullet)\,\longrightarrow\, H^1(X,\,K_X)\,=\,\mathbb{C}$ of
Proposition \ref{prop1}. It is induced by the trace pairing $\mathcal{C}'_\bullet\otimes\mathcal{C}_\bullet\,\longrightarrow\, K_X[-1]$,
which vanishes in degree $0$.

Fix $(E_\star,\,\theta)\,\in\,\mathbf{S}$, so that $E\,=\,\rho_*L$ for some $L\,\in\,\mathrm{Pic}^w(X_b)$, and let $\mathcal{U}$ be
the covering in the proof of Proposition \ref{prop1}; recall that $U_{i_1}\cap U_{i_2}\cap D\,=\,\emptyset$ for $i_1\,\neq\, i_2$.
Since $\rho$ is finite, $T_{(E_\star,\theta)}\mathbf{S}\,=\,H^1(X_b,\,\mathcal{O}_{X_b})\,=\,H^1(X,\,\rho_*\mathcal{O}_{X_b})$ is computed
by \v{C}ech $1$-cocycles $\{c_{i_1i_2}\}$ of $\rho_*\mathcal{O}_{X_b}$ on $\mathcal{U}$; such a cocycle describes the first-order
deformation of $L$ whose transition functions are multiplied by $1+\varepsilon c_{i_1i_2}$. The sheaf of algebras
$\rho_*\mathcal{O}_{X_b}$ acts on $E\,=\,\rho_*L$ by multiplication, commuting with $\theta$. Let
$s_{i_1i_2}\,\in\,\Gamma(U_{i_1i_2},\,\text{End}(E))$ be multiplication by $c_{i_1i_2}$. The corresponding first-order
deformation of $(E_\star,\,\theta)$ reglues $E$ by ${\rm Id}+\varepsilon s_{i_1i_2}$ on double intersections, which are disjoint
from $D$, while $\theta$ and the quasi-parabolic structure are unchanged. Hence, in the notation of the proof of
Proposition \ref{prop1}, the tangent vector $u$ corresponding to $\{c_{i_1i_2}\}$ is the class in
$\mathbb{H}^1(\mathcal{C}_\bullet)$ of the cocycle $(\{s_{i_1i_2}\},\,0)$.

Since $\text{End}(E)$ and $\text{End}^n(E)\otimes\mathcal{O}_X(-\mathbb{D}_0)$ coincide on double intersections and
$\mathrm{ad}(\theta)(s_{i_1i_2})\,=\,0$, the same pair $(\{s_{i_1i_2}\},\,0)$ is also a cocycle of $\mathcal{C}'_\bullet$; let
$a_u\,\in\,\mathbb{H}^1(\mathcal{C}'_\bullet)$ be its class. As $\beta$ in \eqref{e7} is the inclusion
$\mathcal{C}'_\bullet\,\hookrightarrow\,\mathcal{C}_\bullet$, we have $\beta_*(a_u)\,=\,u$.

Now let $u,\,v\,\in\, T_{(E_\star,\theta)}\mathbf{S}$ be represented by the cocycles $(\{s_{i_1i_2}\},\,0)$ and
$(\{t_{i_1i_2}\},\,0)$ as above. Then $\omega_{\mathbf{O}}(u,\,v)\,=\,\langle a_u,\,v\rangle$ is the image, under the trace
pairing, of the cup product of these two cocycles. This cup product is the \v{C}ech $2$-cochain
$\{s_{i_1i_2}\otimes t_{i_2i_3}\}$ of the degree-$0$ term $\mathcal{C}'_0\otimes\mathcal{C}_0$, and its components in
degrees $1$ and $2$ vanish. Since the trace pairing $\mathcal{C}'_\bullet\otimes\mathcal{C}_\bullet\,\longrightarrow\, K_X[-1]$
vanishes in degree $0$, we conclude that $\omega_{\mathbf{O}}(u,\,v)\,=\,0$. Hence $\omega_{\mathbf{O}}$ vanishes on $T\mathbf{S}$,
so $\mathbf{S}$ is isotropic. As $\dim\mathbf{S}\,=\,\frac12\dim\mathcal{M}_{\mathbf{O}-ParH}$, it follows that $\mathbf{S}$ is
Lagrangian.
\end{proof}

\begin{remark}\label{rk:spectral_tangent_leaf}
The tangent space of the symplectic leaf along $\mathbf{S}$ also admits a spectral description. Let $b$ and $\mathbf{S}$ be as in
Proposition \ref{prop:L}, and let $(E_\star,\,\theta)\,\in\,\mathbf{S}$ with $E\,=\,\rho_*L$. The sheaf of algebras
$\rho_*\mathcal{O}_{X_b}\,=\,\bigoplus_{i=0}^{r-1}K_X(\mathbb{D})^{-i}$ acts on $E$ through the powers $\theta^i$; since
$\theta(x)$ preserves the quasi-parabolic structure at every $x\,\in\, D$, it is a subsheaf of $\text{End}^p(E)$. There is an exact
sequence of sheaves on $X$
\begin{equation}\label{eq:compare_sp_p2}
0\,\longrightarrow\,\rho_*\mathcal{O}_{X_b}\,\longrightarrow\,\text{End}^p(E)\,\xrightarrow{\ \mathrm{ad}(\theta)\ }\,
\mathrm{End}_{\mathfrak{z}_{\mathbf{O}}}(E)\otimes K_X(\mathbb{D})\,\xrightarrow{\ \pi\ }\,\rho_*K_{X_b}\,\longrightarrow\,0,
\end{equation}
where $\pi$ is induced by the trace pairing with $\rho_*\mathcal{O}_{X_b}\,\subset\,\text{End}(E)$, together with the relative
duality $(\rho_*\mathcal{O}_{X_b})^\vee\,\cong\,\rho_*K_{X_b}\otimes K_X^{-1}$. The image of $\mathrm{ad}(\theta)$ lies in
$\mathrm{End}_{\mathfrak{z}_{\mathbf{O}}}(E)\otimes K_X(\mathbb{D})$ by the discussion preceding Lemma \ref{lm:defs_Symplectic_leaves}.
Away from $D$, exactness of \eqref{eq:compare_sp_p2} is standard (cf.\ \cite{BNR, Bot, Ma}). Near $x\,\in\, D$, since $\rho$ is
unramified over $x$, on a small disc $U$ around $x$ the bundle $E$ splits as the direct sum of the restrictions of $L$ to the $r$
sheets of $\rho^{-1}(U)$, and $\theta\,=\,\mathrm{diag}(\lambda_1,\,\ldots,\,\lambda_r)$ with $\lambda_i\,\in\, H^0(U,\,K_X(\mathbb{D}))$
and $\lambda_i-\lambda_j$ nowhere vanishing on $U$ for $i\,\neq\, j$. In this frame, the quasi-parabolic structure at $x$ is
spanned by coordinate vectors (see the proof of Proposition \ref{prop:fibers-abelian}), and:
\begin{itemize}
\item on off-diagonal entries, $\mathrm{ad}(\theta)$ is multiplication by $\lambda_i-\lambda_j$, which maps the $(i,j)$-entries of
$\text{End}^p(E)$ isomorphically onto those of $\text{End}^p(E)\otimes K_X(\mathbb{D})$; these lie in
$\mathrm{End}_{\mathfrak{z}_{\mathbf{O}}}(E)\otimes K_X(\mathbb{D})$;
\item on diagonal entries, $\mathrm{ad}(\theta)$ vanishes, and the diagonal entries of $\text{End}^p(E)$ form
$\rho_*\mathcal{O}_{X_b}|_U$. Moreover, $\mathrm{Coker}(\mathrm{ad}(\theta)_{\mathfrak{g}})$ is identified with the diagonal polar
parts, so the diagonal entries of $\mathrm{End}_{\mathfrak{z}_{\mathbf{O}}}(E)\otimes K_X(\mathbb{D})$ are the holomorphic sections
of $K_X$, and these form $\rho_*K_{X_b}|_U$.
\end{itemize}
Consequently, the complex $\mathcal{C}^{\mathbf{O}}_\bullet$ of Lemma \ref{lm:defs_Symplectic_leaves} has cohomology sheaves
$\rho_*\mathcal{O}_{X_b}$ in degree $0$ and $\rho_*K_{X_b}$ in degree $1$, and the hypercohomology spectral sequence gives a short exact
sequence
\[
0\,\longrightarrow\, H^1(X_b,\,\mathcal{O}_{X_b})\,\longrightarrow\,\mathbb{H}^1(\mathcal{C}^{\mathbf{O}}_\bullet)\,=\,
T_{(E_\star,\theta)}\mathcal{M}_{\mathbf{O}-ParH}\,\longrightarrow\, H^0(X_b,\,K_{X_b})\,\longrightarrow\, 0 .
\]
Its first map is the inclusion $T_{(E_\star,\theta)}\mathbf{S}\,\subset\, T_{(E_\star,\theta)}\mathcal{M}_{\mathbf{O}-ParH}$ constructed
in the proof of Proposition \ref{prop:L}. In particular,
$T\mathcal{M}_{\mathbf{O}-ParH}/T\mathbf{S}\,\cong\, H^0(X_b,\,K_{X_b})\,\cong\, H^1(X_b,\,\mathcal{O}_{X_b})^\vee\,=\,(T\mathbf{S})^\vee$
by Serre duality on $X_b$, in accordance with $\mathbf{S}$ being Lagrangian. 
\end{remark}

\begin{remark}
In the light of \cite{BLP, BLP2}, it is natural to ask whether the moduli space of framed parabolic Higgs bundles inherits an integrable system from the Hitchin system on $\mathcal{M}_{ParH}$. In this setting, the fibres of the forgetful morphism are obtained by enlarging the Hitchin fibres by homogeneous (in general non-abelian) spaces, and hence are no longer (semi-) abelian varieties, which prevents the existence of an algebraically completely integrable system.
\end{remark}

\section{Generalised integrable systems from framed irregular parabolic Higgs bundles}\label{sec7}
In this section we introduce a sub-moduli space such that the restriction of the Hitchin map to it defines a generalised integrable system.

\subsection{Diagonally framed irregular parabolic Higgs bundles}\label{sec:diag_framed} In this section we extract a generalised algebraically completely integrable system from the Hitchin map \eqref{diagram:Hitchin_map}. Note that the latter cannot be integrable, as  $\dim h_{FParH}^{-1}(b)>\dim \mathcal{H}>g(X_b)$, so in particular, it is not a Lagrangian fibration. In the non-parabolic setup \cite{BLP,BLP2} however, a maximal Lagrangian subsystem was found, consisting of diagonally/relatively framed Higgs bundles, proven in \cite{LL} to be a generalised integrable system.  Strictly speaking, the approaches in \cite{BLP,BLP2} and \cite{LL} differ conceptually: while the former define relatively framed Higgs bundles as those coming from a framed line bundle on the spectral curve, the latter define them in terms of the Higgs field. Both definitions match generically. We hereby take the second, more intrinsic perspective. It will become clear from Section \ref{sec:Hodge} that the former is also a possible strategy yielding a birational moduli space.

For the sake of clarity, let us assume that $\mathbb{D}=nx$. The proofs in this section readily adapt to the general case.

    Let $\ft\subset\fgl_r(\mathbb{C})$ be the Cartan subalgebra of diagonal matrices and $\ft_{\mathbb D}=\ft\otimes\mathcal O_{\mathbb D}$. From now on we take the reference flags $F^{\rm ref}_{x,\bullet}$ to be spanned by vectors of the standard basis, as in Section \ref{sec:final_remarks}, so that $\ft\subset\mathfrak p=\mathfrak p_x$.

      Choose a Cartan subalgebra $\mathfrak{t}_{\mathbb{D}}\subset\End(E)|_{\DD}$ compatible with the flag, namely, $\mathfrak{t}_\DD\subset\End^p(E)_\DD$. Using the preferred embedding $\DD_0\subset \DD$, this means that, locally, $\mathfrak{t}_{\mathbb{D}}\subset\mathfrak{p}\oplus z\mathfrak{gl}_{\mathbb{D}_0}$. Given a framed irregular parabolic Higgs bundle $(E_\star,\theta,\phi)$, a lift of the frame to $\Phi\in \mathrm{Isom}(\Oo^{\oplus r}_\DD,E_\DD)$ induces $\Phi^*\otimes \Phi:\End(E)|_\mathbb{D}\cong \End(\mathcal{O}^{\oplus r}|_{\mathbb{D}})\cong \mathfrak{gl}|_\mathbb{D}$.%

    For $\mathfrak{t}_{\mathbb{D}}\subset\End(E)|_{\DD}$ we take $\Phi\,\ft_{\mathbb D}\,\Phi^{-1}$. It is compatible with the flag since $\ft\subset\mathfrak p$, and modulo $z^{n-1}\fn$ it does not depend on the representative $\Phi$. Similarly, $\Phi^{-1}A\Phi$ takes its value at $x$ in $\mathfrak p$ for every section $A$ of $\End^p(E)$.

    Note that, as vector spaces, \[\mathfrak{gl}_{\mathbb{D}}\cong \mathfrak{t}_{\mathbb{D}}\oplus  \mathfrak{q}_{\mathbb{D}},\] where $ \mathfrak{q}_{\mathbb{D}}:=\mathfrak{gl}_{\mathbb{D}}/\mathfrak{t}_{\mathbb{D}}$. We let $\fgl_r(\mathbb{C})=\ft\oplus\fq$, and we set
    \[\fqp:=\fq\cap\mathfrak{p}\oplus{z\fq\oplus\dots\oplus z^{n-2}\fq\oplus z^{n-1}\fq/\fn},\]
    which for $n=1$ is read as $(\fq\cap\mathfrak p)/\fn$. It is supported on $D=x$.
    \begin{lemma}\label{prop:diag_framed_indep_lift}
        The surjection $\mathrm{End}^p(E)\twoheadrightarrow \fqp$, sending $A$ to the class of $\Phi^{-1}(A|_{\mathbb D})\Phi$, depends only on the parabolic framing $\phi$, and not on the representative $\Phi$.
    \end{lemma}
    \begin{proof}
    By Remark \ref{remp}, any other representative is $\Psi=\Phi\circ({\rm Id}+z^{n-1}N)$ with $N\in\mathfrak n$. Let $B=\Phi^{-1}(A|_{\mathbb D})\Phi$, with value $B_0\in\mathfrak p$ at $x$. Then $\Psi^{-1}(A|_{\mathbb D})\Psi=({\rm Id}+z^{n-1}N)^{-1}B({\rm Id}+z^{n-1}N)$. For $n\ge 2$ this equals $B+z^{n-1}[B_0,N]$, and for $n=1$ it equals $({\rm Id}+N)^{-1}B_0({\rm Id}+N)$. In both cases it differs from $B$ by an element of $z^{n-1}\mathfrak n$, which vanishes in $\fqp$.
    \end{proof}
    \begin{definition}\label{def:diag_framed}
        A framed parabolic Higgs bundle  $(E_\star,\theta,\phi)$ is said to be diagonally framed (d-framed) if
          $\theta_{\mathbb{D}}\in H^0(\Enddiag(E)\otimes K(\mathbb{D}))$, where $\Enddiag(E)$ is defined by the exact sequence
    \begin{equation}
        \label{eq:enddiag}
    \Enddiag(E)\hookrightarrow \mathrm{End}^p(E)\twoheadrightarrow \fqp
    \end{equation}
     given by the surjection of Lemma \ref{prop:diag_framed_indep_lift}.
    \end{definition}
    \begin{remark}\label{rk:diag_coordinates}
    In coordinates, let $z$ be a local coordinate at $x$. If $\Phi^{-1}A\Phi=B_0+B_1z+\cdots+B_{n-1}z^{n-1}$ on $\mathbb D$, then the surjection in \eqref{eq:enddiag} takes $A$ to the projections of $B_0,\ldots,B_{n-1}$ to $\fq$, the last one taken modulo $\fn$. Accordingly, $(E_\star,\theta,\phi)$ is d-framed if and only if the polar part of $\phi^*\theta:=\Phi^{-1}\theta\Phi$ is
    \begin{equation}
        \label{eq:thetadiag}
        z^{-n}\sum_{i=0}^{n-1}X_iz^i\,dz,\qquad X_i\in\ft,\ i=0,\dots,n-2,\qquad X_{n-1}\in\ft\oplus\fn. 
    \end{equation}
    Replacing $\Phi$ by $\Phi\circ({\rm Id}+z^{n-1}N)$, $N\in\mathfrak n$, adds $[X_0,N]\in\mathfrak n$ to $X_{n-1}$ when $n\ge 2$, and conjugates $X_0$ by ${\rm Id}+N$ when $n=1$, so the condition is preserved.

    The flag $\Phi(F^{\rm ref}_{x,\bullet}\otimes\mathcal O_{nx})$ of $E|_{nx}$ does not depend on the representative either, and the polar part of $\theta$ preserves it, since all the $X_i$ lie in $\mathfrak p$. In a trivialisation of $E$ near $x$ carrying this flag to $F^{\rm ref}_{x,\bullet}\otimes\mathcal O_{nx}$, the expansion $\Phi=\Phi_0+\Phi_1z+\cdots+\Phi_{n-1}z^{n-1}$ satisfies $\Phi_i\in\mathfrak p$ for all $i$.
    \end{remark}

For the next statement, set
\[
T_{\DD}:=\prod_{x\in D}\bigl(\mathcal O_{n_xx}^\times\bigr)^{\oplus r},\qquad W:=\prod_{x\in D}\prod_{j=0}^{r_x}S_{m_j(x)}.
\]
Thus $T_{\DD}$ consists of the invertible diagonal matrices over $\mathcal O_{\DD}$, and $W$ permutes the vectors of the standard basis within each graded piece of the reference flags. Both act on framings by precomposition, preserving the compatibility with the flags.

\begin{proposition}
\label{prop:dframe_mod}
      Let $\alpha$ be generic. Then, there exist smooth subschemes
\begin{equation}\label{eq:pmod_spaces}
    {\mathcal M}_{FPar}^{\Delta}\subset\mathcal M_{FPar},\qquad {\mathcal M}_{FParH}^{\Delta}\subset\mathcal M_{FParH}
\end{equation}
of d-framed parabolic vector bundles, and d-framed irregular parabolic Higgs bundles. Moreover, the natural forgetful morphisms
\begin{eqnarray}
    \label{eq:p-forgetful}
\zeta \,\, :\,\, {\mathcal M}_{FPar}^{\Delta}\,\,\longrightarrow\,\,{\mathcal M}_{Par}, \,\,\quad  (E_\star,\, \phi)
\, \longmapsto\, E_\star,\\\nonumber    
\zeta_H \,\, :\,\, {\mathcal M}_{FParH}^{\Delta}\,\,\longrightarrow\,\,{\mathcal M}_{ParH}, \,\,\quad  (E_\star,\, \theta,\, \phi)
\, \longmapsto\, (E_\star, \,\theta),\end{eqnarray}
induce a torsor structure over their image. The structure group is the automorphism group of a d-frame modulo the constant scalars, namely $(T_{\mathbb D}\rtimes W)/\mathbb C^\times$, over the open locus of $\mathcal M_{Par}$ (respectively $\mathcal M_{ParH}$) where a diagonal framing exists, namely where the induced orbit datum at every $x\in D$ is regular semisimple. 

In addition, the space $\DiagFParH$  is a moduli space of stable objects for a natural stability condition.%
\end{proposition}
   \begin{proof}
       The same proof as the one for Proposition \ref{prop:mod_FParH} works towards the first statement.
       
       To show that a natural stability condition exists for diagonally framed bundles, we note that the bundle   $T_\Delta\longrightarrow \tilde{R}^{ss}$ of diagonal frames is an affine fibration. Thus, given a polarisation $\Ll\in\mathrm{Pic}(\tilde{R}^{ss})$, its pullback is a polarisation on $T_\Delta$ under which all points are semistable, and also stable, as automorphisms have already been checked to be trivial. This implies that $\DiagFParH$ is a moduli space of stable objects for the associated stability condition.
   \end{proof}

We next state the main theorem of this section.
\begin{theorem}\label{thm:diag_integrable_system}
  The restriction of the Hitchin map
 \[
 h_{FParH}:\mathcal M_{FParH}\longrightarrow\mathcal H
 \]
 to $\DiagFParH\times_{\mathcal H}\mathcal H^{ur}$ induces the structure of a generalised completely integrable system: for $b\in\mathcal H^{ur}$, each connected component of the fibre is a Lagrangian torsor under the generalised Jacobian $\operatorname{Jac}(X_b,\rho_b^*\mathbb D)$ of Proposition \ref{prop:spectral_polarised}.
\end{theorem}
 \begin{proof}
     The proof is divided into several propositions: in Proposition \ref{prop:diag_framed_symplectic} we show that $\DiagFParH$ is symplectic wherever $\theta|_{\mathbb D}$ is regular semisimple, which holds throughout $\mathcal H^{ur}$; in Proposition \ref{prop:spectral_polarised} we identify the fibres over $b\in\mathcal H^{ur}$ as torsors under $\operatorname{Jac}(X_b,\rho_b^*\mathbb D)$; and in Proposition \ref{prop:diag_framed_lagrangian} we show that these fibres are Lagrangian for the symplectic form of Proposition \ref{prop:diag_framed_symplectic}.
 \end{proof}
 \subsection{Deformation theory of diagonally framed irregular parabolic Higgs bundles and symplectic structure}
 
 In this section we study the deformations of the moduli space $\DiagFParH$ and show that it is a symplectic scheme. 

 Given $(E_\star,\theta,\phi)\in\DiagFParH$, consider the complex
 \begin{equation} \label{eq:def_complex_diag_framed_Higgs}
     \DDelta:\End^n(E)(-\mathbb{D}_0)\stackrel{\mathrm{ad}(\theta)}{\longrightarrow }\Enddiag(E)\otimes K(\mathbb{D}).
\end{equation}

Note that by \eqref{eq:thetadiag}, the complex is well-defined. Indeed, in a local coordinate, $\theta=\sum_{i\ge 0}X_iz^{i-n}dz$, with $X_i\in\ft$ for $i=0,\dots,n-2$ and $X_{n-1}\in\ft\oplus\fn$, while a section $s$ of $\Endn(E)(-\mathbb D_0)$ has an expansion $s=z^{n-1}Y_{n-1}+z^nY_n+\cdots$ with $Y_{n-1}\in\fn$. Hence
\[[\theta, s]=\sum_{k\ge n-1}\sum_{i+j=k}[X_i, Y_j]z^{k-n}dz\]
has at most a simple pole, with residue $[X_0,Y_{n-1}]\in\fn$, as required of a section of $\Enddiag(E)\otimes K(\mathbb{D})$.
\begin{proposition}\label{prop:diag_framed_symplectic}
     The space of infinitesimal deformations of a diagonally framed parabolic Higgs bundle $(E_\star,\theta,\phi)$ is $\mathbb{H}^1(\DDelta)$ where $\DDelta$ is the complex defined in \eqref{eq:def_complex_diag_framed_Higgs}. 
     
     Moreover, $\mathbb{H}^0(\DDelta)=0$ and $\mathbb{H}^2(\DDelta)=0$ if $\theta$ is regular semisimple. Serre duality induces a symplectic form $\mathbb{H}^1(\DDelta)\cong \mathbb{H}^1(\DDelta)^\vee$.
 \end{proposition}
 \begin{proof}
     The first assertion follows as in Proposition \ref{prop2}, by observing that the second term needs to be restricted to the space where the Higgs field takes values.

     Regarding hypercohomology, we have a short exact sequence of complexes
     \begin{equation}
         \label{eq:SES_DDelta}
     \mathcal{D}_{\bullet}^\Delta\hookrightarrow \mathcal{D}_{\bullet}\twoheadrightarrow \left[0\longrightarrow\mathfrak{q}_{\mathbb{D}}^p\right].
     \end{equation}
     which induces a long exact sequence in hypercohomology implying in particular $\mathbb{H}^0(\DDelta)\subseteq\mathbb{H}^0(\mathcal{D}_\bullet)=0$ by Lemma \ref{lem:HH0HH2D}.
 The vanishing of $\mathbb{H}^2(\DDelta)$ and the self-duality of $\mathbb{H}^1(\DDelta)$ follow from Lemma \ref{lm:self_duality_D} below. More precisely, when $\theta|_{\mathbb D}$ is regular semisimple, the natural morphism from $\DDelta$ to its Serre dual is a quasi-isomorphism. Serre duality therefore gives a non-degenerate pairing
     \[
     \mathbb H^1(\DDelta)\otimes\mathbb H^1(\DDelta)\longrightarrow\mathbb C.
     \]
     As for the framed deformation complex in Proposition \ref{prop2}, this pairing is skew-symmetric, by invariance of the trace pairing and the sign in the dual of the differential $\operatorname{ad}(\theta)$. Hence it defines the required symplectic form. Its closedness follows from the closedness of the ambient symplectic form on $\FParH$.
 \end{proof}
\begin{lemma}
\label{lm:self_duality_D}
     There is a natural short exact sequence of complexes
     \[
     0\longrightarrow\DDelta\longrightarrow (\DDelta)^\vee
     \longrightarrow
     \left[
     \mathfrak{q}_\mathbb{D}^p
     \stackrel{\operatorname{ad}(\theta|_{\mathbb{D}})}{\longrightarrow}
     \mathfrak{q}_\mathbb{D}^p
     \right]
     \longrightarrow0,
     \]
     where $(\DDelta)^\vee$ denotes the Serre dual complex. In particular, if $\theta|_{\mathbb D}$ is regular semisimple, the natural morphism
     \[
     \DDelta\longrightarrow(\DDelta)^\vee
     \]
     is a quasi-isomorphism.
 \end{lemma}
   \begin{proof}
   Since
   \[
   \DDelta=\left[
   \Endn(E)(-\mathbb D_0)
   \stackrel{\operatorname{ad}(\theta)}{\longrightarrow}
   \Enddiag(E)\otimes K(\mathbb D)
   \right],
   \]
   its Serre dual is
   \[
   (\DDelta)^\vee=\left[
   (\Enddiag(E))^\vee(-\mathbb D)
   \stackrel{\operatorname{ad}(\theta)}{\longrightarrow}
   \Endp(E)\otimes K(\mathbb D)
   \right].
   \]
   Here we have used the duality
   $\Endn(E)^\vee\cong\Endp(E)(D)$ and the identity
   $D+\mathbb D_0=\mathbb D$.

   The trace pairing gives a natural morphism of complexes
   \[
   \DDelta\longrightarrow(\DDelta)^\vee.
   \]
   Dualising \eqref{eq:enddiag}, and using the same trace pairing, identifies the quotient of the degree-zero terms with $\mathfrak q^p_{\mathbb D}$; the quotient of the degree-one terms is also $\mathfrak q^p_{\mathbb D}$. The differential induced on these quotients is precisely
   $\operatorname{ad}(\theta|_{\mathbb D})$. Hence we obtain the asserted short exact sequence of complexes.

   If $\theta|_{\mathbb D}$ is regular semisimple, its centralizer is $\mathfrak t_{\mathbb D}$. Since $\mathfrak q^p_{\mathbb D}$ consists of the directions transverse to $\mathfrak t_{\mathbb D}$, the induced map
   \[
   \operatorname{ad}(\theta|_{\mathbb D}):
   \mathfrak q^p_{\mathbb D}\longrightarrow\mathfrak q^p_{\mathbb D}
   \]
   is an isomorphism. Thus the quotient complex is acyclic, and the morphism
   $\DDelta\to(\DDelta)^\vee$ is a quasi-isomorphism.
   \end{proof}
  \begin{corollary}\label{cor:dim_DiagFramedH}
      The moduli space of diagonally framed irregular parabolic Higgs bundles has dimension
      \[
\dim\DiagFParH=2\left(r^2(g-1)+n\frac{r(r+1)}{2}\right)=2\dim\mathcal{H}
      \]
  \end{corollary}
 \begin{proof}
 Denote by $\mathfrak{b}\subset\mathfrak{gl}_r$ a Borel subalgebra such that $\mathfrak{t},\mathfrak{n}\subset\mathfrak{b}\subset\mathfrak{p}$.
     From Proposition \ref{prop:diag_framed_symplectic}, we have that
     \[
     \dim\DiagFParH=\dim\mathbb{H}^1(\DDelta)=-\chi(\DDelta)=-\chi(\mathcal{D}_\bullet)-2\dim(\mathfrak{p}\cap\fq)-(n-2)\dim\fq
     \]\[
     =\dim\FParH-\dim(\mathfrak{l}\cap\fq)-(n-1)\dim\fq\]\[\stackrel{\text{Prop. \ref{prop:HH0HH2D}}}{=}
    2\left(r^{2}(g-1)+r^2n-\dim\mathfrak{n}-\frac{\dim(\mathfrak{l}\cap\fq)}{2}-\frac{(n-1)\dim\fq}{2}\right)
     \]\[=2\left(r^{2}(g-1)+n(r^2-\dim(\mathfrak{b}\cap\fq))\right)=2\left(r^2(g-1)+n\frac{r(r+1)}{2}\right).\]
 \end{proof} 
 \begin{remark}\label{rk:subtorsor}
     Over the locus of $\ParH$ where $\theta$ is regular semisimple at every point of $D$, the subscheme $\DiagFParH\subset\FParH$ is a subtorsor over its image, under the group $(T_{\DD}\rtimes W)/\CC^\times$. The identity component $T_\DD/\CC^\times$ is a commutative group of dimension $rn-1$, isomorphic to $(\CC^\times)^{r\ell-1}\times\CC^{\,r(n-\ell)}$, and it is a Cartan subgroup of the group of automorphisms of a framing. It acts freely on diagonal framings, and transitively on those inducing a given ordering of the eigenlines, while $W$ permutes these orderings simply transitively. In particular, $W$ is trivial for full flags.
 \end{remark}
    \begin{corollary}
         Let $\mathcal H^{ur}\subset\mathcal H$ be as in Proposition \ref{prop:fibers-abelian}, i.e.\ the set of spectral curves which are smooth and unramified over $D$. Then, $\DiagFParH\times_\mathcal{H}\mathcal{H}^{ur}$ is a smooth symplectic subvariety of $\FParH$. 
     \end{corollary}
     \begin{proof}
         The only thing we need to remark is that when the spectral curve is smooth and unramified over the divisor, then the Higgs field is regular semisimple over the divisor, and so Proposition \ref{prop:diag_framed_symplectic} applies. 
     \end{proof}
  
 For the sake of completeness, we next produce an explicit description of the sheaf $(\Enddiag)^\vee$. Define the sheaf $\Enddiagd(E)$ via the short exact sequence
 \begin{equation}\label{eq:Enddiagd}
     \Enddiagd(E)\hookrightarrow \Endp(E)(\mathbb{D})\stackrel{\mathrm{pr}_{\ft}}{\twoheadrightarrow} \ft_{\mathbb D}\otimes\mathcal O_X(\mathbb D),
 \end{equation}
 where $\mathrm{pr}_{\ft}$ is the restriction to $\mathbb D$ followed by the projection to the first summand of the decomposition of $\mathfrak{gl}_{\mathbb D}$ into $\ft_{\mathbb D}$ and its orthogonal complement $\fq_{\mathbb D}$ for the trace pairing.
 \begin{lemma}
     There is a canonical isomorphism
     \[
     (\Enddiag(E))^\vee\cong\Enddiagd(E).
     \]
 \end{lemma}
 \begin{proof}
     The assertion is local around $x$, since away from $D$ all the sheaves involved coincide with $\End(E)$. Near $x$ we have $z^n\End(E)\subset\Enddiag(E)\subset\End(E)$, so the trace pairing identifies $(\Enddiag(E))^\vee$ with the sheaf of sections $B$ of $\End(E)(\mathbb D)$ such that $\mathrm{tr}(BA)$ is holomorphic for every section $A$ of $\Enddiag(E)$. Write
     \[
     B=z^{-n}\sum_{j\ge 0}B_jz^j,\qquad A=\sum_{i\ge 0}A_iz^i,
     \]
     where $A_i\in\ft$ for $i\le n-2$, $A_{n-1}\in\ft\oplus\fn$, and $A_i$ is arbitrary for $i\ge n$. Since the coefficients $A_i$ can be chosen independently, $\mathrm{tr}(BA)$ is holomorphic for all such $A$ if and only if $\mathrm{tr}(B_jA_i)=0$ for all admissible $A_i$ whenever $i+j\le n-1$. Taking $i=0$ shows that $B_0,\ldots,B_{n-1}$ are orthogonal to $\ft$, that is, they lie in $\fq$. The case $(i,j)=(n-1,0)$ shows in addition that $B_0$ is orthogonal to $\fn$, that is, $B_0\in\mathfrak p$. These are precisely the conditions defining $\Enddiagd(E)$.
 \end{proof}

 \subsection{Hodge theory of irregularly framed line bundles}\label{sec:Hodge}
 
 Before we can tackle the spectral correspondence, we need some preliminary results.

 Let $Y$ be a curve and $\DD=\sum n_xx\subset Y$ an effective divisor, not necessarily reduced, with underlying reduced divisor $\DD^{red}=:D\subset Y$.%
 
 Note that there exists a short exact sequence 
 \begin{equation}
     \label{eq:O*-DD}
 \ZZ(-D)\hookrightarrow \mathcal{O}(-\DD)\stackrel{\exp(2\pi i -)}{\twoheadrightarrow }\mathcal{O}^\times(-\DD),
 \end{equation}
 where $\ZZ(-D)$ is the sheaf of integer valued functions that vanish at $x\in D$, and $ \mathcal{O}^\times(-\DD)\subset \mathcal{O}^\times$ is the image subsheaf of the exponential map. In particular, $\Oo^\times(-\DD)$ consists of functions whose value at $x\in D$ is $1$, while their $j$-th derivative is $0$ for $1\leq j\leq n_x-1$ (the $n_x$-th derivative is generically nonzero: this is what distinguishes $\Oo^\times(-\DD)$ from $\Oo^\times(-\DD_0)$).
 \begin{proposition}
\label{prop:jacobian_framed} 
 Define
    \[
    \mathrm{Jac}(X,\DD):=\frac{H^1(X,\mathcal{O}(-\DD))}{H^1(X,\ZZ(-D))}
    \]
    Then, $\Jac(X,\DD)$ is the connected component of the moduli space of irregular framed line bundles. 
\end{proposition}
 \begin{proof}
 This proof follows \cite[Prop. 3.10]{LL} closely. Consider the short exact sequence
 \begin{equation}
     \label{eq:ses_O*(-D)}
\mathcal{O}^\times(-\DD)\hookrightarrow \mathcal{O}^\times\twoheadrightarrow \mathcal{O}^\times_{\DD}, \end{equation} which induces an isomorphism
 \[
 H^1(\mathcal{O}^\times(-\DD))\cong \mathbb{H}^1(\mathcal{O}^\times\twoheadrightarrow \mathcal{O}_{\DD}^\times).
 \]
 Choosing a Cech covering, we may interpret cocycles in $\mathbb{H}^1(\mathcal{O}^\times\twoheadrightarrow \mathcal{O}_{\DD}^\times)$ as pairs $(f_{\alpha\beta},s_\gamma)\in C^1(U_{\alpha\beta},\mathcal{O}^\times)\times C^0(U_{\gamma},\mathcal{O}^\times_{\DD}) $ such that $f_{\alpha\beta}=s_\alpha/s_\beta$. We claim that $\{f_{\alpha\beta}\}_{\alpha\beta}$ determines an isomorphism class of vector bundles and $\{s_\alpha\}$ a section in $H^0(\mathcal{O}_{\DD}^\times)$, namely, a framing. The first assertion is clear; for the second, we need to prove that $s^{(j)}_\alpha(x)=s^{(j)}_\beta(x)$ for all $x\in D$ and all $j=0,\dots, n_x-1$ (where $n_x$ is the multiplicity of $\DD$ at $x\in D$). Since $f_{\alpha\beta}=\exp(g_{\alpha\beta})$ with $g_{\alpha\beta}^{(j)}(x)=0$ for all $x\in D$, $j=0,\dots, n_x-1$, it follows that $f_{\alpha\beta}^{(j)}(x)=0$
 for all $1\leq j\leq n_x-1$. Thus,
 \[s_\alpha^{(j)}(x)=\sum_{i+l=j} f_{\alpha\beta}^{(i)}s_\beta^{(l)}(x),\] all of whose terms vanish except for $s_\beta^{(j)}(x)$ given that $j\leq n_x-1$.

 Writing the long exact sequence in cohomology associated to \eqref{eq:ses_O*(-D)}, we get that
 \[
 \frac{H^1(X,\mathcal{O}(-\DD))}{H^1(X,\ZZ(-D))}=\mathrm{Ker}\left(H^1(X,\mathcal{O}^\times(-\DD))\longrightarrow H^2(X,\ZZ(-D))\right)
 \]
 is the connected component of the abelian group of framed line bundles. Indeed, from $0\to\ZZ(-D)\to\mathbb Z\to\ZZ_D\to0$, since $\ZZ_D$ is a skyscraper sheaf supported on the finite (hence discrete) subset $D\subset X$, we have $H^1(X,\ZZ_D)=H^2(X,\ZZ_D)=0$; the long exact sequence then gives $H^2(X,\ZZ(-D))\cong H^2(X,\mathbb Z)\cong\mathbb Z$. This is a discrete group, whence the conclusion.

 Conversely, an irregular framed line bundle is given by Čech cochains $(g_{\alpha\beta})\in C^1(\mathcal{O}^\times)$, $(s_\alpha)\in C^0(\mathcal{O}^\times_{\DD})$ such that
 \[g_{\alpha\beta}g_{\beta\gamma}g_{\gamma\alpha}=1,\qquad s_\alpha=g_{\alpha\beta}s_\beta\ \text{ in }\ \mathcal{O}^\times_{\DD}(U_{\alpha\beta}),\]
 modulo the relation $(g_{\alpha\beta},s_\alpha)\sim(h_\alpha g_{\alpha\beta}h_\beta^{-1},h_\alpha s_\alpha)$ with $(h_\alpha)\in C^0(\mathcal{O}^\times)$. These are precisely the $1$-cocycles and coboundaries of $\mathcal{O}^\times\twoheadrightarrow\mathcal{O}^\times_{\DD}$, so the statement follows.

 \end{proof}
 \begin{corollary}\label{cor:Jac_framed}
     With the notation of Proposition \ref{prop:jacobian_framed},
     $\mathrm{Jac}(X,\DD)$ is a generalised Jacobian fitting into an exact sequence
     \[
    H^0(\mathcal{O}_\DD^\times)/\mathbb{C}^\times\hookrightarrow\mathrm{Jac}(X,\DD)\twoheadrightarrow\mathrm{Jac}(X)
     \] 
     where $
H^0(\mathcal{O}_\DD^\times)/\mathbb{C}^\times
\cong
(\mathbb{C}^\times)^{|D|-1}
\times
\mathbb{C}^{\sum_{x\in D}(n_x-1)}.
$
 \end{corollary}
 \begin{proof}
 The assertion follows from the long exact sequence in cohomology induced by \eqref{eq:ses_O*(-D)} and the exact diagram
 \[
\xymatrix{&0\ar[d]&0\ar[d]&0\ar[d]&\\
0\ar[r]&\ZZ(-D)\ar[d]\ar[r]&\mathbb{Z}\ar[d]\ar[r]&\mathbb{Z}_{D}\ar[d]\ar[r]&0\\
0\ar[r]&\mathcal{O}(-\DD)\ar[d]\ar[r]&\mathcal{O}\ar[d]\ar[r]&\mathcal{O}_{\DD}\ar[d]\ar[r]&0\\
0\ar[r]&\mathcal{O}^\times(-\DD)\ar[d]\ar[r]&\mathcal{O}^\times\ar[d]\ar[r]&\mathcal{O}^\times_{\DD}\ar[d]\ar[r]&0\\
&0&0&0&}
 \]
inducing an exact sequence
\begin{equation}\label{eq:semiabelian_var}
\frac{H^0(\mathcal{O})}{H^0(\mathbb{Z})}\cong H^0(\mathcal{O}^\times)\hookrightarrow\frac{H^0(\mathcal{O}_{\DD})}{H^0(\mathbb{Z}_{D})}\cong H^0(\mathcal{O}_{\DD}^\times)\longrightarrow \frac{H^1(\mathcal{O}(-\DD))}{H^1(\ZZ(-D))}\twoheadrightarrow \frac{H^1(\mathcal{O})}{H^1(\mathbb{Z})}
\end{equation}
For each $x\in D$, let $\mathfrak m_x$ denote the maximal ideal of the local Artinian ring $\mathcal O_{n_xx}$. There is an exact sequence
\[
1\longrightarrow 1+\mathfrak m_x\longrightarrow
\mathcal O_{n_xx}^{\times}\longrightarrow \mathbb C^{\times}
\longrightarrow 1.
\]
Since $\mathfrak m_x$ is nilpotent, the logarithm identifies $1+\mathfrak m_x$ with the additive group of $\mathfrak m_x$, which has dimension $n_x-1$. Hence, non-canonically,
\[
H^0(\mathcal O_{n_xx}^{\times})\cong
\mathbb C^{\times}\times\mathbb C^{n_x-1}.
\]
Taking the product over $x\in D$ and quotienting by the diagonal subgroup of constant units $\mathbb C^{\times}$ gives
\[
H^0(\mathcal O_{\DD}^{\times})/\mathbb C^{\times}
\cong (\mathbb C^{\times})^{|D|-1}\times
\mathbb C^{\sum_{x\in D}(n_x-1)},
\]
as claimed.

 \end{proof}
 
Kato and Russell associate to a smooth proper complex variety $Y$ and an effective divisor $M$, possibly non-reduced, a generalised Albanese variety $\operatorname{Alb}(Y,M)$ together with a Hodge-theoretic presentation which retains the additive contribution coming from the multiplicities of $M$ \cite{KatoRussell}. For a smooth projective curve, their construction recovers the Rosenlicht--Serre generalised Jacobian with modulus. In particular, for $\DD=\sum_{x\in D}n_xx$, the connected commutative algebraic group underlying this Hodge-theoretic object is an extension of $\Jac(X)$ by the linear algebraic group
\[
L_{\DD}=H^0(\mathcal O_{\DD}^{\times})/\mathbb C^{\times}
\cong (\mathbb C^{\times})^{|D|-1}\times
\mathbb G_a^{\deg\DD-|D|}.
\]
Thus the toric part depends only on the reduced divisor $D$, whereas the multiplicities of $\DD$ are recorded by the additive factor. When $\DD=D$ is reduced, the additive factor vanishes, the resulting generalised Jacobian is semiabelian, and the Kato--Russell presentation recovers the usual mixed-Hodge-theoretic description of a generalised Jacobian. 

More precisely, Kato--Russell work with the category $\mathcal H$ introduced in \cite[\S 2.2, pp. 787--788]{KatoRussell}. An object of $\mathcal H$ is a tuple
\[
H=(H_{\mathbb Z},H_V,W_\bullet H_{\mathbb Q},W_\bullet H_V,F^\bullet H_V,a,b),
\]
where $H_{\mathbb Z}$ is a finitely generated $\mathbb Z$-module, $H_V$ is a finite-dimensional complex vector space, $W_\bullet$ are increasing weight filtrations on $H_{\mathbb Q}:=H_{\mathbb Z}\otimes\mathbb Q$ and $H_V$, $F^\bullet$ is a decreasing Hodge filtration on $H_V$, and
\[
a:H_{\mathbb C}:=H_{\mathbb Z}\otimes\mathbb C\longrightarrow H_V,
\qquad
b:H_V\longrightarrow H_{\mathbb C}
\]
are filtration-preserving maps satisfying $b\circ a=\mathrm{Id}_{H_{\mathbb C}}$. Thus ordinary mixed Hodge structures embed as the full subcategory for which $H_V=H_{\mathbb C}$. Kato--Russell describe the curve case explicitly in Example 2.1 of \cite[pp. 788--790]{KatoRussell}.

We also recall their Tate-twist convention. For an integer $r$, $H(r):=H\otimes\mathbb Z(r)$, where $\mathbb Z(1)=(2\pi i)\mathbb Z$ is the usual pure Hodge structure of type $(-1,-1)$ and weight $-2$. Hence
\[
W_kH(r)=W_{k+2r}H\otimes\mathbb Z(r),
\qquad
F^pH(r)_V=F^{p+r}H_V\otimes\mathbb C.
\]
In particular, twisting by $(1)$ shifts every Hodge type $(p,q)$ to $(p-1,q-1)$ and every weight by $-2$. Kato--Russell use the usual Tate objects $\mathbb Z(r)$ in Example 2.1 and explicitly place $H^1(X,Y_-)(1)$ in $\mathcal H_{1,\{-1,-2\}}$ in \cite[\S 4.2, p. 792]{KatoRussell}.

In our curve case, set $U:=X\setminus D$, $I:=\mathcal O_X(-\DD)$, $I_1:=\mathcal O_X(-D)$ and
\[
J:=II_1^{-1}=\mathcal O_X(D-\DD).
\]
The objects relevant to the Albanese with modulus are $H:=H^1(X,\DD_-)(1)$, $H^*:=H^1(X,\DD_+)(1)$, where the signs label dual Hodge-theoretic objects associated with the same effective divisor $\mathbb D$. This is the one-dimensional specialization of the object $H^{2n-1}(X,Y_\pm)(n)$ described by Kato--Russell in \cite[\S 6.4, p. 802]{KatoRussell}; the identification of its quotient with $\operatorname{Alb}(X,Y)$ is \cite[\S 6.5, p. 802]{KatoRussell}. The integral and vector-space realizations of $H:=H^1(X,\DD_-)(1)$ are
\[
H_{\mathbb Z}=H_c^1(U,\mathbb Z)/\text{torsion},\qquad
H_{\mathbb C}=H_{\mathbb Z}\otimes\mathbb C,\qquad
H_V=H_{\mathbb C}\oplus H^0(X,K_X/JK_X),
\]
with the natural inclusion $a:H_{\mathbb C}\to H_V$ and projection $b:H_V\to H_{\mathbb C}$. Its weight filtration is
\[
W_{-1}H=H,\qquad W_{-3}H=0,
\]
\[
W_{-2}H_{\mathbb Q}=\ker\bigl(H_{\mathbb Q}\longrightarrow H^1(X,\mathbb Q(1))\bigr),\qquad
W_{-2}H_V=\ker\bigl(H_V\longrightarrow H^1(X,\mathbb C)\bigr),
\]
and its Hodge filtration is
\[
F^{-1}H_V=H_V,\qquad F^1H_V=0,
\]
\[
F^0H_V=\operatorname{Im}\left(
H^0(X,K_X)\longrightarrow
H_c^1(U,\mathbb C)\oplus H^0(X,K_X/JK_X)
\right),
\]
where the first component is the map of \cite[\S 6.2]{KatoRussell} and the second is the natural quotient. The associated Hodge-theoretic presentation is
\[
\operatorname{Alb}(X,\DD)\cong H_{\mathbb Z}\backslash H_V/F^0H_V.
\]
The summand $H^0(X,K_X/JK_X)$ has dimension $\deg\DD-|D|$ and is the additive part of the Hodge realization. In particular, it vanishes when $\DD=D$, in which case $H_V=H_{\mathbb C}$ and one recovers the ordinary mixed Hodge structure attached to the semiabelian generalised Jacobian.

\begin{corollary}\label{cor:Kato_Russell}
Let $\DD=\sum_{x\in D}n_xx$. The generalised Jacobian $\Jac(X,\DD)$ of Proposition \ref{prop:jacobian_framed} is the Albanese variety with modulus $\operatorname{Alb}(X,\DD)$ of Kato--Russell \cite{KatoRussell}. Consequently, over $\mathbb C$, $\Jac(X,\DD)$ admits the Hodge-theoretic presentation with additive part associated by Kato--Russell to the pair $(X,\DD)$.
\end{corollary}

\begin{proof}
For a smooth projective curve, the Albanese variety with modulus of Kato--Russell is the Rosenlicht--Serre generalised Jacobian with modulus. The result therefore follows from Proposition \ref{prop:jacobian_framed} and Corollary \ref{cor:Jac_framed}.
\end{proof}

 \subsection{Spectral data via partitions}\label{sec:spectral_data_partitions}
Using the results of the previous section, we may now describe the spectral data of diagonally framed Higgs bundles. Let
\[
d_b:=d+r(r-1)(g-1)+\deg(\mathbb D)\frac{r(r-1)}{2}
\]
be the degree of the spectral line bundle, as in Proposition \ref{prop:fibers-abelian}. We denote by $\mathcal P_\alpha$ the set of choices, for every $x\in D$, of a partition of the $r$ points of $\rho_b^{-1}(x)$ into subsets of cardinalities prescribed by the multiplicities of the parabolic weights at $x$. We also denote by $\Sigma_b$ the set of choices, for every $x\in D$, of an ordering $\rho_b^{-1}(x)=\{y_{x,1},\ldots,y_{x,r}\}$. Let $e_1,\ldots,e_r$ be the standard basis of $\mathbb C^r$. Each $\sigma\in\Sigma_b$ then determines an element $\wp(\sigma)\in\mathcal P_\alpha$: the subspace $E_{x,j}$ is the sum of the eigenlines over those $y_{x,k}$ with $e_k\in F^{\rm ref}_{x,j}$.

\begin{proposition}
\label{prop:spectral_polarised}
Let $\mathcal H^{ur}\subset\mathcal H$ be as in Proposition \ref{prop:fibers-abelian}. Then
\[
\DiagFParH\cap h^{-1}_{FParH}(b)
\cong
\bigsqcup_{\sigma\in\Sigma_b}
\operatorname{Pic}^{d_b}\bigl(X_b,\rho_b^*\mathbb D\bigr),
\]
where $\operatorname{Pic}^{d_b}(X_b,\rho_b^*\mathbb D)$ denotes the moduli space of pairs $(L,\tau)$ consisting of a line bundle $L$ of degree $d_b$ on $X_b$ and a framing
\[
\tau:L|_{\rho_b^*\mathbb D}\xrightarrow{\sim}\mathcal O_{\rho_b^*\mathbb D}.
\]
In particular, each connected component is a torsor under the generalised Jacobian
\[
\operatorname{Jac}(X_b,\rho_b^*\mathbb D).
\]
The forgetful map $\zeta_H$ sends the component indexed by $\sigma$ to the component of $h_{ParH}^{-1}(b)$ indexed by $\wp(\sigma)$.
\end{proposition}

\begin{proof}
Fix $\sigma\in\Sigma_b$. Since $b\in\mathcal H^{ur}$, for every $x\in D$ the covering $\rho_b:X_b\to X$ is unramified over $x$. Hence, writing
\[
\rho_b^{-1}(x)=\{y_{x,1},\ldots,y_{x,r}\},
\]
numbered according to $\sigma$, we have a disjoint decomposition of schemes
\[
\rho_b^*\mathbb D
=
\bigsqcup_{x\in D}\bigsqcup_{i=1}^r n_x y_{x,i}.
\]
Let $(L,\tau)\in\operatorname{Pic}^{d_b}(X_b,\rho_b^*\mathbb D)$. By the Beauville--Narasimhan--Ramanan correspondence, $L$ determines a Higgs bundle
\[
(E,\theta)=(\rho_{b*}L,\rho_{b*}\lambda),
\]
where $\lambda$ is the tautological section. The choice of $\sigma$ determines the parabolic filtration of $E$ described above, which is that of Proposition \ref{prop:fibers-abelian} for the partition $\wp(\sigma)$.

The framing $\tau$ restricts to a trivialisation of $L$ on every thickened point $n_xy_{x,i}$. Pushing these trivialisations forward gives
\[
E|_{\mathbb D}
\cong
\bigoplus_{x\in D}\bigoplus_{i=1}^r L|_{n_xy_{x,i}}
\xrightarrow{\sim}
\mathcal O_{\mathbb D}^{\oplus r},
\]
locally over each $x\in D$, the summand $L|_{n_xy_{x,k}}$ corresponding to the basis vector $e_k$. This framing is compatible with the parabolic filtration, and with respect to it $\theta$ is diagonal, since the summands are precisely its spectral eigenlines. Thus $(L,\tau,\sigma)$ determines a point of $\DiagFParH\cap h^{-1}_{FParH}(b)$.

Conversely, let $(E_\star,\theta,\varphi)$ be a diagonally framed Higgs bundle lying over $b$. The BNR correspondence determines a unique line bundle $L$ of degree $d_b$ on $X_b$ such that $E\cong\rho_{b*}L$. Being diagonally framed only records the class of $\theta$ in $\mathfrak q_{\mathbb D}^p$: for a lift $\Phi$ of $\varphi$ and $n_x\ge 2$, the coefficients $X_0,\ldots,X_{n_x-2}$ of $\Phi^*\theta$ lie in $\mathfrak t$ and $X_{n_x-1}$ lies in $\mathfrak t\oplus\mathfrak n_x$, so $\Phi$ need not diagonalise $\theta$. By \eqref{eq:A_U1}, the other lifts of $\varphi$ are $\Phi\circ({\rm Id}+z^{n_x-1}N)$ with $N\in\mathfrak n_x$. Such a change leaves $X_0,\ldots,X_{n_x-2}$ untouched and replaces $X_{n_x-1}$ by $X_{n_x-1}+[X_0,N]$. Since $b\in\mathcal H^{ur}$, the eigenvalues of $X_0\in\mathfrak t$ are pairwise distinct, so $\mathrm{ad}(X_0)$ is an automorphism of $\mathfrak n_x$; hence there is a unique $N$ for which $X_{n_x-1}+[X_0,N]$ lies in $\mathfrak t$. When $n_x=1$, the only coefficient $X_0$ lies in $\mathfrak t\oplus\mathfrak n_x$ and has pairwise distinct eigenvalues, and there is likewise a unique $u\in U_x$ with $u^{-1}X_0u\in\mathfrak t$. So $\varphi$ has a unique lift $\Phi$ which diagonalises $\theta|_{\mathbb D}$.

Since $\rho_b$ is unramified over $D$, the restriction of $E$ to $\mathbb D$ decomposes canonically into the spectral eigensummands $L|_{n_xy}$, $y\in\rho_b^{-1}(x)$. As $\Phi$ diagonalises $\theta$, it maps each $e_k$ to the eigensummand of one point over $x$, which we call $y_{x,k}$. This defines $\sigma\in\Sigma_b$, and the restrictions of $\Phi$ to the $e_k$ give trivialisations of $L|_{n_xy_{x,k}}$. Together these yield
\[
\tau:L|_{\rho_b^*\mathbb D}\xrightarrow{\sim}\mathcal O_{\rho_b^*\mathbb D}.
\]
Since $\Phi$ is compatible with the parabolic filtration, the latter is the one determined by $\sigma$. The uniqueness of $\Phi$ shows that $\tau$ is well defined, and these two constructions are inverse to each other.

Finally, tensor product with a degree-zero line bundle framed trivially along $\rho_b^*\mathbb D$ acts freely and transitively on each fixed-degree framed Picard component. Hence every component above is a torsor under $\operatorname{Jac}(X_b,\rho_b^*\mathbb D)$.
\end{proof}

Proposition \ref{prop:spectral_polarised} identifies the fibres of the Hitchin map on $\DiagFParH$ with torsors of the correct (half) dimension. It remains to show that  the fibres are \emph{isotropic} for the symplectic form $\Phi_\Delta$ of Proposition \ref{prop:diag_framed_symplectic}.

\begin{proposition}\label{prop:diag_framed_lagrangian}
    Let $b\in\mathcal H^{ur}$, and let $\mathbf O$ be the (regular semisimple) orbit datum induced by $b$ at every $x\in D$. Then each connected component of $\DiagFParH\cap h_{FParH}^{-1}(b)$ is a Lagrangian subvariety of $(\DiagFParH,\Phi_\Delta)$.
\end{proposition}
\begin{proof}
    Let $F$ be a connected component of $\DiagFParH\cap h_{FParH}^{-1}(b)$, and let $p=(E_\star,\theta,\phi)\in F$. By Proposition \ref{prop:spectral_polarised}, $F$ is identified with $\operatorname{Pic}^{d_b}(X_b,\rho_b^*\mathbb D)$. Let $(L,\tau)$ be the framed spectral line bundle corresponding to $p$, so that $E=\rho_{b*}L$ and $\phi$ is induced by $\tau$. Since the infinitesimal automorphisms of a framed line bundle are the functions vanishing along the framing divisor, and $\rho_b$ is finite,
    \[
    T_{(L,\tau)}\operatorname{Pic}^{d_b}(X_b,\rho_b^*\mathbb D)\;=\;H^1\bigl(X_b,\,\mathcal O_{X_b}(-\rho_b^*\mathbb D)\bigr)\;=\;H^1\bigl(X,\,\rho_{b*}\mathcal O_{X_b}\otimes\mathcal O_X(-\mathbb D)\bigr).
    \]

    The sheaf $\rho_{b*}\mathcal O_{X_b}\otimes\mathcal O_X(-\mathbb D)$ acts on $E=\rho_{b*}L$ by multiplication, commuting with $\theta$, and it is contained in $\End(E)\otimes\mathcal O_X(-\mathbb D)\subset\End^n(E)\otimes\mathcal O_X(-\mathbb D_0)$ (see \eqref{eq:End_n_from_End}), which is the degree-$0$ term of both $\DDelta$ and $\mathcal D_\bullet$. Since $\operatorname{ad}(\theta)$ vanishes on it, the inclusion in degree $0$ defines morphisms of complexes
    \[
    \iota\ :\ \rho_{b*}\mathcal O_{X_b}\otimes\mathcal O_X(-\mathbb D)\,[0]\ \longrightarrow\ \DDelta\ \longrightarrow\ \mathcal D_\bullet .
    \]
    A first-order deformation of $(L,\tau)$ given by a \v{C}ech cocycle $\{c_{i_1i_2}\}$ of $\mathcal O_{X_b}(-\rho_b^*\mathbb D)$ reglues $E=\rho_{b*}L$ by ${\rm Id}+\varepsilon\,\rho_{b*}c_{i_1i_2}$, which is the identity on $E|_{\mathbb D}$, so that $\theta$ and the framing are unchanged; hence the differential at $p$ of the identification of Proposition \ref{prop:spectral_polarised} is the map $\iota_*$ on $\mathbb H^1$, and $T_pF=\iota_*\bigl(H^1(X,\rho_{b*}\mathcal O_{X_b}\otimes\mathcal O_X(-\mathbb D))\bigr)\subset\mathbb H^1(\DDelta)$.

    By Proposition \ref{prop:diag_framed_symplectic}, $\Phi_\Delta$ is the restriction of $\Phi$, and by \eqref{e10} the latter is induced by the cup product followed by the homomorphism of complexes $\Pi:\mathcal D_\bullet\otimes\mathcal D_\bullet\to K_X[-1]$ of \eqref{e9}. The composition $\Pi\circ(\iota\otimes\iota)$ is a homomorphism from a complex concentrated in degree $0$ to the complex $K_X[-1]$, which is concentrated in degree $1$; hence it is zero. Therefore $\Phi_\Delta$ vanishes on $T_pF$, that is, $F$ is isotropic.

    Finally, $\dim F=\dim\operatorname{Jac}(X_b,\rho_b^*\mathbb D)$, and by Corollary \ref{cor:Jac_framed} (applied to $X_b$ and the degree-$rn$ divisor $\rho_b^*\mathbb D$),
    \[
    \dim\operatorname{Jac}(X_b,\rho_b^*\mathbb D)=g(X_b)-1+rn\overset{\eqref{eq:dimgXb}}{=}r^2(g-1)+n\frac{r(r+1)}{2}\overset{\eqref{dimH}}{=}\dim\mathcal H\overset{\text{Cor. \ref{cor:dim_DiagFramedH}}}{=}\tfrac12\dim\DiagFParH.
    \]
    An isotropic subvariety of exactly half the ambient dimension is Lagrangian, which completes the proof.
\end{proof}

\subsection{Spectral correspondence via orbifolds}\label{sec:spectral_data_orbifolds}
 In this section we take a more canonical approach to spectral data via framed Higgs bundles on orbifolds. In this context,  just as in the classical setup \cite{CDDP}, the orbifold structure is determined by the (rational) parabolic weights. On the other hand, the  multiplicities of 
 $\DD$ yield the length of the orbifold framing.
 
 Fix generic invariants $\alpha,\overline{m}$. We may assume that $\alpha_{x,i}=\frac{p_{x,i}}{q_x}$ is rational with a common denominator for each $x$. Thus, in particular, in the full-flag case considered above, $\alpha_{x,i}=i/r$.

Let
\[
\pi:\widetilde X\longrightarrow X
\]
be the root stack obtained by taking a $q_x$-th root of $x$ at every $x\in D$. Thus, if $z$ is a local coordinate centred at $x$, the stacky point $\widetilde{x}$, with uniformising coordinate $w$, admits a formal neighbourhood $\widetilde{\mathbf{D}}_{\tilde{x}}$ of the form 
\[
\widetilde{ \mathbf{D}}_{\tilde{x}}=
\left[\mathrm{Spec}\CC[[w]]/\mu_{q_x}\right] \qquad z=w^{q_x}.
\]
 
By \cite[Lemma 2.17]{Groech} strongly parabolic  $\alpha$-semistable Higgs bundles on $X$ are in correspondence with semistable orbi-Higgs bundles on $\widetilde{X}$, and non-strongly parabolic Higgs bundles with twisted orbi-Higgs bundles \cite[\S 3.1]{CDDP}. The spectral curve for the latter lives in the total space of a twist of $K(\mathbb{D}\times_X\widetilde{X})$ by the $q_x$-th roots of $\mathcal{O}(x)|_{\widetilde{X}}$. The same story applies to our irregular parabolic Higgs bundles, which are ${K}(\mathbb{D})$-twisted regular parabolic Higgs bundles in the naming of \cite{CDDP}. In what follows we show how to incorporate the framing.%
 
 Consider the Cartesian diagram
 \begin{equation}
     \label{eq:defs_X}
     \xymatrix{\mathring{\widetilde{X}}\ar@{^(->}[r]^{\tilde{i}}\ar[d]_{\mathring{\pi}}&\widetilde{X}\ar[d]_\pi\\
     \mathring{X}\ar@{^(->}[r]^{i}&X.
     }
 \end{equation}
 Note that $\mathring{\widetilde{X}}$ is a scheme and $\mathring{\pi}$ is an isomorphism. For $x\in D$, let $\widetilde{x}\in\widetilde X$ denote the orbifold point over $x$. If $z$ is a local coordinate at $x$ and $w$ is a uniformising coordinate at $\widetilde x$, then locally
 \[
 z=w^{q_x},\qquad \widetilde X=[\operatorname{Spec}\mathbb C[[w]]/\mu_{q_x}].
 \]
 Locally, orbifold characters and parabolic weights are related as follows. Let
\[
\chi_a:\mu_{q_x}\longrightarrow\mathbb C^\times,\qquad
\chi_a(\zeta)=\zeta^a,\qquad 0\leq a<q_x,
\]
be the characters of the local orbifold group. We use the convention that the character $\chi_a$ corresponds to the parabolic weight
\[
\alpha=\frac{a}{q_x}.
\]
Thus, if the fibre of an orbibundle $\widetilde E$ over $\widetilde x$ decomposes as
\begin{equation}\label{eq:orbibun_dec}
\widetilde E_{\widetilde x}=\bigoplus_{a=0}^{q_x-1}V_a,
\qquad \mu_{q_x}\text{ acts on }V_a\text{ through }\chi_a,
\end{equation}
then the associated parabolic fibre is endowed with the filtration determined by the ordered weights $a/q_x$ and multiplicities $m_{x,a}=\dim V_a$. Equivalently, once the parabolic type is fixed, the $\mu_{q_x}$-representation
\[
V_\alpha:=\bigoplus_a V_a
\]
is fixed. 

The usual parabolic--orbifold correspondence only uses the reduced marked divisor and the character decomposition above. In particular, it recovers the parabolic filtration and the condition that the Higgs field preserve it, as a morphism of $\mathcal O_D$-modules, follows automatically. Introducing a non-reduced divisor $\DD$ makes it necessary to fatten the local neighbourhoods around the punctures, also within the orbifold. 

In order to do this set
\[
\widetilde{\DD}:=\pi^*\DD=\sum_{x\in D}q_xn_x\widetilde x
\]
the corresponding equivariant infinitesimal neighbourhood of the orbifold divisor. Indeed, locally $z=w^{q_x}$, so the pullback of the ideal $(z^{n_x})$ is $(w^{q_xn_x})$.

Locally one has
\begin{equation}\label{eq:orbifold_jet_invariants}
\left(\mathbb C[[w]]/(w^{q_xn_x})\right)^{\mu_{q_x}}
\cong \mathbb C[[z]]/(z^{n_x}),\qquad z=w^{q_x}.
\end{equation}
The invariant monomials are thus
\[
1,w^{q_x},w^{2q_x},\ldots,w^{(n_x-1)q_x}.
\]
More generally, if $\chi_a$ is a character of $\mu_{q_x}$, and $r_a\in\{0,\ldots,q_x-1\}$ is determined by $r_a+a\equiv0\pmod{q_x}$, then
\begin{equation}\label{eq:orbifold_character_jet}
\left(\mathbb C[[w]]/(w^{q_xn_x})\otimes\chi_a\right)^{\mu_{q_x}}
\cong w^{r_a}\,\mathbb C[[z]]/(z^{n_x}),
\end{equation}
which is a free rank-one $\mathbb C[[z]]/(z^{n_x})$-module. 

\begin{definition}
    An orbi-framing on an orbibundle $\widetilde E$ on $\widetilde{X}$ is a $\mu_{q_x}$-equivariant isomorphism
\[
\widetilde\varphi:\widetilde E|_{q_xn_x\widetilde x}
\stackrel{\sim}{\longrightarrow}
V_\alpha\otimes\mathcal O_{q_xn_x\widetilde x}.
\]
Since the actions of $\Aut(E)$ and $\mu_{q_x}$ commute, one can impose conditions (F1) and (F2) to define an equivalence relation of framings. Explicitly, two framings are equivalent if they coincide on $(q_x(n_x-1)+1)\widetilde x$ for every $x\in D$. A framed (Higgs) bundle on $\widetilde{X}$ is a  Higgs bundle on $\widetilde{X}$ together with an equivalence class of framings. Similarly, we define $d$-framed (Higgs) bundles on $\widetilde{X}$. Here $d$-framed means that $\widetilde\varphi\circ\widetilde\theta\circ\widetilde\varphi^{-1}$ is diagonal on $(q_x(n_x-1)+1)\widetilde x$.
\end{definition}
Taking invariants produces a framing of the associated bundle along $n_xx$ yielding the following.
\begin{lemma}\label{lm:d-frames_O_x-frames}
    The equivalence of categories between (Higgs) bundles on $\widetilde{X}$ and parabolic bundles on $X$ extends to (d-)framed (Higgs) bundles.
\end{lemma}
\begin{proof}
    By the character decomposition of $V_\alpha$ and \eqref{eq:orbifold_character_jet}, taking $\mu_{q_x}$-invariants of $\widetilde\varphi$ yields an isomorphism of $\mathcal O_{n_xx}$-modules. In the trivial-character component this is exactly \eqref{eq:orbifold_jet_invariants}; the other character components are free rank-one $\mathcal O_{n_xx}$-modules by \eqref{eq:orbifold_character_jet}.
\end{proof}

 We may now address the spectral correspondence. Consider $b\in \mathcal H^{ur}$. Over $\widetilde{X}\longrightarrow X$, $\pi^*\mathcal{O}(x)$ has a $q_x$-th root $\Rrtx$. With the notation above, the twisted orbi-Higgs field is a section with values in the corresponding orbifold line bundle $M$, and we denote by
 \[
 \widetilde{X}_b\subset \operatorname{Tot}(M)
 \]
 the associated orbifold spectral curve. Let $\widetilde\rho_b:\widetilde X_b\to\widetilde X$ be the spectral projection and set
 \[
 \widetilde{\DD}_b:=\widetilde\rho_b^*\widetilde\DD.
 \]
 A \emph{framed orbifold spectral line bundle} is an orbifold line bundle $L$ on $\widetilde X_b$ together with, on each component of $\widetilde\DD_b$, an orbi-framing whose character is the one prescribed by the corresponding parabolic weight.

 \begin{proposition}\label{prop:orbifold_spectral_framing}
     Let $b\in \mathcal H^{ur}$ and assume that the parabolic weights have denominators $q_x$. Then the fibre of the Hitchin map 
     \[
     h^\Delta:\DiagFParH\longrightarrow \mathcal{H}
     \]over $b$ is isomorphic to the disjoint union, over $\sigma\in\Sigma_b$, of the moduli spaces of framed orbifold spectral line bundles $(L,\widetilde\varphi)$ on $\widetilde X_b$ framed along $\widetilde\DD_b$, where the character of $L$ at the $k$-th point over $x$ is that of the $k$-th basis vector of $V_\alpha$.
 \end{proposition}
 \begin{proof}
     The usual orbifold spectral correspondence identifies the underlying parabolic Higgs bundle with an orbifold line bundle $L$ on $\widetilde X_b$. Since $b\in\mathcal H^{ur}$, the spectral curve is unramified over the orbifold divisor, so locally the spectral cover splits into branches and the equivariant framing of the Higgs bundle decomposes into equivariant jet-framings of the corresponding spectral line bundles. By Lemma \ref{lm:d-frames_O_x-frames}, taking invariants on each branch produces exactly the $\mathcal O_{n_xx}$-module framing appearing in Proposition \ref{prop:spectral_polarised}. Conversely, a framed orbifold spectral line bundle gives, after equivariant pushforward and taking invariants, a diagonally framed irregular parabolic Higgs bundle. The framing also records which spectral branch over $x$ carries which basis vector, that is, the element $\sigma\in\Sigma_b$.
 \end{proof}

 \begin{remark}
The equivariant structure of the orbifold spectral line bundle carries the information of the parabolic weights on the spectral branches. Indeed, for each $x\in D$ and each point $\widetilde y\in \widetilde\rho_b^{-1}(\widetilde x)$, the stabilizer $\mu_{q_x}$ acts on the fibre $\widetilde L_{\widetilde y}$ through a character
\[
\chi_a:\mu_{q_x}\longrightarrow\mathbb{C}^\times ,
\]
which corresponds to the parabolic weight $a/q_x$. Hence different assignments of characters to the $r$ branches over $x$ determine different connected components of the orbifold spectral moduli space. After forgetting the orbifold structure, these components are precisely the ones indexed in Section \ref{sec:spectral_data_partitions} by the partitions $\wp\in\mathcal P_\alpha$.
\end{remark}

\section{Parabolic $\DD$-framings: the setup of wild character varieties}\label{sec:final_remarks}

There are different definitions of irregular parabolic (Higgs) bundles in the literature. In Sections \ref{sec2}--\ref{sec7} the quasi-parabolic structure at $x\in D$ is a flag in the fibre $E_x$, i.e.\ a flag of $\mathcal O_D$-modules, and only the leading coefficient of the Higgs field at $x$ is required to preserve it. An alternative definition uses flags of $\mathcal O_{\mathbb D}$-modules in $E|_{\mathbb D}$ and requires the whole polar part of $\theta$ to preserve them. This is the point of view of wild non-abelian Hodge theory \cite{BBoalch}, and hence of wild character varieties \cite{Boalch1}. The Poisson structure on the latter only becomes symplectic once the data at the poles is fixed. This includes the irregular type and the conjugacy class of the formal monodromy. On the Dolbeault side, which is the one considered here, the corresponding condition is that the orbit of the polar part of $\theta$ be fixed. We call these structures \emph{$\mathbb D$-parabolic}.

In \S\ref{subsec:A_results} we list the results of Sections \ref{sec3}--\ref{sec6} that carry over to $\mathbb D$-parabolic objects. In \S\ref{subsec:A_comparison} we explain the precise relation between the two moduli problems: the unframed moduli spaces are isomorphic Poisson varieties over the regular semisimple locus, while the framed $\mathbb D$-parabolic moduli space is a symplectic reduction of $\mathcal M_{FParH}$ by a unipotent group. In \S\ref{subsec:A_Hitchin} we deduce the corresponding statements for Hitchin systems; in particular, for full flags the framed $\mathbb D$-parabolic Hitchin system is itself a generalised integrable system over $\mathcal H^{ur}$.

\subsection*{Conventions}
For every $x\in D$ we fix a reference flag $F^{\rm ref}_{x,\bullet}$ of $\mathbb C^r$ of type $m(x)=(m_0(x),\ldots,m_{r_x}(x))$, spanned by vectors of the standard basis. We denote by $P_x$ its stabiliser in $\GL_r$, by $U_x$ the unipotent radical of $P_x$, by $L_x\subset P_x$ the Levi subgroup containing the diagonal torus $T$, and by $\mathfrak p_x\supset\mathfrak n_x$, $\mathfrak l_x\supset\mathfrak t$ the corresponding Lie algebras. Thus $\dim\mathfrak l_x=\sum_j m_j(x)^2$ and $\dim\mathfrak p_x+\dim\mathfrak n_x=r^2$. For an algebraic subgroup $A_x\subset\GL_r$ with Lie algebra $\mathfrak a_x$ we write
\[
A_{\mathbb D}:=\prod_{x\in D}A_x(\mathcal O_{n_xx}),\qquad \mathfrak a_{\mathbb D}:=\bigoplus_{x\in D}\mathfrak a_x\otimes_{\mathbb C}\mathcal O_{n_xx},
\]
and similarly $A_{\mathbb D_0}$, $\mathfrak a_{\mathbb D_0}$, with $n_x-1$ in place of $n_x$. In a local coordinate $z$ at $x$, $\mathfrak a_x\otimes\mathcal O_{n_xx}=\mathfrak a_x[z]/(z^{n_x})$.

Framings are taken to be compatible with the reference flags: a framing $\phi$ of a parabolic bundle $E_\star$ satisfies $\phi_x(F^{\rm ref}_{x,j})=E_{x,j}$, where $\phi_x$ is the restriction of $\phi$ to $x$. This is the compatibility condition \eqref{eq:compatible_framing} of Section \ref{sec2}, and it identifies the groups $P_x\supset U_x$ of Definition \ref{defp} with the reference ones. With this convention, conditions (F1)--(F2) can be restated as $\phi\sim\psi$ if and only if
\begin{equation}\label{eq:A_U1}
\psi^{-1}\circ\phi\ \in\ U^{(1)}_{\mathbb D}:=\ker\bigl(U_{\mathbb D}\longrightarrow U_{\mathbb D_0}\bigr)=\prod_{x\in D}\bigl\{\mathrm{Id}+z^{n_x-1}N\ \big|\ N\in\mathfrak n_x\bigr\}.
\end{equation}

\subsection{Definitions}\label{subsec:A_defs}

\begin{definition}\label{def:Dpar}
A \emph{$\mathbb D$-parabolic structure} of type $(m,\alpha)$ on a vector bundle $E$ consists, for every $x\in D$, of a filtration by $\mathcal O_{n_xx}$-submodules
\[
E|_{n_xx}=F_{x,0}\supset F_{x,1}\supset\cdots\supset F_{x,r_x}\supset F_{x,r_x+1}=0
\]
such that $F_{x,j}/F_{x,j+1}$ is a free $\mathcal O_{n_xx}$-module of rank $m_j(x)$, together with weights $\alpha_x$ as in \eqref{eq:par_weights}. A \emph{$\mathbb D$-parabolic Higgs field} is a section $\theta\in H^0(X,\End^p_{\mathbb D}(E)\otimes K_X(\mathbb D))$, with $\End^p_{\mathbb D}(E)$ as in \eqref{eq:A_End_pn}; equivalently, $\theta|_{\mathbb D}$ preserves every $F_{x,j}$.
\end{definition}

The sheaves of $\mathbb D$-parabolic and $\mathbb D$-strongly parabolic endomorphisms are defined by the short exact sequences
\begin{equation}\label{eq:A_End_pn}
\End^p_{\mathbb D}(E)\hookrightarrow\End(E)\twoheadrightarrow\mathfrak{gl}_{\mathbb D}/\mathfrak p_{\mathbb D},\qquad
\End^n_{\mathbb D}(E)\hookrightarrow\End(E)\twoheadrightarrow\mathfrak{gl}_{\mathbb D}/\mathfrak n_{\mathbb D},
\end{equation}
where $\End(E)|_{\mathbb D}$ is identified with $\mathfrak{gl}_{\mathbb D}$ by means of any trivialisation of $E|_{\mathbb D}$ mapping $F^{\rm ref}_{x,\bullet}\otimes\mathcal O_{n_xx}$ onto $F_{x,\bullet}$ (the kernels do not depend on this choice). The trace pairing on $\End(E)|_{\mathbb D}$ is perfect and $\mathfrak p_{\mathbb D}^\perp=\mathfrak n_{\mathbb D}$, so, as in \eqref{ed} (see also \cite{YInf}),
\begin{equation}\label{eq:A_duality}
\End^p_{\mathbb D}(E)^\vee\,\cong\,\End^n_{\mathbb D}(E)\otimes\mathcal O_X(\mathbb D),\qquad
\End^n_{\mathbb D}(E)^\vee\,\cong\,\End^p_{\mathbb D}(E)\otimes\mathcal O_X(\mathbb D).
\end{equation}
For a subbundle $E'\subset E$ we endow $E'$ with the induced filtrations $F'_{x,j}:=E'|_{n_xx}\cap F_{x,j}$ and set
\[
\text{par-deg}(E'_\star):=\deg(E')+\sum_{x\in D}\sum_{j=0}^{r_x}\alpha_{x,j}\,\frac{\ell(F'_{x,j}/F'_{x,j+1})}{n_x},
\]
where $\ell$ denotes length. When all the modules involved are free, $\ell(\cdot)/n_x$ is the $\mathcal O_{n_xx}$-rank and the parabolic degree is computed exactly as in Section \ref{sec2}. (Semi)stability of $\mathbb D$-parabolic Higgs bundles is then defined as in Section \ref{sec2}, testing with $\theta$-invariant subbundles.

A \emph{framing} of a $\mathbb D$-parabolic bundle is an isomorphism of $\mathcal O_{\mathbb D}$-modules $\phi:\mathcal O_{\mathbb D}^{\oplus r}\to E|_{\mathbb D}$ such that $\phi(F^{\rm ref}_{x,j}\otimes\mathcal O_{n_xx})=F_{x,j}$ for all $x,j$. Two framings are \emph{equivalent} if $\psi^{-1}\circ\phi\in U_{\mathbb D}$, i.e.\ $\psi^{-1}\circ\phi=\mathrm{Id}+N$ with $N\in\mathfrak n_{\mathbb D}$. We denote by
\[
\ParHirr,\qquad \FParHirr,\qquad \mathcal M^{\mathbb D}_{FPar}
\]
the moduli spaces of stable $\mathbb D$-parabolic Higgs bundles, of stable framed $\mathbb D$-parabolic Higgs bundles (stability being that of the underlying $\mathbb D$-parabolic Higgs bundle, as in Section \ref{sec2}), and of stable framed $\mathbb D$-parabolic bundles, of fixed rank, degree and type. We write $\zeta^{\mathbb D}_H:\FParHirr\to\ParHirr$ for the forgetful map.

\subsection{Main results}\label{subsec:A_results}

Let us start by noticing that much of the theory in Sections \ref{sec2}--\ref{sec7} carries over essentially untouched, once the objects are replaced by their $\mathbb D$-parabolic counterparts: $\End^p(E)$ by $\End^p_{\mathbb D}(E)$; the sheaf $\End^n(E)\otimes\mathcal O_X(-\mathbb D_0)$ of infinitesimal automorphisms of a framed parabolic bundle by $\End^n_{\mathbb D}(E)$; $\End^n(E)\otimes K_X(D)$ by $\End^n_{\mathbb D}(E)\otimes K_X(\mathbb D)$; the group $U^{(1)}_{\mathbb D}$ of \eqref{eq:A_U1}, modulo which framings are taken, by $U_{\mathbb D}$; and the group $G$ of Section \ref{sec4}, acting simply transitively on classes of framings, by $L_{\mathbb D}=P_{\mathbb D}/U_{\mathbb D}$, so that its Lie algebra $\mathfrak g$ is replaced by $\mathfrak l_{\mathbb D}$. Accordingly, consider the two-term complexes
\begin{align*}
\mathcal C^{\mathbb D}_\bullet &:\ \End^p_{\mathbb D}(E)\xrightarrow{\ \mathrm{ad}(\theta)\ }\End^p_{\mathbb D}(E)\otimes K_X(\mathbb D),\\
\mathcal C'^{\mathbb D}_\bullet &:\ \End^n_{\mathbb D}(E)\xrightarrow{\ \mathrm{ad}(\theta)\ }\End^n_{\mathbb D}(E)\otimes K_X(\mathbb D),\\
\mathcal E_\bullet &:\ \End^n_{\mathbb D}(E)\xrightarrow{\ \mathrm{ad}(\theta)\ }\End^p_{\mathbb D}(E)\otimes K_X(\mathbb D).
\end{align*}
The complexes $\mathcal C_\bullet$, $\mathcal C'_\bullet$ of \eqref{e7} and $\mathcal D_\bullet$ of Proposition \ref{prop2} thus become $\mathcal C^{\mathbb D}_\bullet$, $\mathcal C'^{\mathbb D}_\bullet$ and $\mathcal E_\bullet$. Note that only $\mathbb D$ appears in \eqref{eq:A_duality}, in contrast with \eqref{ed}, which involves $D$. Thus, the complexes of Sections \ref{sec3} and \ref{sec5} involve $\mathbb D_0$, while the deformation theory of this section is more symmetric.

By \eqref{eq:A_duality}, $\mathcal C'^{\mathbb D}_\bullet$ is the Serre dual of $\mathcal C^{\mathbb D}_\bullet$, and $\mathcal E_\bullet$ is Serre self-dual. Let $\beta^{\mathbb D}:\mathcal C'^{\mathbb D}_\bullet\to\mathcal C^{\mathbb D}_\bullet$ be the inclusion.

 With these substitutions the proofs of the quoted statements apply with minor  changes indicated in the following.
\begin{theorem}\label{thm:A_summary}
Fix the rank $r$, the degree $d$ and the parabolic type $(m,\alpha)$, and let $n=\deg\mathbb D$.
\begin{enumerate}
\item\label{it:A_sum_i} \emph{(Propositions \ref{prop:mod_FParH} and \ref{prop:torsor}.)} $\ParHirr$ and $\FParHirr$ are quasi-projective varieties. The group $L_{\mathbb D}$ acts simply transitively on equivalence classes of framings of a $\mathbb D$-parabolic bundle, and $\zeta^{\mathbb D}_H$ is a principal $L_{\mathbb D}/\mathbb C^\times$-bundle, $\mathbb C^\times$ being the constant scalars.

\item\label{it:A_sum_ii} \emph{(Proposition \ref{prop1}, Lemma \ref{lem:dimHH0CHH2C}, Proposition \ref{prop:dimHHC}.)} At $(E_\star,\theta)\in\ParHirr$ we have $T\ParHirr=\mathbb H^1(\mathcal C^{\mathbb D}_\bullet)$, $T^*\ParHirr=\mathbb H^1(\mathcal C'^{\mathbb D}_\bullet)$, $\mathbb H^0(\mathcal C^{\mathbb D}_\bullet)=\mathbb C$ and $\mathbb H^2(\mathcal C^{\mathbb D}_\bullet)=0$. Hence $\ParHirr$ is smooth of dimension $1+r^2(2g-2+n)$; this does not depend on the type, and equals $\dim\ParH$.

\item\label{it:A_sum_iii} \emph{(Proposition \ref{prop2}, Theorem \ref{thm:symplectic_structure}, Lemma \ref{lem:HH0HH2D}, Proposition \ref{prop:HH0HH2D}.)} At $(E_\star,\theta,\phi)\in\FParHirr$ we have $T\FParHirr=\mathbb H^1(\mathcal E_\bullet)\cong T^*\FParHirr$ and $\mathbb H^0(\mathcal E_\bullet)=\mathbb H^2(\mathcal E_\bullet)=0$. Hence $\FParHirr$ is smooth of dimension
\[
\dim\FParHirr\,=\,2\Bigl(r^2(g-1)+\sum_{x\in D}n_x\dim\mathfrak p_x\Bigr)\,=\,r^2(2g-2+n)+\sum_{x\in D}n_x\dim\mathfrak l_x ,
\]
and the trace pairing induces a holomorphic symplectic form $\Phi_{\mathbb D}$ on it.

\item\label{it:A_sum_iv} \emph{(Theorem \ref{thm:Poisson_structure}, Proposition \ref{prop:Poisson_map}.)} The map $\beta^{\mathbb D}_*:\mathbb H^1(\mathcal C'^{\mathbb D}_\bullet)\to\mathbb H^1(\mathcal C^{\mathbb D}_\bullet)$ is a Poisson structure on $\ParHirr$, and $\zeta^{\mathbb D}_H$ is a Poisson morphism.

\item\label{it:A_sum_v} \emph{(Lemma \ref{lm:defs_Symplectic_leaves}, Lemma \ref{lem:zO}, Corollary \ref{cor:dimOParH}.)} Replace $\mathfrak g$ by
\[
\mathfrak l_{\mathbb D}=\mathrm{Coker}\bigl(\End^n_{\mathbb D}(E)\to\End^p_{\mathbb D}(E)\bigr),
\]
the Lie algebra of $L_{\mathbb D}$. For an adjoint orbit $\mathbf O\subset\mathfrak l_{\mathbb D}$, the locus $\mathcal M^{\mathbb D}_{\mathbf O-ParH}$ where the class of $\theta|_{\mathbb D}$ in $\mathfrak l_{\mathbb D}$ (after trivialising $K_X(\mathbb D)|_{\mathbb D}$) lies in $\mathbf O$ is a symplectic leaf, of dimension $\dim\ParHirr-\dim\mathfrak z_{\mathbf O}+1$. If $\mathbf O$ is regular semisimple, i.e.\ the leading coefficient at every $x$ has $r$ distinct eigenvalues, then $\mathfrak z_{\mathbf O}\cong\mathfrak t_{\mathbb D}$ and
\[
\dim\mathcal M^{\mathbb D}_{\mathbf O-ParH}=r^2(2g-2+n)-rn+2,
\]
as in Corollary \ref{cor:dimOParH}.

\item\label{it:A_sum_vi} \emph{(Section \ref{sec6}.)} The Hitchin maps $h^{\mathbb D}:\ParHirr\to\mathcal H$ and $h^{\mathbb D}_F:=h^{\mathbb D}\circ\zeta^{\mathbb D}_H$ have the same base $\mathcal H$ and the same spectral curves $X_b$ as $h_{ParH}$.
\end{enumerate}
\end{theorem}

\begin{proof}
(\ref{it:A_sum_i}) The parabolic structures of \cite{Y} are filtrations $E\supset F_1(E)\supset\cdots\supset E(-\mathbb D)$ by subsheaves along an effective divisor, i.e.\ filtrations of $E|_{\mathbb D}$ by $\mathcal O_{\mathbb D}$-submodules, so the construction of \cite{Y} gives $\ParHirr$. The proof of Proposition \ref{prop:mod_FParH} applies verbatim to $\FParHirr$, with the unipotent group $U$ of \eqref{eq:unipotent} replaced by $U_{\mathbb D}$. Since $P_{\mathbb D}$ acts simply transitively on compatible framings, $L_{\mathbb D}$ acts simply transitively on their classes, and the automorphism group of a stable (hence simple) object is $\mathbb C^\times$.

(\ref{it:A_sum_ii}) and (\ref{it:A_sum_iii}). The identification of tangent and cotangent spaces is as in Propositions \ref{prop1} and \ref{prop2}, using \eqref{eq:A_duality} instead of \eqref{ed}; infinitesimal automorphisms of a framed $\mathbb D$-parabolic bundle are sections of $\End^n_{\mathbb D}(E)$, since $\mathfrak n_{\mathbb D}$ is the Lie algebra of $U_{\mathbb D}$. For the vanishing statements we use simplicity: $\mathbb H^0(\mathcal C^{\mathbb D}_\bullet)$ consists of endomorphisms of the stable pair $(E_\star,\theta)$, hence equals $\mathbb C$; the groups $\mathbb H^0(\mathcal C'^{\mathbb D}_\bullet)$ and $\mathbb H^0(\mathcal E_\bullet)$ are contained in it and consist of sections of $\End^n_{\mathbb D}(E)$, which contains no nonzero scalar, so they vanish; by Serre duality, $\mathbb H^2(\mathcal C^{\mathbb D}_\bullet)\cong\mathbb H^0(\mathcal C'^{\mathbb D}_\bullet)^\vee=0$ and $\mathbb H^2(\mathcal E_\bullet)\cong\mathbb H^0(\mathcal E_\bullet)^\vee=0$. The dimensions are $-\chi$ of the complexes. In $\chi(\mathcal C^{\mathbb D}_\bullet)$ the degree of $\End^p_{\mathbb D}(E)$ cancels, while $\deg\End^p_{\mathbb D}(E)=-\sum_xn_x\dim\mathfrak n_x$ and $\deg\End^n_{\mathbb D}(E)=-\sum_xn_x\dim\mathfrak p_x$ give
\[
-\chi(\mathcal E_\bullet)=r^2(2g-2+n)+\sum_{x\in D}n_x\bigl(\dim\mathfrak p_x-\dim\mathfrak n_x\bigr),
\]
which equals both expressions in (\ref{it:A_sum_iii}) because $\dim\mathfrak p_x+\dim\mathfrak n_x=r^2$ and $\dim\mathfrak p_x-\dim\mathfrak n_x=\dim\mathfrak l_x$. Closedness of $\Phi_{\mathbb D}$ follows as in Theorem \ref{thm:symplectic_structure}: $T\mathcal M^{\mathbb D}_{FPar}=H^1(X,\End^n_{\mathbb D}(E))$, hence $T^*\mathcal M^{\mathbb D}_{FPar}=H^0(X,\End^p_{\mathbb D}(E)\otimes K_X(\mathbb D))$ by \eqref{eq:A_duality}; so the total space of $T^*\mathcal M^{\mathbb D}_{FPar}$ is an open subset of $\FParHirr$, on which $\Phi_{\mathbb D}$ restricts to the Liouville form.

(\ref{it:A_sum_iv}) The proof of Theorem \ref{thm:Poisson_structure} applies, with the morphisms of complexes $\mathcal E_\bullet\to\mathcal C^{\mathbb D}_\bullet$ (inclusion in degree $0$) and $\mathcal C'^{\mathbb D}_\bullet\to\mathcal E_\bullet$ (inclusion in degree $1$) in place of \eqref{eq:D_C} and \eqref{eq:D_C2}.

(\ref{it:A_sum_v}) The short exact sequence of complexes \eqref{eq:compare_sp_p} is replaced by the one with quotient $\mathfrak l_{\mathbb D}\xrightarrow{\mathrm{ad}(\theta)}\mathfrak l_{\mathbb D}\otimes K_X(\mathbb D)$, and the rest of the argument is unchanged. In the regular semisimple case, the arguments of Proposition \ref{prop:Oclosed} and Lemma \ref{lem:zO}, applied inside $\mathfrak l_{\mathbb D}$, show that the class of $\theta|_{\mathbb D}$ is $L_{\mathbb D}$-conjugate to an element of $\mathfrak t_{\mathbb D}$ whose centraliser is $\mathfrak t_{\mathbb D}$, of dimension $rn$.

(\ref{it:A_sum_vi}) is clear, since the Hitchin map only depends on $\theta$.
\end{proof}

\begin{remark}\label{rk:A_moment}
The action of $L_{\mathbb D}$ on $\FParHirr$ by automorphisms of the framing is Hamiltonian (cf.\ \cite{Boalch1}): it preserves $\Phi_{\mathbb D}$, because the complex $\mathcal E_\bullet$ and the trace pairing only depend on $(E,F_\bullet,\theta)$, and the computation of the moment map is the one given in the proof of Proposition \ref{prop:A_framed}(\ref{it:A_fr_i}) below for the subgroup $U_{\mathbb D_0}$ acting on $\FParH$, with $\mathcal E_\bullet$ in place of $\mathcal D_\bullet$ and $\xi\in\mathfrak l_{\mathbb D}$ in place of $\xi\in\mathfrak n_{\mathbb D_0}$. Its moment map is the class of the polar part $\phi^*\theta|_{\mathbb D}$ in $\mathfrak l_{\mathbb D}\otimes K_X(\mathbb D)|_{\mathbb D}\cong\mathfrak l_{\mathbb D}^\vee$, the identification being $(a,b)\mapsto\sum_{x\in D}\mathrm{res}_x\mathrm{tr}(ab)$. Thus $\ParHirr=\FParHirr/L_{\mathbb D}$ as a Poisson quotient, and the symplectic leaves of Theorem \ref{thm:A_summary}(\ref{it:A_sum_v}) are the symplectic reductions at the orbits $\mathbf O$.
\end{remark}

\subsection{Relation with the moduli spaces of Sections \ref{sec2}--\ref{sec7}}\label{subsec:A_comparison}
There is a canonical way to assign, to every $\mathbb D$-parabolic structure, a  parabolic structure in the sense of Section \ref{sec2}, by restriction of the flag:
\[
F_{x,\bullet}\ \longmapsto\ F_{x,\bullet}\otimes_{\mathcal O_{n_xx}}\Oo_x\ \subset\ E_x .
\]
There are two natural sources of an identification $E|_{n_xx}\cong E_x\otimes\mathcal O_{n_xx}$ compatible with the flags: the Higgs field itself, when its leading coefficient is regular semisimple (Proposition \ref{prop:A_unframed}), and the framing (Proposition \ref{prop:A_framed}).

We denote by a superscript $\mathrm{rs}$ the open loci where the leading coefficient of $\theta$ at every $x\in D$ has $r$ distinct eigenvalues. Let $\mathcal{M}_{ParH}^{\mathbb{D},\circ}\subset\ParHirr$ be the open subset of those $(E,F_\bullet,\theta)$ for which
\begin{equation}\label{eq:A_rho}
\varrho(E,F_\bullet,\theta):=\bigl(E,\ \{F_{x,\bullet}\otimes_{\mathcal O_{n_xx}}\Oo_x\}_{x\in D},\ \theta\bigr)
\end{equation}
is stable. Since the leading coefficient of $\theta$ at $x$ preserves $F_{x,\bullet}\otimes\Oo_x$, the triple \eqref{eq:A_rho} is an irregular parabolic Higgs bundle in the sense of Section \ref{sec2}.

\begin{proposition}\label{prop:A_unframed}
\begin{enumerate}
\item\label{it:A_unfr_i} The map $\varrho:\mathcal{M}_{ParH}^{\mathbb{D},\circ}\to\ParH$ is a Poisson morphism, and $h_{ParH}\circ\varrho=h^{\mathbb D}$.
\item\label{it:A_unfr_ii} $\mathcal{M}_{ParH}^{\mathbb{D},\mathrm{rs}}\subset\mathcal{M}_{ParH}^{\mathbb{D},\circ}$, and $\varrho$ restricts to a Poisson isomorphism $\mathcal{M}_{ParH}^{\mathbb{D},\mathrm{rs}}\xrightarrow{\sim}\ParH^{\rm rs}$. Its inverse sends $(E_\star,\theta)$ to $(E,F^\theta_\bullet,\theta)$, where $F^\theta_{x,\bullet}$ is the unique $\theta$-invariant flag of free $\mathcal O_{n_xx}$-modules lifting $E_{x,\bullet}$.
\end{enumerate}
In particular, $\varrho$ identifies the regular semisimple symplectic leaves of $\ParHirr$ and of $\ParH$.
\end{proposition}

\begin{proof}
(\ref{it:A_unfr_i}) We have $\End^p_{\mathbb D}(E)\subset\End^p(E)$, the latter being defined by the flags $F_{x,\bullet}\otimes\Oo_x$. Dually, by \eqref{ed} and \eqref{eq:A_duality}, $\End^n(E)\otimes\mathcal O_X(-\mathbb D_0)\subset\End^n_{\mathbb D}(E)$ and $\End^n(E)\otimes K_X(D)\subset\End^n_{\mathbb D}(E)\otimes K_X(\mathbb D)$; explicitly, in a local coordinate, $\End^n(E)\otimes\mathcal O_X(-\mathbb D_0)$ consists of the sections whose $(n_x-1)$-jet at $x$ is of the form $z^{n_x-1}N$ with $N\in\mathfrak n_x$. This gives inclusions of complexes
\[
\mathcal C'_\bullet\ \hookrightarrow\ \mathcal C'^{\mathbb D}_\bullet\ \xrightarrow{\ \beta^{\mathbb D}\ }\ \mathcal C^{\mathbb D}_\bullet\ \hookrightarrow\ \mathcal C_\bullet ,
\]
whose composition is the map $\beta$ of \eqref{e7}. The last inclusion induces $d\varrho$ on $\mathbb H^1$, and the first one, being its Serre dual, induces $d\varrho^*$. Therefore $\beta_*=d\varrho\circ\beta^{\mathbb D}_*\circ d\varrho^*$, i.e.\ $\varrho$ is Poisson. The Hitchin maps agree because they only depend on $\theta$.

(\ref{it:A_unfr_ii}) Fix $x\in D$, a local coordinate $z$, and a trivialisation of $K_X(\mathbb D)$ near $x$, so that $\Theta:=\theta|_{n_xx}$ is an $\mathcal O_{n_xx}$-linear endomorphism of $E|_{n_xx}$ whose reduction $\Theta(x)$ is the leading coefficient. Assume $\Theta(x)$ has distinct eigenvalues $\lambda_1,\ldots,\lambda_r$. By Hensel's lemma the characteristic polynomial of $\Theta$ factors as $\prod_i(t-f_i)$ with $f_i\in\mathcal O_{n_xx}$, $f_i(x)=\lambda_i$, the factors being pairwise coprime. Hence $E|_{n_xx}=\bigoplus_i\Lambda_i$, where $\Lambda_i$ is free of rank one and $\Theta|_{\Lambda_i}=f_i$, and the projectors onto the $\Lambda_i$ are polynomials in $\Theta$. If $M\subset E|_{n_xx}$ is a $\Theta$-invariant free direct summand, then $M=\bigoplus_i(M\cap\Lambda_i)$, and each $M\cap\Lambda_i$ is a direct summand of $M$, hence a free submodule of $\Lambda_i\cong\mathcal O_{n_xx}$, hence $0$ or $\Lambda_i$. Thus $M\mapsto M\otimes\Oo_x$ is a bijection between $\Theta$-invariant free direct summands of $E|_{n_xx}$ and $\Theta(x)$-invariant subspaces of $E_x$, both being sums of eigen-summands. This proves existence and uniqueness of $F^\theta_\bullet$. It depends algebraically on $(E_\star,\theta)$, and by uniqueness it is inverse to $\varrho$ on the regular semisimple loci.

It remains to compare stability. If $E'\subset E$ is a $\theta$-invariant subbundle, then $E'|_{n_xx}$ and all the $F_{x,j}$ are sums of the $\Lambda_i$, hence so are the $F'_{x,j}=E'|_{n_xx}\cap F_{x,j}$. In particular these are free, with $\mathcal O_{n_xx}$-ranks equal to $\dim(E'_x\cap E_{x,j})$. So the parabolic degrees of $E'$ computed in the two settings coincide, and $(E,F_\bullet,\theta)$ is stable if and only if $\varrho(E,F_\bullet,\theta)$ is. Together with (\ref{it:A_unfr_i}), this proves (\ref{it:A_unfr_ii}).
\end{proof}

For the framed moduli spaces, consider the unipotent group
\[
U_{\mathbb D_0}\ =\ U_{\mathbb D}/U^{(1)}_{\mathbb D}
\]
(see \eqref{eq:A_U1}). It is trivial at the points where $n_x=1$, and $\dim U_{\mathbb D_0}=\sum_{x}(n_x-1)\dim\mathfrak n_x$. Since $U^{(1)}_{\mathbb D}$ is normal in $U_{\mathbb D}$, the group $U_{\mathbb D_0}$ acts on $\FParH$ by $(E_\star,\theta,[\phi])\cdot u=(E_\star,\theta,[\phi\circ u])$. For a framing $\phi$ of $E_\star$ set
\[
F^\phi_{x,\bullet}\ :=\ \phi\bigl(F^{\rm ref}_{x,\bullet}\otimes\mathcal O_{n_xx}\bigr)\ \subset\ E|_{n_xx},
\]
the flag obtained by ``tensoring $E_{x,\bullet}$ with $\mathcal O_{n_xx}$'' by means of $\phi$. It only depends on the $U_{\mathbb D}$-orbit of $\phi$, so it is well defined on $\FParH$ and $U_{\mathbb D_0}$-invariant.

\begin{proposition}\label{prop:A_framed}
\begin{enumerate}
\item\label{it:A_fr_i} The action of $U_{\mathbb D_0}$ on $(\FParH,\Phi)$ is free and Hamiltonian, with moment map $\mu:\FParH\to\mathfrak n_{\mathbb D_0}^\vee$,
\[
\langle\mu(E_\star,\theta,\phi),\xi\rangle\ =\ \sum_{x\in D}\mathrm{res}_x\,\mathrm{tr}\bigl(\phi^*\theta\cdot\tilde\xi\bigr),
\]
where $\tilde\xi\in\mathfrak n_{\mathbb D}$ is any lift of $\xi\in\mathfrak n_{\mathbb D_0}=\mathfrak n_{\mathbb D}/\mathrm{Lie}(U^{(1)}_{\mathbb D})$.
\item\label{it:A_fr_ii} $\mu^{-1}(0)$ is the closed subvariety where $\phi^*\theta|_{\mathbb D}\in\mathfrak p_{\mathbb D}\otimes K_X(\mathbb D)|_{\mathbb D}$, that is, where $F^\phi_\bullet$ is $\theta$-invariant. Its codimension is $\dim U_{\mathbb D_0}$.
\item\label{it:A_fr_iii} Let $\mu^{-1}(0)^\circ\subset\mu^{-1}(0)$ be the open subset where $(E,F^\phi_\bullet,\theta)$ is stable; it contains $\mu^{-1}(0)\cap\FParH^{\rm rs}$. The map
\[
q:\mu^{-1}(0)^\circ\longrightarrow\FParHirr,\qquad (E_\star,\theta,[\phi])\longmapsto\bigl(E,F^\phi_\bullet,\theta,[\phi]_{U_{\mathbb D}}\bigr),
\]
is a principal $U_{\mathbb D_0}$-bundle onto the open subset $(\zeta^{\mathbb D}_H)^{-1}(\mathcal{M}_{ParH}^{\mathbb{D},\circ})$, and $q^*\Phi_{\mathbb D}=\Phi|_{\mu^{-1}(0)^\circ}$. In other words, $(\zeta^{\mathbb D}_H)^{-1}(\mathcal{M}_{ParH}^{\mathbb{D},\circ})$ is the symplectic reduction $\mu^{-1}(0)^\circ/U_{\mathbb D_0}$.
\item\label{it:A_fr_iv} The following diagram commutes:
\[
\xymatrix{
\FParH\ar[d]_{\zeta_H} & \mu^{-1}(0)^\circ\ar@{_(->}[l]\ar[r]^-{q} & (\zeta^{\mathbb D}_H)^{-1}(\mathcal{M}_{ParH}^{\mathbb{D},\circ})\ar[d]^{\zeta^{\mathbb D}_H}\\
\ParH & & \mathcal{M}_{ParH}^{\mathbb{D},\circ}\ar[ll]^-{\varrho}
}
\]
\end{enumerate}
\end{proposition}

\begin{proof}
(\ref{it:A_fr_i}) If $(E_\star,\theta,[\phi\circ u])\cong(E_\star,\theta,[\phi])$, the isomorphism is an automorphism of the stable pair, hence a scalar $c$, and $c\,u\in U^{(1)}_{\mathbb D}$; since $u$ is unipotent, $c=1$, and $u\in U^{(1)}_{\mathbb D}$. So the action is free. It preserves $\Phi$, because the complex $\mathcal D_\bullet$ and the pairing \eqref{e10} only depend on $(E_\star,\theta)$. The moment map is well defined: two lifts of $\xi$ differ by $z^{n_x-1}N$ with $N\in\mathfrak n_x$, and $\mathrm{res}_x\mathrm{tr}(\phi^*\theta\cdot z^{n_x-1}N)=\mathrm{tr}(A_0N)=0$, where $A_0\in\mathfrak p_x$ is the leading coefficient of $\phi^*\theta$ (the coefficient of $z^{-n_x}dz$). The Hamiltonian property is the standard computation (cf.\ \cite{Boalch1}): the fundamental vector field of $\xi$ is the hypercohomology class of the \v{C}ech coboundary of $\tilde\xi$, regarded via $\phi$ as a local section of $\End^p(E)$ near $D$, and pairing it by \eqref{e10} with a tangent vector $(\dot\varphi,\dot\theta)$ gives $\sum_x\mathrm{res}_x\mathrm{tr}(\tilde\xi\,\phi^*\dot\theta)=d\langle\mu,\xi\rangle(\dot\varphi,\dot\theta)$.

(\ref{it:A_fr_ii}) Writing $\phi^*\theta=z^{-n_x}\sum_{i\ge0}A_iz^i\,dz$ and $\tilde\xi=\sum_{j=0}^{n_x-1}N_jz^j$ near $x$, we get $\mathrm{res}_x\mathrm{tr}(\phi^*\theta\cdot\tilde\xi)=\sum_{i+j=n_x-1}\mathrm{tr}(A_iN_j)$. This vanishes for all $N_j\in\mathfrak n_x$ if and only if $A_0,\ldots,A_{n_x-1}\in\mathfrak n_x^\perp=\mathfrak p_x$, i.e.\ $\phi^*\theta|_{n_xx}\in\mathfrak p_x\otimes K_X(\mathbb D)|_{n_xx}$. Since the action is free, $\mu$ is a submersion, which gives the codimension.

(\ref{it:A_fr_iii}) The inclusion $\mu^{-1}(0)\cap\FParH^{\rm rs}\subset\mu^{-1}(0)^\circ$ follows from the comparison of stability in the proof of Proposition \ref{prop:A_unframed}(\ref{it:A_unfr_ii}). For $p\in\mu^{-1}(0)^\circ$, the flag $F^\phi_\bullet$ is $\theta$-invariant and $\phi$ is compatible with it, so $q(p)$ is a stable framed $\mathbb D$-parabolic Higgs bundle; $q$ is $U_{\mathbb D_0}$-invariant because $F^\phi_\bullet$ and the $U_{\mathbb D}$-class of $\phi$ are. Conversely, if $(E,F_\bullet,\theta)\in\mathcal{M}_{ParH}^{\mathbb{D},\circ}$, the preimages of $(E,F_\bullet,\theta,[\phi]_{U_{\mathbb D}})$ are the points $(\varrho(E,F_\bullet,\theta),[\phi\circ u])$, $u\in U_{\mathbb D}$, which form a single free $U_{\mathbb D_0}$-orbit. Local triviality follows from the existence of \'etale local universal families, as in the proof of Proposition \ref{prop:mod_FParH}. Finally, at $p\in\mu^{-1}(0)^\circ$ the tangent space $T_p\mu^{-1}(0)$ is $\mathbb H^1$ of the complex
\[
\mathcal D^{\mathfrak p}_\bullet:\ \End^n(E)\otimes\mathcal O_X(-\mathbb D_0)\xrightarrow{\ \mathrm{ad}(\theta)\ }\End^p_{\mathbb D}(E)\otimes K_X(\mathbb D),
\]
with $\End^p_{\mathbb D}(E)$ defined by $F^\phi_\bullet$. The inclusions $\mathcal D^{\mathfrak p}_\bullet\hookrightarrow\mathcal D_\bullet$ (in degree $1$) and $\mathcal D^{\mathfrak p}_\bullet\hookrightarrow\mathcal E_\bullet$ (in degree $0$; see the proof of Proposition \ref{prop:A_unframed}) induce, respectively, the inclusion $T_p\mu^{-1}(0)\subset T_p\FParH$ and $dq_p$. Both $\Phi$ and $\Phi_{\mathbb D}$ are induced by the trace pairing restricted to the relevant complexes, and the two restrictions to $\mathcal D^{\mathfrak p}_\bullet\otimes\mathcal D^{\mathfrak p}_\bullet$ coincide. Hence $q^*\Phi_{\mathbb D}=\Phi|_{\mu^{-1}(0)^\circ}$.

(\ref{it:A_fr_iv}) This holds because $F^\phi_{x,\bullet}\otimes\Oo_x=\phi_x(F^{\rm ref}_{x,\bullet})=E_{x,\bullet}$.
\end{proof}

\subsection{Hitchin systems}\label{subsec:A_Hitchin}

\begin{corollary}\label{cor:A_Hitchin_unframed}
Let $b\in\mathcal H^{ur}$. Then $(h^{\mathbb D})^{-1}(b)\subset\mathcal{M}_{ParH}^{\mathbb{D},\mathrm{rs}}$, and $\varrho$ induces an isomorphism $(h^{\mathbb D})^{-1}(b)\cong h_{ParH}^{-1}(b)$. In particular $(h^{\mathbb D})^{-1}(b)$ is a disjoint union of copies of $\mathrm{Pic}^{d_b}(X_b)$ indexed by $\mathcal P_\alpha$ (Proposition \ref{prop:fibers-abelian}), and Theorem \ref{thm:Lagrangian_ParH} holds for $h^{\mathbb D}$ over $\mathcal H^{ur}$: each of these components is a Lagrangian subvariety of the regular semisimple symplectic leaf of $\ParHirr$ containing it.
\end{corollary}

\begin{proof}
The eigenvalues of the leading coefficient of $\theta$ at $x$ are the points of $\rho_b^{-1}(x)$, which are distinct since $X_b$ is unramified over $D$. Now apply Proposition \ref{prop:A_unframed}.
\end{proof}

Let $\mathcal M^{\mathbb D,\Delta}_{FParH}\subset\FParHirr\times_{\mathcal H}\mathcal H^{ur}$ be the locus where the class of $\phi^*\theta|_{\mathbb D}$ in $\mathfrak l_{\mathbb D}\otimes K_X(\mathbb D)|_{\mathbb D}$ lies in $\mathfrak t_{\mathbb D}\otimes K_X(\mathbb D)|_{\mathbb D}$, i.e.\ the preimage of $\mathfrak t_{\mathbb D}^\vee$ under the moment map of Remark \ref{rk:A_moment}. It is smooth, of codimension $\sum_xn_x(\dim\mathfrak l_x-r)$ in $\FParHirr$, hence of dimension $r^2(2g-2+n)+rn=2\dim\mathcal H$.

\begin{corollary}\label{cor:A_dframed}
$\DiagFParH\times_{\mathcal H}\mathcal H^{ur}\subset\mu^{-1}(0)^\circ$, and $q$ restricts to an isomorphism
\[
\DiagFParH\times_{\mathcal H}\mathcal H^{ur}\ \xrightarrow{\ \sim\ }\ \mathcal M^{\mathbb D,\Delta}_{FParH}
\]
which intertwines $\Phi_\Delta$ and $\Phi_{\mathbb D}$ and commutes with the Hitchin maps. Consequently, Theorem \ref{thm:diag_integrable_system} holds for $\mathcal M^{\mathbb D,\Delta}_{FParH}$: for $b\in\mathcal H^{ur}$, every connected component of the fibre of $h^{\mathbb D}_F$ on $\mathcal M^{\mathbb D,\Delta}_{FParH}$ is a Lagrangian torsor under $\Jac(X_b,\rho_b^*\mathbb D)$, and Corollary \ref{cor:Kato_Russell} and Proposition \ref{prop:orbifold_spectral_framing} apply to these fibres.
\end{corollary}

\begin{proof}
As in the proof of Proposition \ref{prop:spectral_polarised}, over $\mathcal H^{ur}$ every point of $\DiagFParH$ is represented by a framing $\phi$ with $\phi^*\theta|_{\mathbb D}\in\mathfrak t_{\mathbb D}\otimes K_X(\mathbb D)|_{\mathbb D}$. Since $\mathfrak t_{\mathbb D}\subset\mathfrak p_{\mathbb D}$, this point lies in $\mu^{-1}(0)$, and in $\mu^{-1}(0)^\circ$ by Proposition \ref{prop:A_framed}(\ref{it:A_fr_iii}); its image lies in $\mathcal M^{\mathbb D,\Delta}_{FParH}$. The map is injective: two such framings in the same $U_{\mathbb D}$-class differ by some $u\in U_{\mathbb D}$ centralising an element of $\mathfrak t_{\mathbb D}$ with regular semisimple leading coefficient, so $u\in T_{\mathbb D}\cap U_{\mathbb D}=\{1\}$. It is surjective: if the Levi component of $\phi^*\theta|_{\mathbb D}\in\mathfrak p_{\mathbb D}\otimes K_X(\mathbb D)|_{\mathbb D}$ lies in $\mathfrak t_{\mathbb D}$ and has regular semisimple leading coefficient, then, since the adjoint action of this leading coefficient is invertible on $\mathfrak n_x$, solving order by order in $z$ shows that $\phi^*\theta|_{\mathbb D}$ is $U_{\mathbb D}$-conjugate to its Levi component. By Proposition \ref{prop:A_framed}(\ref{it:A_fr_iii}), $q^*\Phi_{\mathbb D}$ is the restriction of $\Phi$, which on $\DiagFParH$ is $\Phi_\Delta$ (Proposition \ref{prop:diag_framed_symplectic}); since $\Phi_\Delta$ is nondegenerate, $q$ is an immersion on $\DiagFParH$. Being a bijective immersion between smooth varieties of the same dimension $2\dim\mathcal H$ (Corollary \ref{cor:dim_DiagFramedH}), it is an isomorphism. The remaining assertions follow from Theorem \ref{thm:diag_integrable_system} and Propositions \ref{prop:spectral_polarised} and \ref{prop:diag_framed_lagrangian}.
\end{proof}

\begin{corollary}\label{cor:A_full_flags}
Assume that the flags are full at every $x\in D$. Then $L_{\mathbb D}=T_{\mathbb D}$, $\dim\FParHirr=2\dim\mathcal H$, and $\mathcal M^{\mathbb D,\Delta}_{FParH}=\FParHirr\times_{\mathcal H}\mathcal H^{ur}$. Hence $h^{\mathbb D}_F:\FParHirr\to\mathcal H$ is, over $\mathcal H^{ur}$, a generalised algebraically completely integrable system, and for $b\in\mathcal H^{ur}$
\[
(h^{\mathbb D}_F)^{-1}(b)\ \cong\ \bigsqcup_{\wp\in\mathcal P_\alpha}\mathrm{Pic}^{d_b}\bigl(X_b,\rho_b^*\mathbb D\bigr),
\]
each component being a Lagrangian torsor under $\Jac(X_b,\rho_b^*\mathbb D)$.
\end{corollary}

\begin{proof}
For full flags $\mathfrak l_x=\mathfrak t$, so the condition defining $\mathcal M^{\mathbb D,\Delta}_{FParH}$ is empty, and $\dim\mathfrak p_x=r(r+1)/2$ gives $\dim\FParHirr=2\dim\mathcal H$ by Theorem \ref{thm:A_summary}(\ref{it:A_sum_iii}) and \eqref{dimH}. The fibre is described as in the proof of Proposition \ref{prop:spectral_polarised}: a $\theta$-invariant full flag at $x$ is the same as an ordering of the $r$ eigen-summands $\Lambda_i$ of $E|_{n_xx}$, i.e.\ of the points of $\rho_b^{-1}(x)$, and these orderings form $\mathcal P_\alpha$; a framing compatible with the flag and diagonalising $\theta|_{\mathbb D}$ is then the same as a trivialisation of the spectral line bundle along each $n_xy_{x,i}$, taken in this order.
\end{proof}

\begin{remark}\label{rk:A_wild}
When the leading coefficient is regular semisimple, which is a particular case of the setting of Biquard and Boalch \cite{BBoalch} (cf.\ Remark \ref{diag-X}), Proposition \ref{prop:A_unframed} identifies the symplectic leaves of $\ParH$ with those of $\ParHirr$, the leaf being determined in both cases by the diagonalised polar part (Proposition \ref{prop:Oclosed}). Under wild non-abelian Hodge theory this datum corresponds to the irregular type and the residue data, so these leaves are the Dolbeault counterparts of the symplectic wild character varieties obtained by fixing the data at the poles. The difference between the two points of view is therefore only visible away from the regular semisimple locus, and in the framed moduli spaces, where it is accounted for by the unipotent group $U_{\mathbb D_0}$ of Proposition \ref{prop:A_framed}.
\end{remark}

\end{document}